\documentclass[11pt]{amsart}
\usepackage[T1]{fontenc}
\usepackage{lmodern}
\usepackage[a4paper,margin=27mm]{geometry}
\usepackage{amsmath,amssymb,mathtools,microtype,needspace}
\usepackage[hidelinks]{hyperref}
\hypersetup{pdftitle={Auxiliary vectors and determinant corrections in the Subspace Theorem}}
\newtheorem{theorem}{Theorem}[section]
\newtheorem{proposition}[theorem]{Proposition}
\newtheorem{corollary}[theorem]{Corollary}
\newtheorem{lemma}[theorem]{Lemma}
\theoremstyle{definition}
\newtheorem{hypothesis}[theorem]{Hypothesis}
\newtheorem{conjecture}[theorem]{Conjecture}
\theoremstyle{remark}
\newtheorem{remark}[theorem]{Remark}
\newcommand{\Q}{\mathbb Q}
\newcommand{\Z}{\mathbb Z}
\newcommand{\R}{\mathbb R}
\newcommand{\C}{\mathbb C}
\newcommand{\PP}{\mathbb P}
\newcommand{\OO}{\mathcal O}
\newcommand{\xx}{\mathbf x}
\newcommand{\yy}{\mathbf y}
\newcommand{\uu}{\mathbf u}
\newcommand{\vv}{\mathbf v}
\newcommand{\zz}{\mathbf z}
\newcommand{\rad}{\operatorname{rad}}
\newcommand{\ord}{\operatorname{ord}}
\newcommand{\Span}{\operatorname{span}}
\newcommand{\GL}{\operatorname{GL}}
\newcommand{\rank}{\operatorname{rank}}
\newcommand{\norm}[1]{\lVert#1\rVert}

\newcommand{\logplus}{\log^+}

\title[Auxiliary vectors and determinant corrections]{Auxiliary vectors and determinant corrections in the Subspace Theorem}

\author[P.-C. Hu]{Pei-Chu Hu}
\address{School of Mathematics, Shandong University, Jinan 250100, China}
\email{pchu@sdu.edu.cn}
\author[Y. Luan]{Yongzhi Luan}
\address{School of Mathematics, Shandong University, Jinan 250100, China}
\email{luanyongzhi@email.sdu.edu.cn}

\date{\today}

\begin{document}
\begin{abstract}
We give a counterexample to Hu--Yang's Hypothesis~7.31 and prove an
auxiliary-vector theorem outside a fixed finite union of proper linear
subspaces. We recover the determinant inequality of their Theorem~7.32.
Over $\Q$ we compute the indices and least nonzero determinants for
the congruence lattices used in truncation. We determine the infimum of the full
determinant remainder over number fields. On the projective line with
split targets we compute the least positive-part error up to a bounded
term. For $0,1,\infty$ over $\Q$, a uniform sublinear bound is equivalent
to $abc$.
We prove a sharp bound for the third auxiliary minimum in a family of
general-position arrangements. We also obtain simultaneous size and
divisibility bounds when the excess orders outside a fixed set of primes
are sublinear in the height, and compute the least error up to a bounded
term for an explicit arrangement of four forms. On a rational normal
curve, truncation below the projective dimension fails outside any
finite union of proper linear subspaces.
\end{abstract}
\maketitle

\enlargethispage{6pt}
\tableofcontents

\section{Introduction}

In the counting form of Schmidt's Subspace Theorem, the multiplicities
of the linear forms are counted in full. Let $K$ be a number field and
$L_0,\ldots,L_q$ be linear forms in general position on $K^{n+1}$.
For a finite set $S$ of places containing the archimedean places and
each $\varepsilon>0$, one has
\[
 (q-n)h(P)\le\sum_{k=0}^q N_S(P,L_k)+\varepsilon h(P)+O_\varepsilon(1)
\]
outside a finite union of proper linear subspaces over that field.
Here $N_S(P,L_k)$ counts the orders outside $S$. The corresponding
inequality for holomorphic curves contains a negative Wronskian term.
In Cartan's proof, the order of the Wronskian accounts for the orders
above the truncation level, and the logarithmic derivative lemma
controls the other terms. We use Vojta's dictionary for this comparison
\cite{Vojta}.

Hu and Yang use an arithmetic determinant in their formulation of the
Subspace Theorem. They derive Theorem~7.32 from an assertion about
the existence of small independent auxiliary vectors, stated as
Hypothesis~7.31. The inequality with counting functions truncated at
level $n$ is their Conjecture~7.33 \cite[\S7.6]{HY08}. We give a
counterexample to Hypothesis~7.31 on the plane $X_1+X_2=0$. In
Section~\ref{sec:repair}, we prove that small auxiliary vectors exist
outside a finite union of proper linear subspaces that depends only on
the forms. We use the last block of the filtration of Evertse and
Ferretti and approximate the local weights by finitely many choices.
If two penultimate spaces have the same independence relations
among the restrictions of the fixed forms, the uniqueness in that
filtration forces the spaces to coincide
\cite[Lemmas~15.2, 15.4 and Theorem~16.1]{EF}. Thus we can choose
the exceptional union independently of $S$ and the error exponent.
For independence from the error exponent in Schmidt's theorem, see
Vojta's refinement \cite{Vojta89}. For $n+2$ forms we give the
hyperplanes explicitly. For the separate question of choosing just
three auxiliary rows, Theorem~\ref{thm:rank-three-endpoint} gives a
sharp exponent for a family of arrangements over number fields.

Let $\xx$ represent $P$ and let $D=\det(\xx,\yy_1,\ldots,\yy_n)$ for
an independent auxiliary frame. In Section~\ref{sec:determinant}, we
prove
\[
 (q-n)h(P)\le\sum_{k=0}^q N_S(P,L_k)-R_S(D)
                          +E_S(\xx;\yy_1,\ldots,\yy_n)+O(1).
\]
The term $R_S(D)$ counts the orders of $D$ outside $S$, and $E_S$
is a sum of positive logarithms of relative form values. With the
small auxiliary vectors just described, this gives the determinant
inequality of Theorem~7.32 without Hypothesis~7.31.

For truncation the same frame must satisfy divisibility conditions.
Over $\Q$, write $m_{k,p}=\ord_p L_k(\xx)$ for a primitive integral
$\xx$. At a prime where the maximal coefficient minors are units, we
require the $j$th row to satisfy
$\ord_p L_k(\yy_j)\ge(m_{k,p}-j)^+$. We compute the indices and the
least determinants of these congruence lattices by Smith normal form.
We also give an all-prime construction and determine the bounded
extra determinant factor for imposing exact orders on the original
good-prime support. Over number fields the corresponding
determinant image is an ideal, and the least absolute norm of a
nonzero element includes a factor from its ideal class.

If $M_n$ denotes the product of the prime powers that the determinant
must cancel, the remaining term is $E_S-(R_S(D)-\log M_n)$. To estimate
$E_S$ itself, we project the congruence lattices along $\xx$ and use their
successive minima. The quotient norm is half the spread of the relative
form values. An integer shift along $\xx$ increases the norm of a lift
by at most $1/2$. In Section~\ref{sec:optimization}, we calculate the
least full remainder by maximizing a determinant on a rational
polytope. We also obtain a formula with several places by weak
approximation.

For three rational targets, taking $P=[a:c]$ for coprime positive
integers $a+b=c$ gives $h(P)=\log c+O(1)$ and truncated counting
sum $\log\rad(abc)$. In Section~\ref{sec:abc}, we compute the least
full remainder for these triples. A uniform sublinear bound for it
is equivalent to $abc$. We also determine the least positive-part
error on a split projective line over a fixed number field
(Theorem~\ref{thm:split-line-error}). Our congruence lattice contains
the lattice of derivative values obtained from Pasten's arithmetic
derivatives. We compare the two lattices using the determinant image
computed by Laniewski and M\"uller \cite{Pasten,LM26}, and examine how
additional polynomial additivity relations affect the determinant.

We give two applications of these estimates. In
Theorem~\ref{thm:sharp-linear-truncation}, we construct a rational
normal curve on which every level below $n$ fails when the exceptional
set is a finite union of proper linear subspaces. In
Appendix~\ref{sec:simultaneous-selection}, we choose one frame that is
both small and divisible outside the exceptional union of
Theorem~\ref{thm:aux}, when the excess orders outside a fixed prime
set are sublinear in the height. We also descend frames by the trace
and estimate the least error for an explicit family of four forms.
The general level-$n$ truncated inequality still requires an estimate
for the remainder on all inputs outside the allowed exceptional set.

\section{Heights and counting functions}\label{sec:notation}

Let $K$ be a number field of degree $d$, let $M_K$ be its set of
places, and let $S\subset M_K$ be a finite subset containing all
archimedean places. If $v$ lies above $p\in M_\Q$, we put
$n_v=[K_v:\Q_p]$, where $\Q_\infty=\R$, and we normalize the scalar
absolute values by
\[
 |a|_v=|a|_{v,\mathrm{usual}}^{n_v/d},
 \qquad \prod_{v\in M_K}|a|_v=1\quad(a\in K^*).
\]
Here the usual absolute value above a rational prime $p$ extends
$|p|_p=p^{-1}$. If $\mathfrak p_v$ is the corresponding prime ideal,
then $|a|_v=(N\mathfrak p_v)^{-\ord_{\mathfrak p_v}(a)/d}$, where
$\ord_{\mathfrak p_v}$ is the integer-valued valuation and
$N\mathfrak p_v$ is the absolute ideal norm. We write $S_\infty$ for
the set of archimedean places and $\OO_{K,S}$ for the ring of elements
integral outside $S$. We also use $t^+=\max(t,0)$,
$\log^+ u=\max(0,\log u)$ for $u>0$, and $\rad(a)=\prod_{p\mid a}p$
for a nonzero integer $a$. At an archimedean place, we use the
Euclidean vector norm raised to the power $n_v/d$; at a finite place,
we use the maximum of the normalized scalar absolute values. We denote
these local vector norms by $\norm{\xx}_v$. For
$P=[\xx]\in\PP^n(K)$, we set
\[
 H(P)=\prod_{v\in M_K}\norm{\xx}_v,\qquad h(P)=\log H(P).
\]
By the product formula, both $H(P)$ and $h(P)$ are independent of the
choice of nonzero representative $\xx$. Using maximum norms at infinity
gives equivalent heights, changing the logarithmic height by a bounded
amount.

Unless stated otherwise, we assume $n\ge1$, $q\ge n$, and that
$L_0,\ldots,L_q$ are nonzero $K$-linear forms on $K^{n+1}$ in
\emph{general position}, meaning that any $n+1$ coefficient rows are
linearly independent. Let $\alpha_k$ be the coefficient row of $L_k$.
When $L_k(\xx)\ne0$, we define
\begin{align*}
 \lambda_{k,v}(P)&=\log
 \frac{\norm{\xx}_v\norm{\alpha_k}_v}{|L_k(\xx)|_v},\\
 m_S(P,L_k)&=\sum_{v\in S}\lambda_{k,v}(P),\qquad
 N_S(P,L_k)=\sum_{v\notin S}\lambda_{k,v}(P).
\end{align*}
By Cauchy--Schwarz and the ultrametric inequality, these local
functions are nonnegative. From the product formula, we have the exact
identity
\begin{equation}\label{eq:first-main}
 m_S(P,L_k)+N_S(P,L_k)=h(P)+h([\alpha_k]).
\end{equation}
Here $\lambda_{k,v}$ are local Weil functions for the hyperplanes
$L_k=0$, and $m_S$ and $N_S$ are the corresponding proximity and
counting functions. Throughout the paper, constants denoted by $C$ or
$O(1)$ may depend on $K$, $S$, the fixed forms, and any indicated
positive exponent, but not on $P$ or on the auxiliary vectors.

We note that two different heights appear in the original hypothesis.
The unnormalized local norms in \cite{HY08} are the $d$th powers of
the norms defined above, and the vector height in Hypothesis~7.31 is
\begin{equation}\label{eq:Sheight}
 H_S^{\mathrm{vec}}(\xx)=\prod_{v\in S}\norm{\xx}_v^d.
\end{equation}
This quantity depends on the representative $\xx$. For a nonzero
$S$-integral vector $\xx\in\OO_{K,S}^{n+1}$, integrality outside $S$
gives
\begin{equation}\label{eq:height-comparison}
 H_S^{\mathrm{vec}}(\xx)\ge H([\xx])^d.
\end{equation}
We keep this distinction so that the meaning of the hypothesis is not
altered.

For later use, we record that every projective point admits an integral
representative with bounded content.
\begin{lemma}\label{lem:content}
Every $P\in\PP^n(K)$ has a representative $\xx\in\OO_K^{n+1}$
such that
\[
 \sum_{v\in S}\log\norm{\xx}_v=h(P)+O(1),
\]
with a uniform constant.
\end{lemma}
\begin{proof}
Take any representative of $P$ and consider the fractional ideal
generated by its coordinates. Multiplying by a suitable element of
$K^*$, we can arrange that this ideal belongs to a fixed finite set of
integral ideal-class representatives. The resulting coordinates are
integral, and the valuations of the coordinate ideal---and hence
$-\sum_{v\notin S}\log\norm{\xx}_v$---are bounded in terms of this
fixed finite list of ideals. By the definition of $h(P)$, we get the
desired estimate.
\end{proof}

\section{Hypothesis 7.31 and an explicit counterexample}
\label{sec:counterexample}

For a linear form $L_k$ and vectors $\xx,\yy$, we write
\[
 C_k(\xx,\yy)=L_k(\xx)\yy-L_k(\yy)\xx.
\]
This is the contraction $(\xx\wedge\yy)\angle\alpha_k$ in the
convention of \cite{HY08}. When $L_k(\xx)\ne0$, we put
\begin{equation}\label{eq:HYD}
 D_k(\xx,\yy)=\sum_{v\in S}
 \left(\frac{\norm{C_k(\xx,\yy)}_v}
 {\norm{\xx}_v|L_k(\xx)|_v}\right)^d.
\end{equation}
With the exponent $d$, this is exactly the sum formed using the local
norms of \cite{HY08}.

\begin{hypothesis}[Hu--Yang, Hypothesis 7.31]
\label{hyp:HY}
For every $\varepsilon>0$ there exists a finite set
$T\subset K^{n+1}$ such that every nonzero
$\xx\in\OO_{K,S}^{n+1}\setminus KT$ admits
$\yy_1,\ldots,\yy_n\in\OO_{K,S}^{n+1}$ with
\[
 \det(\xx,\yy_1,\ldots,\yy_n)\ne0,
 \qquad
 D_k(\xx,\yy_j)\le H_S^{\mathrm{vec}}(\xx)^\varepsilon
\]
for $1\le j\le n$ and every $k$ for which $L_k(\xx)\ne0$.
Here $KT=\bigcup_{\mathbf t\in T}K\mathbf t$.
\end{hypothesis}
This is the exponentiated form of \cite[Hypothesis~7.31]{HY08}.
Its exceptional set consists of finitely many projective directions.

\begin{theorem}\label{thm:counterexample}
Hypothesis~\ref{hyp:HY} is false for $K=\Q$, $S=\{\infty,2\}$,
$n=2$, and the four forms
\[
 L_0=X_0,\qquad L_1=X_1,\qquad L_2=X_2,\qquad
 L_3=X_0+X_1+X_2.
\]
One can take $\varepsilon=1/4$.
\end{theorem}
\begin{proof}
Every three of these forms are linearly independent: for the triples
$(0,1,2)$, $(0,1,3)$, $(0,2,3)$, and $(1,2,3)$, the determinants are
$1,1,-1,1$, respectively. For an integer $m\ge3$, we put
\[
 N=2^m,\qquad \xx_m=(1,N,-N),\qquad
 W=\{(a,b,c)\in\Q^3:b+c=0\}.
\]
Then $\xx_m\in W$, and all four form values are nonzero:
\[
 (L_0(\xx_m),L_1(\xx_m),L_2(\xx_m),L_3(\xx_m))=(1,N,-N,1).
\]
Using the Euclidean norm at infinity and the maximum norm at $2$, we
have
\begin{equation}\label{eq:Hm}
 \norm{\xx_m}_\infty=H_m=\sqrt{1+2N^2},\qquad
 \norm{\xx_m}_2=1,\qquad H_S^{\mathrm{vec}}(\xx_m)=H_m.
\end{equation}
In fact, $H([\xx_m])=H_m$ as well, since every finite-place vector norm
is $1$.

Now take any $\yy=(a,b,c)\in\Z[1/2]^3$, and set $z=b+c$. Writing
$C_k=C_k(\xx_m,\yy)$, we obtain by direct calculation that
\begin{align*}
 C_0&=(0,b-Na,c+Na),\\
 C_1&=(Na-b,0,Nz),\\
 C_2&=(-Na-c,-Nz,0),\\
 C_3&=(-z,b-N(a+z),c+N(a+z)).
\end{align*}
Hence
\begin{equation}\label{eq:contraction-identities}
 C_3-C_0=C_1+C_2=-z\xx_m.
\end{equation}
We set $B=\max_{0\le k\le3}D_k(\xx_m,\yy)$, so that every local
summand in each $D_k$ lies in $[0,B]$.

At infinity, we have $L_0(\xx_m)=L_3(\xx_m)=1$. By the first identity
in \eqref{eq:contraction-identities} and the triangle inequality, we
get
\[
 |z|_\infty H_m\le\norm{C_3}_\infty+\norm{C_0}_\infty
                  \le2BH_m,
 \qquad\text{hence}\qquad |z|_\infty\le2B.
\]
At $2$, we have $|L_1(\xx_m)|_2=|L_2(\xx_m)|_2=N^{-1}$. By the second
identity in \eqref{eq:contraction-identities} and the ultrametric
inequality, we get
\[
 |z|_2\norm{\xx_m}_2
 \le\max\{\norm{C_1}_2,\norm{C_2}_2\}
 \le B\norm{\xx_m}_2/N,
 \qquad\text{hence}\qquad |z|_2\le B/N.
\]
If $z\ne0$, we write $z=2^r u$ with $r\in\Z$ and $u$ a nonzero odd
integer. Then
\[
 1\le |u|=|z|_\infty|z|_2\le\frac{2B^2}{N}.
\]
We have thus proved the uniform obstruction
\begin{equation}\label{eq:plane-obstruction}
 \yy\notin W\quad\Longrightarrow\quad
 \max_kD_k(\xx_m,\yy)\ge\sqrt{N/2}.
\end{equation}

Since $N\ge8>4\sqrt3$, equation~\eqref{eq:Hm} gives
$H_m\le\sqrt3N<N^2/4$, so
\[
 H_m^{1/4}<\sqrt{N/2}.
\]
By \eqref{eq:plane-obstruction}, every vector satisfying all four
required inequalities with $\varepsilon=1/4$ must lie in $W$. Since
$\dim W=2$, the vector $\xx_m$ and any two such auxiliary vectors are
linearly dependent.

Finally, the points $[1:2^m:-2^m]$ are pairwise distinct. For any
finite set $T\subset\Q^3$, only finitely many of these vectors belong
to $\Q T$. Hence some $m\ge3$ lies outside the asserted exceptional
set while admitting no independent auxiliary pair. This contradicts
Hypothesis~\ref{hyp:HY}.
\end{proof}

\begin{remark}\label{rem:onevector}
The obstruction above concerns completing the input vector to a basis.
For $\mathbf e_0=(1,0,0)$, which is independent of $\xx_m$, direct
calculation gives
\[
 D_0(\xx_m,\mathbf e_0)=D_3(\xx_m,\mathbf e_0)
 =\frac{\sqrt2N}{H_m}+\frac1N,\qquad
 D_1(\xx_m,\mathbf e_0)=D_2(\xx_m,\mathbf e_0)=\frac1{H_m}+1.
\]
These values are at most $2$, so this example does not contradict the
corresponding one-vector assertion. Moreover,
\eqref{eq:plane-obstruction} rules out any fixed constant multiple of
$H_m^\varepsilon$ for $\varepsilon<1/2$. Notice that the exceptional
plane $W$ is essential, as it is not one of the four hyperplanes
$L_k=0$.
\end{remark}

\section{The Subspace Theorem and the repaired auxiliary theorem}
\label{sec:repair}

We first recall Schmidt's Subspace Theorem in its counting-function
form; see \cite[Theorem~7.11]{Vojta}.
\begin{theorem}[Schmidt's Subspace Theorem, counting form]
\label{thm:classical-ST}
For every $\varepsilon>0$ there is a finite union $Z$ of proper
$K$-linear subspaces of $K^{n+1}$, containing all $\ker L_k$, such
that for $P\in\PP^n(K)\setminus\PP(Z)$,
\begin{equation}\label{eq:ST}
 \sum_{k=0}^q m_S(P,L_k)\le(n+1+\varepsilon)h(P)+O(1).
\end{equation}
Equivalently, by \eqref{eq:first-main},
\[
 (q-n)h(P)\le\sum_{k=0}^qN_S(P,L_k)+\varepsilon h(P)+O(1).
\]
\end{theorem}
Here $\PP(Z)$ denotes the union of the projectivizations of the
components of $Z$. Since each proper linear subspace is contained in a
$K$-hyperplane, we may also take the exceptional set to be a finite
union of hyperplanes. Below, we deduce \eqref{eq:ST} via our
determinant argument from an established parametric form of the
Subspace Theorem. We begin by stating the consequence of that theorem
needed to construct the auxiliary vectors.

Put $N=n+1$. For each $v\in S$, fix a basis $L_{v,1},\ldots,L_{v,N}$
of $(K^N)^*$ and real weights $c_{v,k}$ with $\sum_k c_{v,k}=0$. For
$Q\ge1$, we set
\begin{equation}\label{eq:twisted-length}
 f_{c,Q}(\uu)=\prod_{v\in S}\max_{1\le k\le N}
                   Q^{-c_{v,k}}|L_{v,k}(\uu)|_v.
\end{equation}
We define its successive infima $\lambda_1\le\cdots\le\lambda_N$ on
$\OO_{K,S}^N$ using linear independence over $K$: namely, $\lambda_j$
is the infimum of all $t>0$ for which there exist $j$ linearly
independent vectors of length at most $t$.

We extend the local systems outside $S$ by the coordinate forms with
zero weights. The corresponding projective twisted height is
\[
 \mathcal H_{c,Q}(\uu)=f_{c,Q}(\uu)
              \prod_{v\notin S}\max_l|u_l|_v.
\]
This also defines an absolute height on $\overline{\Q}^N$: over an
extension $E/K$, for $w\mid v$ we use the same forms and the weights
$c_{w,k}=[E_w:K_v]c_{v,k}/[E:K]$, together with the normalized absolute
values of $E$. The resulting value is independent of $E$. We denote its
absolute successive infima, with independence over $\overline{\Q}$, by
$a_1\le\cdots\le a_N$.

\begin{theorem}[Evertse--Ferretti]\label{thm:parametric}
For these fixed systems and weights,
\begin{equation}\label{eq:absolute-product}
 \prod_{j=1}^N a_j(c,Q)\ge N^{-N/2}\Delta,
 \qquad
 \Delta=\prod_{v\in S}|\det(L_{v,1},\ldots,L_{v,N})|_v>0.
\end{equation}
There are a proper $K$-subspace $T\subset K^N$ and a real $\beta$
such that, for every $\rho>0$ and all sufficiently large $Q$,
\begin{equation}\label{eq:EF-last}
 a_N(c,Q)\le Q^{\beta+\rho},\qquad
 \mathcal H_{c,Q}(\xx)\ge Q^{\beta-\rho}
                       \quad(\xx\in K^N\setminus T).
\end{equation}
The subspace $T=\{0\}$ is permitted.
\end{theorem}
Here the product bound is \cite[Proposition~9.2]{EF}. We take $T$ to be
the penultimate space in the Evertse--Ferretti filtration and write
$r=\dim T$; this subspace is defined over $K$. With the weight $w$
used below, the exponent in the last block is
$\beta=-(w(\overline{\Q}^N)-w(T))/(N-r)$. Equation~(16.2) of
\cite[Theorem~16.1]{EF} bounds every infimum $a_{r+1},\ldots,a_N$
between $Q^{\beta-\rho}$ and $Q^{\beta+\rho}$. When $r>0$, we choose
an auxiliary tolerance at most $\rho$ and strictly less than half the
gap between the last two distinct exponents, so that $a_r<a_{r+1}$ for
all sufficiently large $Q$. By \cite[Lemma~9.1]{EF}, the vectors of
twisted height strictly below $a_{r+1}$ span the space $T_r(Q)$, and
equation~(16.3) of \cite[Theorem~16.1]{EF} identifies $T_r(Q)$ with
$T$. Therefore, every vector outside $T$ has height at least
$a_{r+1}$. When $r=0$, the definition of $a_1$ yields the same
conclusion. The local bases are independent, their union is finite, and
the weights have finite support with placewise sum zero, as required.

We now record explicitly the passage to vectors in the ground field.
\begin{lemma}\label{lem:last}
For every fixed system and fixed weight array as above and every
$\rho>0$, there are a proper $K$-subspace $T$ and constants $C,Q_0$
such that
\begin{equation}\label{eq:last}
 \lambda_N(c,Q)\le C Q^{2\rho}f_{c,Q}(\xx)
 \quad\text{for }Q\ge Q_0,
 \quad\xx\in\OO_{K,S}^N\setminus T.
\end{equation}
\end{lemma}
\begin{proof}
We first prove the geometry-of-numbers bound
\begin{equation}\label{eq:integral-product}
 \prod_{j=1}^N\lambda_j(c,Q)\le C_0,
\end{equation}
uniformly in $Q$ for the fixed local bases. At each finite place
$v\in S$, we impose $|L_{v,k}(\uu)|_v\le Q^{c_{v,k}}$, and outside $S$
we impose integrality. These conditions define a full lattice
$\Lambda_Q$ in the Minkowski space
$\prod_{v\mid\infty}K_v^N\simeq\R^{Nd}$. Let $B_Q$ be the symmetric
convex body defined by the same inequalities at the infinite places.
Replacing a finite-place radius by the nearest allowed valuation
changes the local volume by a bounded factor. Since
$\sum_k c_{v,k}=0$ and all coefficient determinants are fixed, the
ratio $\operatorname{vol}(B_Q)/\operatorname{covol}(\Lambda_Q)$ is
bounded above and below independently of $Q$.

Let $\mu_1\le\cdots\le\mu_{Nd}$ be the ordinary real successive minima
of $B_Q$ with respect to $\Lambda_Q$. By Minkowski's second theorem,
we have $\prod_l\mu_l\le C_1$. Among $d(j-1)+1$ vectors linearly
independent over $\Q$, at least $j$ are independent over $K$, because
a $K$-subspace of dimension $j-1$ has $\Q$-dimension $d(j-1)$. Any
vector in $tB_Q\cap\Lambda_Q$ satisfies $f_{c,Q}\le t$: each infinite
local factor is at most $t^{n_v/d}$, the finite factors are at most
$1$, and $\sum_{v\mid\infty}n_v/d=1$. Hence we get
\[
 \lambda_j\le\mu_{d(j-1)+1},\qquad
 \prod_{j=1}^N\lambda_j^d
 \le\prod_{l=1}^{Nd}\mu_l\le C_1,
\]
passing to infima if necessary. This proves \eqref{eq:integral-product}.

For any $S$-integral vector $\uu$, we have
$\mathcal H_{c,Q}(\uu)\le f_{c,Q}(\uu)$, and thus $a_j\le\lambda_j$
for every $j$. Combining \eqref{eq:absolute-product} and
\eqref{eq:integral-product}, we obtain
\[
 1\le\frac{\lambda_j}{a_j}
 \le\prod_{l=1}^N\frac{\lambda_l}{a_l}\le C_2.
\]
Finally, by \eqref{eq:EF-last}, we have
\[
 \lambda_N\le C_2 a_N\le C_2 Q^{\beta+\rho}
 \le C_2 Q^{2\rho}\mathcal H_{c,Q}(\xx)
 \le C_2 Q^{2\rho}f_{c,Q}(\xx)
\]
for all $\xx\in\OO_{K,S}^N\setminus T$ and $Q\ge Q_0$. This finishes
the proof.
\end{proof}

\begin{theorem}\label{thm:aux}
There is a finite union $Z$ of proper $K$-linear subspaces,
depending only on the fixed forms and containing all $\ker L_k$,
such that for every finite $S$ containing the infinite places and
every $\eta>0$ there is a constant $C$ for which every
$\xx\in\OO_{K,S}^{n+1}\setminus Z$
admits $\yy_1,\ldots,\yy_n\in\OO_{K,S}^{n+1}$ satisfying
\begin{equation}\label{eq:small-frame}
 \det(\xx,\yy_1,\ldots,\yy_n)\ne0,\qquad
 |L_k(\yy_j)|_v\le C H([\xx])^\eta|L_k(\xx)|_v
\end{equation}
for every $v\in S$, $0\le k\le q$, and $1\le j\le n$.
\end{theorem}
\begin{proof}
We first choose $Z$ independently of $S$ and the weights. For an
$r$-dimensional subspace $U$ of $\overline{\Q}^N$, we record the set
\[
 \mathcal B(U)=\{I\subset\{0,\ldots,q\}:\#I=r,
                      (L_k|_U)_{k\in I}\text{ are independent}\}.
\]
For local bases chosen from the fixed family at places in $S$ and for
given weights, the local weight of $U$ is
\[
 w_v(U)=\min\left\{\sum_{k\in J}c_{v,k}:\#J=r,
                      (L_{v,k}|_U)_{k\in J}\text{ are independent}\right\},
 \qquad w(U)=\sum_v w_v(U),
\]
where the weights outside $S$ are zero. By
\cite[Lemmas~15.2 and 15.4]{EF}, the penultimate filtration space $T$
is the unique proper subspace of minimum dimension among the
minimizers of
\[
 \frac{w(\overline{\Q}^N)-w(U)}{N-\dim U},
\]
and it is defined over $K$. If $\dim U=\dim T$ and
$\mathcal B(U)=\mathcal B(T)$, then $w(U)=w(T)$ for this local system,
so uniqueness implies $U=T$. Notice that this comparison still applies
even if $U$ originally arose from a different choice of $S$, local
bases, or weights. Since the nonempty set $\mathcal B(U)$ has at most
$2^{\binom{q+1}{r}}-1$ possibilities in dimension $r$, all possible
nonzero penultimate spaces form a finite collection. We let $Z$ be
their union together with all $\ker L_k$. Then $Z$ has at most
\[
 q+1+\sum_{r=1}^{N-1}\left(2^{\binom{q+1}{r}}-1\right)
\]
components (we do not claim this bound is sharp).

Now we fix $S$ and $\eta$, and exclude all $\ker L_k$. At each
$v\in S$, we choose the $N=n+1$ forms with smallest $|L_k(\xx)|_v$,
breaking ties arbitrarily, and denote them by
$L_{v,1},\ldots,L_{v,N}$. They form a basis. We define
\[
 A_{v,k}(\xx)=
 \frac{\bigl(\prod_{l=1}^N|L_{v,l}(\xx)|_v\bigr)^{1/N}}
 {|L_{v,k}(\xx)|_v},\qquad
 f_{\xx}(\uu)=\prod_{v\in S}\max_k A_{v,k}(\xx)|L_{v,k}(\uu)|_v.
\]
Clearly, $\prod_k A_{v,k}(\xx)=1$.

Put $Q=H([\xx])$, and suppose for the moment that $Q\ge e$. For each
fixed form, the local upper bound and the product formula give
\begin{equation}\label{eq:Liouville}
 C_3^{-1}Q^{-1}\le\frac{|L_k(\xx)|_v}{\norm{\xx}_v}\le C_3
 \qquad(v\in S).
\end{equation}
Indeed, the product of these ratios over all places is $Q^{-1}$, while
the product of their upper bounds away from any single place is
uniformly bounded. It follows that
$|\log A_{v,k}(\xx)|\le\log Q+O(1)$. Therefore, the arrays
\[
 c_{v,k}(\xx)=-\frac{\log A_{v,k}(\xx)}{\log Q}
\]
lie in a fixed compact subset of the real vector space defined by
$\sum_k c_{v,k}=0$.

Let $s=\#S$, and choose a finite $\tau$-net in this compact set for a
small $\tau>0$. If $c$ is a net point within $\tau$ of $c(\xx)$ in
every coordinate, then
\begin{equation}\label{eq:mesh}
 Q^{-s\tau}f_{c,Q}(\uu)\le f_{\xx}(\uu)
                         \le Q^{s\tau}f_{c,Q}(\uu).
\end{equation}
The same comparison holds for successive infima. Since there are only
finitely many choices of the local bases and of the net point, we apply
Lemma~\ref{lem:last} to each combination. All resulting exceptional
subspaces lie in the preselected union $Z$. Letting $Q_0$ be the
largest of the finitely many height thresholds, we obtain for $Q\ge Q_0$
that
\begin{equation}\label{eq:variable-last}
 \lambda_N(f_{\xx})\le C_4 Q^{2\rho+2s\tau}f_{\xx}(\xx).
\end{equation}
We choose $\rho,\tau>0$ so that $\gamma=2\rho+2s\tau\le s\eta$. By
the definition of the last infimum (without needing attainment), we
pick a $K$-basis $\uu_1,\ldots,\uu_N$ in $\OO_{K,S}^N$ such that
$f_{\xx}(\uu_j)\le2\lambda_N(f_{\xx})$.

Set
\[
 M_v(\uu)=\max_{1\le k\le N}
              \frac{|L_{v,k}(\uu)|_v}{|L_{v,k}(\xx)|_v}.
\]
Cancelling the common geometric means, we get
\[
 \prod_{v\in S}M_v(\uu_j)
 =\frac{f_{\xx}(\uu_j)}{f_{\xx}(\xx)}\le C_5 Q^\gamma.
\]
By the $S$-unit theorem,
$\{(\log|u|_v)_{v\in S}:u\in\OO_{K,S}^*\}$ is a full lattice in the
hyperplane $\sum_v t_v=0$. We multiply each $\uu_j$ by a suitable
$S$-unit so that its vector of logarithms lies within a fixed distance
of their common mean. The resulting basis remains linearly independent
and $S$-integral, and satisfies
\[
 M_v(\uu_j)\le C_6 Q^{\gamma/s}\le C_6 Q^\eta
 \quad(v\in S).
\]

Any unselected form is a fixed linear combination of the selected
basis, and its value at $\xx$ is at least every selected value at that
place. By the local triangle inequality, its relative value at $\uu_j$
is bounded by a constant multiple of $M_v(\uu_j)$, with uniform
constants because there are only finitely many bases. Expressing $\xx$
in the basis $\uu_1,\ldots,\uu_N$ and omitting one basis vector whose
coefficient is nonzero, we obtain $n$ vectors satisfying
\eqref{eq:small-frame}.

Finally, by Northcott's theorem, only finitely many projective
directions lie below the height threshold $Q_0$. For each such
direction outside $Z$, we pick an index $\ell$ with $x_\ell\ne0$ and
take the $N-1$ vectors $x_\ell\mathbf e_j$ ($j\ne\ell$). These vectors
are $S$-integral and have determinant $\pm x_\ell^N\ne0$ with $\xx$.
Since the ratios $|x_\ell L_k(\mathbf e_j)/L_k(\xx)|_v$ are constant on
each projective direction, we can handle all remaining directions by
increasing $C$ without enlarging $Z$. This finishes the proof.
\end{proof}

We note that neither an effective bound for $C$ nor uniformity of $C$
as $\eta\to0$ follows from this argument.

\begin{corollary}\label{cor:explicit-Z}
Suppose there are exactly $N+1=n+2$ forms. Write
$L_N=\sum_{k=0}^{N-1}a_kL_k$; general position gives $a_k\ne0$.
In Theorem~\ref{thm:aux} one can take
\[
 Z=\bigcup_{\varnothing\ne I\subseteq\{0,\ldots,N-1\}}
               \ker\left(\sum_{k\in I}a_kL_k\right),
\]
a union of at most $2^N-1$ hyperplanes.
\end{corollary}
\begin{proof}
For the forms $X_0,\ldots,X_{N-1},\sum_kX_k$, every penultimate
filtration space is cut out by sums over nonempty disjoint subsets of
coordinates by \cite[Lemma~15.3]{EF}, and is therefore contained in one
of the indicated hyperplanes. The proof of Theorem~\ref{thm:aux},
including its bounded-height step, applies with this union.

For the original forms, we take a common nonzero scalar multiple of the
coordinate change $B\xx=(a_kL_k(\xx))_k$ so that $B$ is integral; then
$B\xx$ is $S$-integral. We choose $d\in\OO_K\setminus\{0\}$ such that
$dB^{-1}$ is integral, and pull the resulting auxiliary vectors back by
$dB^{-1}$. Then relative form values change only by fixed factors
$|d|_v$, projective heights remain comparable, and linear independence
is preserved. When we pull back the hyperplanes defined by nonempty
sums of coordinates, we obtain exactly the stated union.
\end{proof}
For the four forms of Theorem~\ref{thm:counterexample}, this union is
\[
 \{X_0X_1X_2(X_0+X_1)(X_0+X_2)(X_1+X_2)
                          (X_0+X_1+X_2)=0\}.
\]
Thus seven explicit planes suffice, including the necessary plane
$W=\{X_1+X_2=0\}$ found in our counterexample.

\begin{corollary}\label{cor:minimal-seven}
For these four forms over $\Q$, $S=\{\infty,2\}$, and any fixed
$0<\eta<1/2$, the seven-plane union above is the smallest, by
inclusion, finite union of proper rational subspaces containing
the four form kernels and admitting \eqref{eq:small-frame} with
a constant uniform in $\xx$.
\end{corollary}
\begin{proof}
From the coordinate-form estimates in \eqref{eq:small-frame}, we have
$\norm{\yy}_v\le CH^\eta\norm{\xx}_v$ at both places. By the
contraction identity, we then get $D_k(\xx,\yy)\le3CH^\eta$. By
\eqref{eq:plane-obstruction}, for the family $\xx_m=(1,2^m,-2^m)$,
every such auxiliary vector lies in $W$ once $m$ is sufficiently large.
Hence all sufficiently large $\xx_m$ must lie in the exceptional union.
Any proper subspace not containing $W$ meets $W$ in at most a line,
which contains at most one of these projective directions; therefore
one component must equal $W$. By permuting the three coordinates, we
see that the other two pair-sum planes are also required. Together with
the four form kernels, this proves necessity. Sufficiency follows from
Corollary~\ref{cor:explicit-Z}.
\end{proof}

\begin{corollary}[Replacement for Hypothesis 7.31]\label{cor:HYrepair}
Hypothesis~\ref{hyp:HY} becomes a theorem if its exceptional set
$KT$ is replaced by a finite union of proper $K$-linear subspaces,
which may include the hyperplanes $L_k=0$.
\end{corollary}
\begin{proof}
We take $\eta=\varepsilon/2$ in Theorem~\ref{thm:aux}. Inverting a
basis of coefficient rows, we have
$\norm{\yy_j}_v\le C H([\xx])^\eta\norm{\xx}_v$. Together with
\eqref{eq:small-frame} and the contraction identity, we get
\[
 D_k(\xx,\yy_j)\le C' H([\xx])^{d\eta}.
\]
For sufficiently large $H([\xx])$, this is at most
$H([\xx])^{d\varepsilon}$, and hence at most
$H_S^{\mathrm{vec}}(\xx)^\varepsilon$ by
\eqref{eq:height-comparison}. Adding the finitely many remaining
projective directions to the exceptional union, we finish the proof.
\end{proof}

\section{A sharp rank-three endpoint}\label{sec:rank-three-endpoint}

Fix a number field $K$ of degree $d$, a finite set $S\supset S_\infty$ of $s\ge2$ places, an integer $c\ge2$, and $m=3c+2$ linear forms in general position on $K^N$, where $N=2c+2$. Here general position means that every $N$ forms are linearly independent. We write $\mathcal O_S$ for the ring of $S$-integers, use the product-formula absolute values $|a|_v=|a|_{\rm usual}^{[K_v:\mathbb Q_p]/d}$, and take the coordinate maximum with this normalization for vector norms (using Euclidean norms at infinity changes the estimates only by fixed factors). We put $H([x])=\prod_v\|x\|_v$, $H_0(x)=\prod_{v\in S}\|x\|_v$, and $\mathcal H(x)=H_0(x)^d$. Note that only $H([x])$ is invariant under scaling the representative by an arbitrary nonzero scalar. Here and below we set $p=\infty$ at an archimedean place, and in this section we write $h_0=\log H_0(x)$.

We define the cost of an $S$-integral row $y$ by
\begin{equation}
 B_x(y)=\max_{k:L_k(x)\ne0}\sum_{v\in S}
 \left(\frac{\|L_k(x)y-L_k(y)x\|_v}{\|x\|_v|L_k(x)|_v}\right)^d.
\end{equation}
The third minimum $\lambda_3(x)$ is the infimum of the largest cost among three rows linearly independent modulo $Kx$. Note that a form vanishing at $x$ imposes no tangency condition.

\begin{theorem}\label{thm:rank-three-endpoint} There is a constant $C=C(K,S,L)$ such that for every nonzero $x\in\mathcal O_S^N$,
\begin{equation}
 \lambda_3(x)\le C H([x])^{d/(2s)}\le C\mathcal H(x)^{1/(2s)}.
\end{equation}
For each such arrangement there is a sequence of distinct projective directions, of unbounded height, with $\lambda_3(x)\gg\mathcal H(x)^{1/(2s)}$. Thus the endpoint is attained as a uniform bound and its exponent is sharp even after finitely many directions are omitted. The constant in the upper bound uses the Subspace Theorem and is not made effective.

\end{theorem}

For $K=\mathbb Q$, $c=2$, and $s=4$, the bound is $C H^{1/8}$, while $c=3$ gives $(n,m,j)=(7,11,3)$. To prove Theorem~\ref{thm:rank-three-endpoint}, we combine the fixed-weight last-minimum lemma with the two quotient estimates proved in Section~\ref{sec:rank3-volume-bounds}.

\subsection{Coordinates and the internal basis}\label{sec:rank3-internal}

We apply the evaluation map $x\mapsto(L_k(x))_k$. Its image $V=\ker A\subset K^m$ has dimension $N$, and every $c$ columns of the $c\times m$ matrix $A$ are linearly independent by complementary minors. Each fixed linear isomorphism and its inverse change local norms only by fixed factors. Clearing a common denominator in the evaluation map and one in its inverse on $V$, we see that constructing integral rows in evaluation coordinates and pulling them back costs only a fixed factor, and projective heights change by bounded factors (including outside $S$). By the same reasoning in reverse, we can also transfer lower bounds. From now on, $x_k$ denotes an evaluation coordinate, and $\|x\|_v$ denotes the maximum of their normalized absolute values.

We first consider $x\in V\cap\mathcal O_S^m$ of full support, meaning $x_k\ne0$ for every $k$. For any fixed subspace $F\subset V$, we write $F_v=F\otimes_K K_v$ and set
\begin{equation}
 D_{F,v}(R)=\{z\in F_v: |z_k|_v\le R |x_k|_v\text{ for all }k\}.
\end{equation}
We call $F$ \emph{full-support} if no coordinate vanishes identically on $F$. By the triangle inequality and $\|y\|_v\le R\|x\|_v$, any row lying in all these local bodies satisfies $B_x(y)\ll R^d$.

\noindent\textbf{Internal-basis input.} For a fixed full-support space $F$ and $\eta>0$, outside a finite union of proper $K$-subspaces there exists an $S$-integral $K$-basis of $F$ lying in all $D_{F,v}(C H([x])^\eta)$. This holds even when the restricted coordinates repeat or satisfy linear dependencies.

Let us verify this claim. In dimension one, we multiply a fixed generator by a nonzero coordinate of $x$ and clear its fixed denominators to get the required basis with bounded ratios. In higher dimension, we choose fixed coordinates on $F$ and clear the bounded denominators for points and output basis vectors. At each $v$, we list the coordinates in order of increasing $|x_k|_v$ and retain a coordinate form precisely when its restriction to $F$ is linearly independent of the previously retained forms. Every skipped form lies in the span of earlier retained forms, so the ratio bounds for the retained forms control all coordinates, with constants depending only on finitely many systems. For the resulting local basis $M_{vk}$, we set $a_{vk}$ equal to the geometric mean of the $|M_{vl}(x)|_v$ divided by $|M_{vk}(x)|_v$; then $\prod_k a_{vk}=1$ at each place. Put $Q=H([x])$. Using the product formula together with the fixed local upper bounds for all nonzero forms at the other places, we have $|\log a_{vk}|\le \log Q+O(1)$. For large $Q$, we approximate $-\log a_{vk}/\log Q$ to precision $\tau$ by finitely many mesh arrays of placewise sum zero.

For each fixed mesh array $b$, Lemma~\ref{lem:last} bounds the last ground-field $S$-integral product minimum for $\prod_{v\in S}\max_k |M_{vk}(z)|_v Q^{-b_{vk}}$ by $C Q^{2\rho}$ times the same length at $x$, outside one proper $K$-subspace. (As in Section~\ref{sec:repair}, this uses the Evertse--Ferretti last filtration block, the absolute product bound, and Minkowski's second theorem \cite[Proposition~9.2 and Sections~15--16]{EF}.) The mesh approximation costs at most $Q^{2s\tau}$ in the ratio of the two lengths. Cancelling the geometric means, we bound $\prod_v\max_k |M_{vk}(y)/M_{vk}(x)|_v$ for each vector of a basis. Since the log-unit lattice is cocompact in the hyperplane of sum zero, we can balance each basis vector by an $S$-unit. We then choose $\rho,\tau>0$ with $2\rho+2s\tau\le s\eta$. Finally, there are only finitely many projective directions of bounded height, and on each of them a fixed basis multiplied by any fixed nonzero coordinate of $x$ suffices. This proves the internal-basis input with finitely many exceptional subspaces for fixed $S$ and $\eta$.

\subsection{Which spaces need another row?}

We start on $V$, and on each exceptional subspace we repeat the construction of Section~\ref{sec:rank3-internal}, discarding subspaces without full support in this part of the proof. On a subspace $F$ of dimension $w$, we put
\begin{equation}
 E_F=\{a\in K^m:\operatorname{diag}(a)F\subset V\}.
\end{equation}
Since this imposes at most $cw$ linear constraints, we have $\dim E_F\ge m-cw$. After clearing denominators, a fixed basis of multipliers yields integral rows $\operatorname{diag}(a)x$ with bounded relative coordinates, and evaluation at a full-support point $x$ is injective on $E_F$. We set
\[
 F'=\{z\in F:\operatorname{diag}(a)z\in F\text{ for every }a\in E_F\}.
\]
Testing the fixed basis of $E_F$ shows that $F'$ is defined by linear equations. If $F'\ne F$, we also recurse on $F'$; at every point of $F\setminus F'$, one of the chosen multiplier rows is transverse to $F$. Each recursive step decreases the dimension with finite branching. We work on a resulting piece in its fixed $F$, taking $\eta=1/(2s)$.

If $w\ge4$, then the internal basis already provides three rows independent modulo $x$. If $w\le2$, then the multiplier rows span a space of dimension at least $c+2\ge4$ (including $w=1$, where no internal rows are needed). When $w=3$, any transverse multiplier together with the internal basis finishes the proof. The only remaining case is $W=F$ of dimension three that is stable under every member of $E_W$. Here $\dim E_W\ge2$ and $E_W$ contains the constants. A nonconstant diagonal element splits $W$ into eigenspaces supported on its disjoint level sets. By full support, each eigenspace is nonzero and requires at least $c+1$ coordinates, since no $c$ columns of $A$ are dependent. Because $3(c+1)>m$, there are exactly two level sets: one eigenspace is a line $W_1=Ku$ and the other is a plane $W_2$. The vector $u$ has full support in its block $I$. Write $V_I=V\cap K^I$. If $V_I$ contained a vector $b\notin Ku$, then the multiplier with entries $b_k/u_k$ on $I$ and zero elsewhere would send $u$ to $b$ and annihilate $W_2$, contradicting the stability of $W$. Hence we get
\begin{equation}
 W=V_I\oplus W_2,\quad |I|=c+1,\quad |J|=2c+1,\quad
 W_2\subset V_J,\quad J=I^{\rm c}.
\end{equation}
Indeed, $\dim V_I=|I|-c=1$ by the independence of the $c$-column minors. The intermediate space $P=V_I\oplus V_J$ has dimension $c+2$, so $\dim(P/W)=c-1$ and $\dim(V/W)=2c-1$.

\subsection{Producing an integral lift from quotient volume}\label{sec:rank3-lift}

Let $W\subset F$ be fixed $K$-subspaces with $\rho=\dim F-\dim W>0$. For a subspace $E$, we put
\begin{equation}
 b_{E,v}=\min_{I'\ {\rm coordinate\ basis\ of}\ E^*}\ \prod_{k\in I'} |x_k|_v .
\end{equation}
With fixed Haar measures, we have $\operatorname{vol}D_{E,v}(R)\asymp R^{d\dim E} b_{E,v}^d$ for every $R>0$. Indeed, the greedy minimum-product basis cuts out a box, and a fixed-factor contraction of this box enforces every skipped inequality via its linear dependence on earlier forms. Each normalized radius $r$ contributes a factor comparable to $r^d$ at real, complex, and finite places (at a finite place, the rounding loss is bounded by a power of the fixed residue cardinality), and all basis determinants range over finite fixed sets.

Suppose that an $S$-integral $K$-basis of $W$ lies in the boxes of radius $C_0R$ at $x$. We claim that if
\begin{equation}
 R^{s\rho}\prod_{v\in S} b_{F,v}/b_{W,v}\ \gg 1, \label{eq:rank3-volume}
\end{equation}
where the implied lower bound is a fixed positive constant, then there exists a row in $F\setminus W$ of radius $C_1 R$, where the constants may depend on the spaces, $S$, $K$, $C_0$, and the lower bound.

To prove this claim, we project the local boxes to $F_v/W_v$ using compatible Haar measures. By subtraction, each nonempty fiber is contained, after translation by one of its points, in $D_{W,v}(C R)$. Integrating over the fibers bounds the projected volume \emph{from below} by a fixed multiple of $R^{d\rho}(b_{F,v}/b_{W,v})^d$. Next, we fix a $K$-basis of a complement to $W$ with integral coordinates in $F$. Its images generate a diagonal copy of $\mathcal O_S^\rho$, which is a cocompact lattice in the product of the local quotients. Enlarging $R$ by a fixed constant, we see from \eqref{eq:rank3-volume} that the product of projected boxes, even at half the enlarged ordinary archimedean radii, has volume strictly greater than the lattice covolume. Integrating over a fundamental domain shows that two distinct points coincide modulo the lattice, so their difference gives a nonzero lattice class in the projections of the enlarged boxes (the finite-place projections are additive subgroups, and taking differences at infinity costs only a fixed factor).

Using the chosen complement, we lift that class to an integral global vector $y^0$. At each $v$, we pick a local lift $y_v$ in the enlarged box and write $y^0-y_v=\sum_l t_{lv} e_l$ in the small global basis of $W$. For each $l$, cocompactness of $\mathcal O_S$ in $\prod_{v\in S}K_v$ gives $t_l\in\mathcal O_S$ with $|t_l-t_{lv}|_v\ll1$ for all $v\in S$. Then $y^0-\sum_l t_l e_l$ is integral, transverse to $W$, and locally of radius $O(R)$. Notice that this proof uses neither a small index for the internal basis nor freeness of the full integral quotient module, and the complement lattice is chosen once for each fixed pair of spaces.

\subsection{The two volume bounds}\label{sec:rank3-volume-bounds}

In the split case, we write
\begin{equation}
\begin{gathered}
 a_v=\max_{k\in I}|x_k|_v,\quad p_v=\max_{k\in J}|x_k|_v,\\
 U=\sum_v\log a_v,\quad P_0=\sum_v\log p_v,\quad h_0=\sum_v\log\max(a_v,p_v).
\end{gathered}
\end{equation}
Here and below, these sums run over $v\in S$. By comparison with a nonzero integral coordinate and the product formula, we have $U,P_0\ge0$. Moreover, all coordinate sizes on $I$ are comparable to $a_v$ up to fixed factors.

We group the $2c+1$ restricted binary coordinate forms on $W_2$ into $r$ distinct proportionality classes of sizes $t_l$, with representative absolute values $g_{lv}=|x_{k_l}|_v$. If $t_l$ forms vanish on a line in $W_2$, then the support of that line has size at most $2c+1-t_l$, which forces $t_l\le c$ and hence $r\ge3$. Every pair of representatives forms a basis of $W_2^*$. In particular, all except possibly the smallest representative have size $\asymp p_v$ uniformly on this stratum, and the least basis product for $W$ is comparable to $a_v$ times the two smallest \emph{distinct-class} representative sizes.

We now prove two global determinant estimates:
\begin{equation}
\begin{split}
 \sum_v\log(b_{P,v}/b_{W,v}) &\ge (r-2-c)P_0-O(1),\\
 \sum_v\log(b_{V,v}/b_{W,v}) &\ge cU+(r-2)P_0-c h_0-O(1). \label{eq:rank3-bounds}
\end{split}
\end{equation}
For the first estimate, any basis on the $J$-block of $P$ omits $c$ indices, whose omitted product is at most $p_v^c$, while the $I$-block cancels against the line in $W$. Dividing the product of the $J$-coordinates by the smallest two distinct-class sizes leaves, up to fixed factors,
\begin{equation}
 \prod_{l=1}^r g_{lv}^{t_l-1}\,
 \prod_{\text{remaining }r-2\text{ classes}}g_{lv}.
\end{equation}
The second product is $\asymp p_v^{r-2}$. Although the first product may be small at an individual place, its product over $S$ is at least $1$ because each representative is a fixed nonzero $S$-integral coordinate of $x$. For the second estimate, every basis of $V$ omits $c$ coordinates of size at most $\max(a_v,p_v)$. The product on $I$, divided by its line contribution, is $\asymp a_v^c$, and we apply the same calculation on $J$. This proves \eqref{eq:rank3-bounds} for arbitrary $s$.

We take $R=\exp(h_0/(2s))$, so that the internal basis on $W$ fits inside radius $C R$. If $P_0\le h_0/2$, we use $F=P$ (of quotient rank $c-1$), and the first bound in \eqref{eq:rank3-bounds} is at least $-(c-1)h_0/2-O(1)$. If $P_0\ge h_0/2$, we use $F=V$ (of quotient rank $2c-1$), and the second bound is at least $-(2c-1)h_0/2-O(1)$. In either case, \eqref{eq:rank3-volume} holds (including at equality). Two internal rows independent modulo $x$, together with the lifted row, give the theorem for full support with $H_0$ in the bound. In the block-size $(3,5)$ case with $r\ge4$, the first bound is already $\ge-O(1)$. To get any prescribed small positive exponent on this $W$, we apply the internal-basis input afresh with exponent $\eta>0$ and take $R=H_0(x)^\eta$ in the quotient $P/W$. Since $H_0(x)\ge1$ and $\prod_{v\in S}b_{P,v}/b_{W,v}\gg1$, condition \eqref{eq:rank3-volume} holds. The cost is $O(R^d)$, so we may choose $\eta$ to be the desired exponent divided by $d$. The new exceptional subspaces in $W$ have dimension at most two, and on their full-support points the multiplier argument gives at least $m-2c=c+2\ge4$ independent rows of bounded relative size. Thus the subpower bound holds on the entire full-support part of this $W$, with constants depending on the chosen exponent; no binary approximation estimate is needed at the endpoint.

\subsection{Zeros and projective normalization}

Suppose now that $z\ge1$ coordinates vanish, and keep only the active forms. If $z<c$, the active forms still span and lie in general position in dimension $N$, with codimension $c'=c-z$. We successively extend a span of dimension $j=1,2,3$ containing $x$ by pinning $j$ active coordinates to zero for the new row, chosen so that the projection of the current span onto those $j$ coordinates is injective. The resulting complementary space has dimension $N-j$, and the remaining $m-z-j$ active coordinates are in general position. The minimum basis product omits $c'$ of them, so globally it is $\gg e^{-c'h_0}$ by the product formula for each nonzero coordinate. Applying the volume argument of Section~\ref{sec:rank3-lift} with zero kernel gives a nonzero row outside the old span of relative radius $O(\exp(c'h_0/(s(N-j))))$, with uniform constants from fixed coordinate choices. Since $c'/(N-3)\le(c-1)/(2c-1)<1/2$, this suffices, and norm control follows because the active forms span.

If $z\ge c$, we extend the independent active forms to a fixed basis of the dual of $K^N$ and take the dual vector basis. For each active form, we multiply its dual vector by its value at $x$; for each remaining vector, we multiply by a fixed chosen nonzero active value at $x$, and we clear fixed denominators. These $N$ vectors are linearly independent, have norm $\ll\|x\|_v$, and satisfy all active ratio bounds at radius $O(1)$. Discarding vectors, we retain three rows independent modulo $x$.

To replace $H_0$ by the projective height, we scale the coordinate ideal of $x$ to write $x=\lambda x_0$, where the integral coordinates of $x_0$ generate one of finitely many fixed integral representatives of the ideal classes. The omitted outside-$S$ norms then have a product bounded between two fixed positive constants, so $H_0(x_0)\asymp H([x])$. Choosing a fixed integer $M>0$ that clears the inverses of all representative ideals, we have $M\lambda\in\mathcal O_S$. We transfer the rows via $y=M\lambda y_0$, which changes local ratios only by $|M|_v$. This completes the proof of the upper bound in the stated normalization.

\subsection{Sharpness for every arrangement}

Cover the index set by three supports $B_1,B_2,B_3$ of size $c+1$, with a single overlap $B_1\cap B_2=\{k_*\}$ and with $B_3$ disjoint from $B_1\cup B_2$. Each block has a full-support integral circuit vector $v_l$ spanning its kernel, and these three vectors are linearly independent because of their private coordinates. We put
\begin{equation}
 x(t)=v_1+t v_2+t^2 v_3,\quad
 t=\epsilon^u,\quad T=\prod_{v\in S}\max(1,|t|_v),
\end{equation}
where $\epsilon$ is any infinite-order $S$-unit (which exists since $s\ge2$). Then $T\to\infty$, and $H_0(x(t))\asymp T^2$ by looking at private coordinates in blocks $1$ and $3$. Comparing private coordinates on blocks $1$ and $2$ shows that the projective directions are pairwise distinct. Moreover, a private coordinate of $v_1$ is a fixed nonzero $S$-integer, so its absolute values outside $S$ bound the outside-$S$ vector norms from below by a fixed positive product. Hence $H([x(t)])\gg H_0(x(t))\asymp T^2$, and the projective heights are unbounded. We omit the at most one value of $t$ for which the overlap coordinate vanishes, and we put $W'=\langle v_1,v_2,v_3\rangle$.

For any row $y$, set $b=B_x(y)^{1/d}$. Locally there exists a scalar $\xi_v$ such that $|y_k-\xi_v x_k|_v\ll b |x_k|_v$ for every $k$: indeed, we may take $\xi_v=y_j/x_j$ at a largest coordinate $j$ and read off the $j$-component of the contraction for each $k$. Write $A_k$ for the columns of $A$, cleared to be integral. The linear map $f:y\mapsto\sum_{k\in B_3}A_k y_k$ vanishes on $x$ and equals the negative sum over the complementary block. Writing $\tau_v=|t|_v$, we get from these two expressions that
\begin{equation}
 \|f(y)\|_v\ll b\,\min(\tau_v^2,\max(1,\tau_v)).
\end{equation}
Since $t$ is a unit outside $S$, the product of these minima over $S$ is $T^{-1}$. If $f(y)\ne0$, then a nonzero integral coordinate of $f(y)$ and the product formula force $b^s\gg T$.

If $f(y)=0$, we project $\sum_{k\in B_1\setminus\{k_*\}} A_k y_k$ to $K^c/KA_{k_*}$ via a fixed integral matrix with kernel $KA_{k_*}$, and call the result $g(y)$. Then $g$ annihilates $x$ and equals the negative of the corresponding projected sum on $B_2\setminus\{k_*\}$. Hence $\|g(y)\|_v\ll b\min(1,\tau_v)$, whose product over $S$ is again $\ll b^s/T$. If both cuts vanish, then the restriction of $y$ to $B_3$ is a multiple of $v_3$, and each private-block column sum is a multiple of $A_{k_*}$. Assigning to each block its unique missing overlap entry to kill its sum, we see from $Ay=0$ that the assigned entries sum to $y_{k_*}$, so $y\in W'$. Every triple independent modulo $x$ contains a row outside $W'$, and therefore $\lambda_3(x(t))\gg T^{d/s}$. If needed, we pull the family back to the original coordinates and clear one fixed denominator for all $t$. Since $\mathcal H(x(t))=H_0(x(t))^d\asymp T^{2d}$ and $\lambda_3(x(t))\gg T^{d/s}$, the lower bound has the exact normalized size $\mathcal H(x(t))^{1/(2s)}$. This proves sharpness.

\subsection{Scope}

The estimates in this section concern the third auxiliary minimum. They settle neither a general truncated Subspace Theorem nor the simultaneous arithmetic height control needed for truncation and the $abc$ conjecture. Other ranks and other values of $m-3c$ require separate arguments.

\section{A determinant inequality and the repair of Theorem 7.32}
\label{sec:determinant}

Fix $P$ outside all the hyperplanes $L_k=0$, and let $\xx$ be the
integral representative of $P$ given by Lemma~\ref{lem:content}. For
linearly independent $S$-integral vectors $\xx,\yy_1,\ldots,\yy_n$, we
define
\begin{align}
 D&=\det(\xx,\yy_1,\ldots,\yy_n),\notag\\
 R_S(D)&=-\sum_{v\notin S}\log|D|_v\ge0,\label{eq:R}\\
 F_v(\xx,\yy)&=\max_{0\le k\le q}
                     \frac{|L_k(\yy)|_v}{|L_k(\xx)|_v},\notag\\
 E_S(\xx;\yy_1,\ldots,\yy_n)
   &=\sum_{j=1}^n\sum_{v\in S}\logplus F_v(\xx,\yy_j).\label{eq:E}
\end{align}
Notice that the determinant term depends on the chosen auxiliary
vectors rather than on $P$ alone. The nonnegativity in \eqref{eq:R}
follows from the $S$-integrality of $D$.

\begin{theorem}
\label{thm:determinant}
Suppose every $L_k(\xx)\ne0$. For every such choice of auxiliary vectors,
\begin{equation}\label{eq:determinant}
 (q-n)h(P)\le\sum_{k=0}^qN_S(P,L_k)-R_S(D)
                  +E_S(\xx;\yy_1,\ldots,\yy_n)+O(1).
\end{equation}
The constant is independent of the auxiliary vectors. Apart from the excluded
hyperplanes $L_k=0$, no exceptional set is required.
\end{theorem}
\begin{proof}
At each place $v\in S$, let $I_v$ be the set of indices of the $n+1$
smallest values $|L_k(\xx)|_v$. Inverting the corresponding
coefficient matrix gives
\[
 \norm{\xx}_v\le A_v\max_{k\in I_v}|L_k(\xx)|_v.
\]
Since there are only finitely many choices for this matrix, the
constant $A_v$ is uniform. For $k\notin I_v$, this bounds
$\lambda_{k,v}(P)$ by a constant. Let $c_I$ be the coefficient
determinant for a selected index set $I$, and set
\[
 T_I=\frac{c_I D}{\prod_{k\in I}L_k(\xx)}.
\]
This is the determinant of the matrix whose first row consists of ones
and whose $j$th auxiliary row consists of the ratios
$L_k(\yy_j)/L_k(\xx)$. Expanding this determinant, we obtain
\begin{equation}\label{eq:Tbound}
 \log|T_{I_v}|_v\le B_v+
                  \sum_{j=1}^n\logplus F_v(\xx,\yy_j),
\end{equation}
where we may take $B_v=0$ at finite places and a fixed factorial
factor at archimedean places. Using the identity defining $T_I$
together with the bounded contribution from the unselected forms, we
get
\[
 \sum_{k=0}^q\lambda_{k,v}(P)
 \le(n+1)\log\norm{\xx}_v-\log|D|_v
       +\sum_{j=1}^n\logplus F_v(\xx,\yy_j)+O_v(1),
\]
where the fixed constants absorb the coefficient norms and $|c_I|_v$.
We now sum over $v\in S$. By Lemma~\ref{lem:content} and the product
formula, we have
\[
 \sum_{k=0}^q m_S(P,L_k)
 \le(n+1)h(P)-R_S(D)+E_S+O(1).
\]
Subtracting this inequality from the sum of the identities
\eqref{eq:first-main}, we obtain \eqref{eq:determinant}.
\end{proof}

\begin{theorem}[Repaired form of Hu--Yang Theorem 7.32]
\label{thm:732repair}
There is a finite union $Z$ of proper $K$-linear subspaces, independent
of $\varepsilon$, such that for every $\varepsilon>0$ and every
$P\in\PP^n(K)\setminus\PP(Z)$, a representative as in
Lemma~\ref{lem:content} can be completed by $S$-integral vectors
to a $K$-basis satisfying
\begin{equation}\label{eq:732repair}
 (q-n)h(P)\le\sum_{k=0}^q N_S(P,L_k)-R_S(D)
                            +\varepsilon h(P)+O(1).
\end{equation}
These auxiliary vectors can be chosen to satisfy
\eqref{eq:small-frame} with $\eta=\varepsilon/(n\#S)$.
\end{theorem}
\begin{proof}
We apply Theorem~\ref{thm:aux} with $\eta=\varepsilon/(n\#S)$. For the
resulting vectors, we have
\[
 E_S\le n\#S\,\eta h(P)+O(1)\le\varepsilon h(P)+O(1).
\]
By Theorem~\ref{thm:determinant}, we obtain \eqref{eq:732repair}.
\end{proof}

\begin{corollary}
The classical Subspace Theorem in the form
\eqref{eq:ST} follows from Theorem~\ref{thm:732repair}.
\end{corollary}
\begin{proof}
We discard the nonpositive term $-R_S(D)$ and apply
\eqref{eq:first-main}.
\end{proof}

Thus we recover the determinant conclusion of Theorem~7.32 without
using Hypothesis~7.31. Under Vojta's dictionary \cite{Vojta}, the term
$-R_S(D)$ in Theorems~\ref{thm:determinant} and~\ref{thm:732repair} is
formally analogous to a negative ramification term. Here $D$ depends on
the auxiliary vectors, and the theorem asserts that suitable vectors
\emph{exist} for every input outside $Z$. Discarding $-R_S(D)\le0$
recovers Schmidt's classical Subspace Theorem. To achieve truncation,
however, one must also control the remainder for auxiliary vectors that
satisfy the required divisibility conditions; the existential statement
alone does not give this simultaneous control. In
Appendix~\ref{sec:simultaneous-selection}, we give sufficient
conditions for simultaneous control as well as a two-sided error
estimate for a four-form family.

\begin{remark}
Over $\Q$ with $S=\{\infty\}$, an existential inequality
\eqref{eq:732repair} with no further conditions on its auxiliary
vectors is equivalent to the ordinary Subspace Theorem. One direction
is the corollary above. Conversely, any primitive integral vector $\xx$
extends to a basis of $\Z^{n+1}$, whose determinant is $\pm1$ and for
which $R_S(D)=0$. Of course, this observation does not give
\eqref{eq:small-frame} for that unimodular basis, and it shows why an
unspecified negative determinant term by itself does not yield
truncation.
\end{remark}

\section{Divisibility, exact determinants, and truncation}
\label{sec:truncation}

We first recall the local Wronskian calculation behind truncation in
Cartan's second main theorem. For uses of value distribution in the
polynomial $abc$ theorem and for the role of the logarithmic derivative
in truncation, see \cite{HY02,Kobayashi02}. The several-variable
Wronskian estimate is given in
\cite[Proposition~4.10]{Fujimoto85}; see also
\cite[Corollary~1.40, Theorem~1.48 and Corollary~1.49]{HLY03}. For a
multi-index $\nu=(\nu_1,\ldots,\nu_m)\in\Z_{\ge0}^m$, we write
$|\nu|=\sum_a\nu_a$ and
$\partial^\nu=\partial_{z_1}^{\nu_1}\cdots\partial_{z_m}^{\nu_m}$.
\begin{lemma}\label{lem:analytic-Wronskian}
Let $\mathbf f=(f_0,\ldots,f_n)$ be holomorphic on a domain
$U\subset\C^m$, with no common zero. Fix multi-indices
$\nu_0=0,\nu_1,\ldots,\nu_n$, put $w=\max_j|\nu_j|$, and suppose
$W=\det(\partial^{\nu_j}f_\ell)_{0\le j,\ell\le n}$ is not identically zero.
For constant complex linear forms $L_0,\ldots,L_q$ in general
position and an irreducible analytic hypersurface $E$ in $U$,
put $m_k=\ord_E L_k(\mathbf f)$, the vanishing order at a generic
smooth point of $E$.
Then
\[
 \ord_E W\ge\sum_{k=0}^q\max\{m_k-w,0\}.
\]
\end{lemma}
\begin{proof}
At a generic smooth point of $E$, at most $n$ of the functions
$L_k(\mathbf f)$ vanish, because otherwise general position would force
every component of $\mathbf f$ to vanish there. We choose $n+1$ forms
including all those that vanish. Their constant coefficient matrix $A$
is invertible, and $\det(\partial^{\nu_j}L_k(\mathbf f))=\det(A)W$ for
these columns. Applying Leibniz's rule to a local defining equation of
$E$, we get
$\ord_E\partial^{\nu_j}L_k(\mathbf f)\ge\max\{m_k-|\nu_j|,0\}$, with
order $+\infty$ for an identically zero derivative. Hence each column
is divisible by the corresponding defining equation to the power
$\max(m_k-w,0)$. Since $\det(A)$ is a nonzero constant and therefore a
local unit, factoring out these powers from the determinant gives the
claim.
\end{proof}
Thus subtracting the zero multiplicity of $W$ removes the excess over
level $w$. Notice that it is necessary to include all locally vanishing
forms in a single determinant: separate lower bounds for individual
forms would give only a maximum rather than the sum above. In one
variable, taking $\nu_j=j$ gives $w=n$. In several variables, an
admissible choice of derivatives for a linearly nondegenerate
meromorphic map of generic differential rank $\gamma$ gives
$w\le n-\gamma+1$; see \cite[(1.6.4)--(1.6.5)]{HLY03}, where $\gamma$
is the generic rank of the differential of the map to projective space.
We emphasize that this differential-rank statement is not a statement
about the auxiliary rows of an arithmetic point.

In addition, the analytic second main theorem requires a logarithmic
derivative estimate, which is proved in \cite[Lemma~1.44]{HLY03}. In
the arithmetic construction below, we reproduce the simultaneous
divisibility calculation directly from the prime-power factorizations
of $L_k(\xx)$ by reducing the exponents and inverting the local
general-position linear forms; this construction does not supply that
separate size estimate. Our determinant plays the role of a Wronskian,
with the auxiliary vectors $\yy_1,\ldots,\yy_n$ acting as analogues of
higher-order derivatives.

We now work over $\Q$ in order to give explicit integral constructions.
Let $L_0,\ldots,L_q$ have integer coefficients and be in general
position. Let $S_0$ be a finite set of primes containing every prime
divisor of every maximal coefficient minor, and set
$S=S_0\cup\{\infty\}$. We call primes in $S_0$ \emph{bad}, and all
other primes \emph{good}. At a good prime, every form has a unit
coefficient. For a primitive vector $\xx\in\Z^{n+1}$ with all
$L_k(\xx)\ne0$, we put $m_{k,p}=\ord_p L_k(\xx)$, adopting the
convention $\ord_p(0)=+\infty$ for auxiliary form values. We define
\[
 N_{S,n}([\xx],L_k)=\sum_{p\notin S_0}\min\{m_{k,p},n\}\log p.
\]
Then $N_S([\xx],L_k)=\sum_{p\notin S_0}m_{k,p}\log p$, which agrees
with Section~\ref{sec:notation}.

\begin{conjecture}[Hu--Yang Conjecture 7.33, rational case]
\label{conj:truncated}
For every $\varepsilon>0$, outside a finite union of proper
rational linear subspaces,
\begin{equation}\label{eq:truncated-conjecture}
 (q-n)h(P)\le\sum_{k=0}^q N_{S,n}(P,L_k)
                            +\varepsilon h(P)+O(1).
\end{equation}
\end{conjecture}
The monograph \cite{HY08} states this conjecture over number fields as
well. As noted earlier, the counterexample in
Section~\ref{sec:counterexample} does not address
Conjecture~\ref{conj:truncated}.

To formulate congruence conditions corresponding to the local
divisibility of derivatives of orders $1,\ldots,n$, we consider the
prime-power factorization of each linear form value $L_k(\xx)$ at a
good prime $p\notin S_0$: $L_k(\xx)=p^{m_{k,p}}u_{k,p}$ with
$p\nmid u_{k,p}$. Since $\xx$ is primitive and every $(n+1)\times(n+1)$
coefficient minor is a $p$-adic unit, at most $n$ of the exponents
$m_{k,p}$ ($0\le k\le q$) can be positive at $p$. We choose a subset
$I_p\subset\{0,\ldots,q\}$ of cardinality $n+1$ containing all indices
$k$ with $m_{k,p}>0$. Its coefficient matrix $A_{I_p}$ lies in
$\GL_{n+1}(\Z_p)$ and satisfies, for $\yy_0=\xx$ and any
$\yy_1,\ldots,\yy_n$, the general-position Wronskian identity
\[
 \det\bigl(L_k(\yy_j)\bigr)_{0\le j\le n,\ k\in I_p}
 =(\det A_{I_p})\det(\xx,\yy_1,\ldots,\yy_n),
 \qquad \ord_p(\det A_{I_p})=0,
\]
parallel to Lemma~\ref{lem:analytic-Wronskian} and \cite{HLY03}. For a
holomorphic germ of one variable with a zero of finite order $m_k>n$,
its $j$-th derivative has order $m_k-j$ for $j\le n$, though the
divisibility argument uses only the lower bound $m_k-n$. Arithmetic
exponent reduction acts directly on the prime powers $p^{m_{k,p}}$ of
the values $L_k(\xx)$ ($k\in I_p$): multiplying the local factor
$p^{m_{k,p}}$ by $p^{-\min(m_{k,p},r)}$ ($1\le r\le n$) lowers the
exponent of $p$ from $m_{k,p}$ to $\max\{m_{k,p}-r,0\}$. Inverting
$A_{I_p}\in\GL_{n+1}(\Z_p)$ across the finitely many good primes
dividing $\prod_{k=0}^q L_k(\xx)$, we define the nested congruence
lattices: for any integer $r\ge0$, set
\begin{align}
 \Lambda_r(\xx)&=\{\yy\in\Z^{n+1}:
   \ord_p L_k(\yy)\ge\max(m_{k,p}-r,0)
   \text{ for all good }p\text{ and all }k\},\label{eq:lattice}\\
 M_r(\xx)&=\prod_{p\notin S_0}
                     p^{\sum_k\max(m_{k,p}-r,0)}.\label{eq:Mr}
\end{align}
Only finitely many congruences and factors are nontrivial, and we have
$\xx\in\Lambda_0(\xx)\subseteq\Lambda_1(\xx)\subseteq\cdots\subseteq\Lambda_n(\xx)$.
Therefore, auxiliary vectors $\yy_1,\ldots,\yy_n$ chosen from these
lattices (either with graded steps $\yy_j\in\Lambda_j(\xx)$ for
$1\le j\le n$, or simply in $\Lambda_n(\xx)$) satisfy the truncation
divisibility condition in Proposition~\ref{prop:truncate} below. This
proposition gives independent rows unconditionally, and we then
optimize their determinant in Theorems~\ref{thm:index}
and~\ref{thm:jets}. Their size is a separate issue, which we study in
Section~\ref{sec:quotient-minima}.

\begin{proposition}
\label{prop:truncate}
For any primitive $\xx\in\Z^{n+1}$ with $\prod_{k=0}^q L_k(\xx)\ne0$,
there exists an independent integral completion
$\xx,\yy_1,\ldots,\yy_n$ with $\yy_j\in\Lambda_j(\xx)$ for every $j$.
Every such completion, and more generally every independent completion
with all $\yy_j\in\Lambda_n(\xx)$, satisfies
\begin{equation}\label{eq:common-divisibility}
 \ord_p L_k(\yy_j)\ge\max\{m_{k,p}-n,0\}
 \quad(p\notin S_0,\ 0\le k\le q,\ 1\le j\le n),
\end{equation}
and the determinant $D=\det(\xx,\yy_1,\ldots,\yy_n)$ satisfies
$\ord_p D\ge\sum_{k=0}^q\max\{m_{k,p}-n,0\}$ for every $p\notin S_0$.
Consequently, without an exceptional set,
\begin{equation}\label{eq:truncated-remainder}
 (q-n)h([\xx])\le\sum_{k=0}^q N_{S,n}([\xx],L_k)
                       +E_S(\xx;\yy_1,\ldots,\yy_n)+O(1),
\end{equation}
and Conjecture~\ref{conj:truncated} follows if, for every
$\varepsilon>0$, such auxiliary vectors can be chosen with
$E_S(\xx;\yy_1,\ldots,\yy_n)\le\varepsilon h([\xx])+O_\varepsilon(1)$
for every input $\xx$ outside a finite union of proper subspaces.
\end{proposition}
\begin{proof}
To prove existence, we take a positive integer $b$ divisible by all
$|L_k(\xx)|$, and choose $\ell$ with $x_\ell\ne0$. Then
$b\Z^{n+1}\subseteq\Lambda_0(\xx)$, so the $n$ vectors
$b\mathbf e_j$ ($j\ne\ell$) lie in every $\Lambda_j(\xx)$ and have
determinant $\pm x_\ell b^n\ne0$ with $\xx$. (This elementary
construction proves existence only; our Smith-normal-form construction
below achieves the least determinant, and
Theorem~\ref{thm:exact-support} achieves exact drops on the original
support.) Since $\Lambda_j(\xx)\subseteq\Lambda_n(\xx)$ for
$1\le j\le n$ because $\max\{m_{k,p}-j,0\}\ge\max\{m_{k,p}-n,0\}$, the
definition of $\Lambda_n(\xx)$ in \eqref{eq:lattice} immediately yields
\eqref{eq:common-divisibility}.

At any good prime $p$, at most $n$ form values have positive order;
otherwise an invertible coefficient matrix modulo $p$ would force every
coordinate of $\xx$ to vanish modulo $p$, contradicting primitivity.
Choose $n+1$ forms $I_p$ including all those with positive order. In
the matrix of their values on $\xx,\yy_1,\ldots,\yy_n$, the column
corresponding to $L_k$ is divisible by $p^{\max(m_{k,p}-n,0)}$. Since
$\det A_{I_p}$ is a $p$-adic unit, we have
\[
 \ord_p D\ge\sum_{k=0}^q\max\{m_{k,p}-n,0\}.
\]
Summing over good primes gives
\begin{equation}\label{eq:excess}
 R_S(D)\ge\sum_{k=0}^q
                  \bigl(N_S([\xx],L_k)-N_{S,n}([\xx],L_k)\bigr).
\end{equation}
Since a primitive rational representative has zero finite-place
coordinate content, we may apply Theorem~\ref{thm:determinant} with
that representative. Substituting \eqref{eq:excess} into
\eqref{eq:determinant} yields \eqref{eq:truncated-remainder} and the
concluding reduction of Conjecture~\ref{conj:truncated}.
\end{proof}

\begin{theorem}\label{thm:index}
The full-rank lattice $\Lambda_r(\xx)$ has index
$[\Z^{n+1}:\Lambda_r(\xx)]=M_r(\xx)$. The vector $\xx$ belongs
to this lattice and extends to a basis of it. In particular,
there are $\yy_1,\ldots,\yy_n\in\Lambda_n(\xx)$ with
\[
 |\det(\xx,\yy_1,\ldots,\yy_n)|=M_n(\xx).
\]
Every determinant of $n+1$ vectors in $\Lambda_n(\xx)$ is divisible
by $M_n(\xx)$.
\end{theorem}
\begin{proof}
At each good prime $p$, the rows of the forms with positive $m_{k,p}$
extend to a matrix in $\GL_{n+1}(\Z_p)$. In these local coordinates,
the congruence conditions are independent coordinate divisibilities of
index $p^{\sum_k\max(m_{k,p}-r,0)}$. By the Chinese remainder theorem,
the global index is the product of these local indices, namely
$M_r(\xx)$.

Clearly, $\xx\in\Lambda_r(\xx)$. Since $\xx$ is primitive in
$\Z^{n+1}$, the quotient $\Z^{n+1}/\Z\xx$ is free, and hence its
subgroup $\Lambda_r(\xx)/\Z\xx$ is also free. Lifting a basis of this
subgroup extends $\xx$ to a basis of $\Lambda_r(\xx)$, whose absolute
determinant equals the index. Finally, any $n+1$ vectors in
$\Lambda_n(\xx)$ have determinant an integer multiple of a basis
determinant.
\end{proof}

This construction realizes the exact required multiplicity loss:
\[
 \log M_n(\xx)=\sum_k\bigl(N_S([\xx],L_k)-N_{S,n}([\xx],L_k)\bigr),
\]
though it does not bound the sizes of the basis vectors. More
precisely, for any auxiliary vectors in $\Lambda_n(\xx)$ that are
independent together with $\xx$, Theorem~\ref{thm:determinant} gives
\begin{equation}\label{eq:full-truncated-remainder}
 (q-n)h([\xx])\le\sum_k N_{S,n}([\xx],L_k)+E_S
                    -\bigl(R_S(D)-\log M_n(\xx)\bigr)+O(1).
\end{equation}
Here the parenthesized quantity is nonnegative. Hence the remainder to
be controlled is the \emph{difference} $E_S-(R_S(D)-\log M_n)$; a bound
on $E_S$ alone is sufficient, but not strictly required by this
inequality.

The stronger row conditions suggested by a Wronskian are
$\yy_j\in\Lambda_j(\xx)$ for $j=1,\ldots,n$. We can also compute the
least possible absolute value of a nonzero determinant under these
conditions.
\begin{theorem}
\label{thm:jets}
At a good prime $p$, list the positive multiplicities in increasing
order as $\alpha_{p,1}\le\cdots\le\alpha_{p,r_p}$, where $r_p\le n$.
Put
\[
 e_p=\sum_{k=1}^{r_p}\max\{\alpha_{p,k}-(n-r_p+k),0\},\qquad
 J(\xx)=\prod_{p\notin S_0}p^{e_p}.
\]
Among integral vectors $\yy_1,\ldots,\yy_n$ which are independent
together with $\xx$ and satisfy $\yy_j\in\Lambda_j(\xx)$, the least
possible absolute determinant is $J(\xx)$. Every such determinant
is divisible by $J(\xx)$, and $M_n(\xx)\mid J(\xx)$.
\end{theorem}
\begin{proof}
Let $B$ be the product of the good primes dividing some $L_k(\xx)$,
with $B=1$ if there are none. From the definitions, we have
\[
 \Lambda_j(\xx)=\{\yy\in\Z^{n+1}:B^j\yy\in\Lambda_0(\xx)\}.
\]
We apply Smith normal form to the sublattice
$\Lambda_0(\xx)/\Z\xx$ of $\Z^{n+1}/\Z\xx$. This gives a unimodular
ambient basis $(\xx,\zz_1,\ldots,\zz_n)$ and positive integers
$d_1\mid\cdots\mid d_n$ such that
\[
 \Lambda_0(\xx)=\Z\xx\oplus\bigoplus_{k=1}^n d_k\Z\zz_k.
\]
Indeed, when we lift the ambient quotient basis, any lift of
$d_k\overline{\zz}_k$ in $\Lambda_0$ differs from $d_k\zz_k$ by an
integer multiple of $\xx$, which already lies in $\Lambda_0$. Setting
$T_j(d)=\prod_p p^{\max(\ord_p d-j,0)}$, we obtain simultaneously for
every $j$ that
\begin{equation}\label{eq:Smith}
 \Lambda_j(\xx)=\Z\xx\oplus
                       \bigoplus_{k=1}^n T_j(d_k)\Z\zz_k.
\end{equation}

At each prime $p$, the increasing list $a_{k,p}=\ord_p d_k$ consists of
the ordered exponents $\alpha_{p,1},\ldots,\alpha_{p,r_p}$ preceded by
$n-r_p$ zeros. To see this, recall that the local coordinate
description in the proof of Theorem~\ref{thm:index} (with $r=0$) gives
the nonzero invariant exponents of $\Z^{n+1}/\Lambda_0$. Since this
quotient is isomorphic to $(\Z^{n+1}/\Z\xx)/(\Lambda_0/\Z\xx)$, it has
the exact same nonzero Smith exponents.

Write $b_{jk}$ for the coefficient of $\zz_k$ in $\yy_j$. By
\eqref{eq:Smith}, we have $\ord_p b_{jk}\ge\max(a_{k,p}-j,0)$. Since
the ambient basis is unimodular, the determinant equals
$\pm\det(b_{jk})$, and every term in its expansion has valuation at
least $\sum_k\max(a_{k,p}-\pi(k),0)$ for some permutation $\pi$. For
$a\le b$ and $j\le l$, we have
\[
 \max(a-j,0)+\max(b-l,0)
 \le\max(a-l,0)+\max(b-j,0),
\]
because $t\mapsto\max(t-j,0)-\max(t-l,0)$ is nondecreasing. Removing
inversions from $\pi$ shows that the minimum is
$\sum_k\max(a_{k,p}-k,0)=e_p$. Therefore, $J(\xx)$ divides every such
determinant.

Finally, we choose $\yy_j=T_j(d_j)\zz_j$. These vectors satisfy the
required row conditions and have absolute determinant
\[
 \prod_{j=1}^n T_j(d_j)=\prod_p p^{\sum_j\max(a_{j,p}-j,0)}=J(\xx),
\]
which proves attainment. Since $j\le n$, we have
$\max(a_{j,p}-j,0)\ge\max(a_{j,p}-n,0)$, and hence
$M_n(\xx)\mid J(\xx)$. This finishes the proof.
\end{proof}

For example, when $n=2$ and two positive multiplicities at a good
prime are both $3$, the common level-two conditions require $p^2$ in
the determinant, whereas the successive row conditions require
$p^{(3-1)+(3-2)}=p^3$. Thus the successive conditions can be strictly
stronger than the minimum needed for truncation. Keeping their extra
contribution to the negative term, we obtain for every such choice of
vectors that
\begin{equation}\label{eq:graded-truncation}
 (q-n)h([\xx])\le\sum_k N_{S,n}([\xx],L_k)
             -\log\frac{J(\xx)}{M_n(\xx)}+E_S+O(1).
\end{equation}
Indeed, since $R_S(D)\ge\log J(\xx)$, this follows from
\eqref{eq:full-truncated-remainder} with no new exceptional set.
However, the determinant construction does not give a uniform small
bound for the remaining difference.

\begin{remark}\label{rem:formal-rank}
Formal differentiation of a parametrization does not by itself give the
arithmetic multiplicity estimate. For example, consider
$\xx(t_1,t_2)=(1,t_1,t_2)$ at $(t_1,t_2)=(2,3)$ together with its
Euler derivatives $\yy_1=(0,2,0)$ and $\yy_2=(0,0,3)$. The map has
differential rank two, while $D=\det(\xx,\yy_1,\yy_2)=6$. The four
forms
\[
 X_0,\quad X_1,\quad X_2,\quad18X_0+2X_1+X_2
\]
are in general position, with maximal coefficient minors of absolute
values $1,2,18$, so $5$ is a good prime. The last form takes the value
$25$, whereas $\ord_5D=0$, so the level-one bound
$\ord_5D\ge(2-1)^+=1$ fails. Thus analytic differential rank cannot
replace the arithmetic exponent-reduction construction of
$\Lambda_r(\xx)$ above.
\end{remark}

We can also avoid additional exceptional subspaces while preserving the
separate row conditions. In the next lemma, we return to the
number-field notation of Section~\ref{sec:notation}.
\begin{lemma}
\label{lem:avoid}
Let $\xx,\yy_1,\ldots,\yy_n$ be independent $S$-integral vectors,
with every $L_k(\xx)\ne0$, and let $\Gamma_j\subset K^{n+1}$
be additive subgroups containing $\xx$ and $\yy_j$.
If $\xx$ is outside a union $\mathcal Z$ of $M$ proper
$K$-linear subspaces, there are integers $b_j\in\{0,\ldots,M\}$
such that $\yy'_j=\yy_j+b_j\xx\in\Gamma_j\setminus\mathcal Z$,
\[
 \det(\xx,\yy'_1,\ldots,\yy'_n)=D,\qquad
 E_S(\xx;\yy'_1,\ldots,\yy'_n)\le E_S+n\log(M+1).
\]
\end{lemma}
\begin{proof}
Each subspace in $\mathcal Z$ excludes at most one candidate
$\yy_j+b\xx$, since two excluded candidates would put their nonzero
difference---a scalar multiple of $\xx$---in that subspace. Hence
$M+1$ candidates suffice. By additivity, $\yy'_j\in\Gamma_j$, and
adding a multiple of the first row leaves the determinant unchanged.
At each finite place, $|b_j|_v\le1$, so
$F_v(\xx,\yy'_j)\le\max\{F_v(\xx,\yy_j),1\}$. At an archimedean place,
writing $w_v=n_v/d$, we have by the ordinary triangle inequality that
\[
 F_v(\xx,\yy'_j)\le(M+1)^{w_v}
                         \max\{F_v(\xx,\yy_j),1\}.
\]
Taking $\logplus$, summing over $v\in S$ and $1\le j\le n$, and using
$\sum_{v\mid\infty}w_v=1$, we obtain the desired bound.
\end{proof}

Taking $\Gamma_j=\Lambda_j(\xx)$ preserves the prescribed divisibility
of each row, even when the determinant achieves its minimum value
$J(\xx)$. In Theorem~\ref{thm:aux}, the exceptional set restricts the
input $\xx$ and imposes no separate avoidance condition on the
auxiliary vectors; if such avoidance is desired, Lemma~\ref{lem:avoid}
provides it at a constant cost in $E_S$ without changing $R_S(D)$. Of
course, this lemma does not provide an initial small remainder for the
divisibility construction. For quantitative bounds on restricted
successive minima, see \cite{HT14}.

In the constructions above, we omitted bad primes in order to get
simple index formulas in terms of the form multiplicities. We can
instead carry out the same simultaneous construction at every prime,
with the Smith invariants replacing the multiplicity list.

\begin{theorem}\label{thm:all-prime}
Let $\xx\in\Z^{n+1}$ be primitive, and let $L_0,\ldots,L_q$
be integral linear forms with all $L_k(\xx)\ne0$. Put
\begin{align*}
 \Lambda_0^*(\xx)&=\{\yy\in\Z^{n+1}:L_k(\xx)\mid L_k(\yy)
                                      \text{ for every }k\},\\
 B&=\rad\left(\prod_k|L_k(\xx)|\right),\qquad
 \Lambda_r^*(\xx)=\{\yy\in\Z^{n+1}:B^r\yy\in\Lambda_0^*(\xx)\}.
\end{align*}
Here $r\ge0$, and $\rad(1)=1$. Equivalently,
\[
 \yy\in\Lambda_r^*(\xx)\quad\Longleftrightarrow\quad
 \ord_pL_k(\yy)\ge\max\{\ord_pL_k(\xx)-r,0\}
 \quad\text{for every prime }p\text{ and every }k.
\]
There are a unimodular basis $(\xx,\zz_1,\ldots,\zz_n)$ of
$\Z^{n+1}$ and positive integers $d_1\mid\cdots\mid d_n$ such that,
simultaneously for every $r$,
\[
 \Lambda_r^*(\xx)=\Z\xx\oplus
      \bigoplus_{k=1}^n T_r(d_k)\Z\zz_k,
 \qquad T_r(d)=\prod_p p^{\max\{\ord_p d-r,0\}}.
\]
The least absolute nonzero determinant for
$\yy_j\in\Lambda_j^*(\xx)$, $1\le j\le n$, is
\[
 J^*(\xx)=\prod_{k=1}^nT_k(d_k).
\]
It divides every such determinant and is attained by
$\yy_j=T_j(d_j)\zz_j$.

If the forms are in general position, set $m_{k,p}=\ord_pL_k(\xx)$ and
\[
 M_n^*(\xx)=\prod_p p^{\sum_k(m_{k,p}-n)^+},\qquad
 c_p=\max_{|I|=n+1}\ord_p\det A_I,
\]
where $A_I$ is the coefficient matrix of the forms indexed by $I$.
For any independent completion with all
$\yy_j\in\Lambda_n^*(\xx)$, its determinant satisfies
\begin{equation}\label{eq:bad-prime-bound}
 \ord_pD\ge\sum_k(m_{k,p}-n)^+
                 -c_p-(q-n)(c_p-n)^+.
\end{equation}
In particular, with the constant
\[
 C_L=\sum_p\bigl(c_p+(q-n)(c_p-n)^+\bigr)\log p,
\]
one has $\log|D|\ge\log M_n^*(\xx)-C_L$ and
$\log J^*(\xx)\ge\log M_n^*(\xx)-C_L$.
\end{theorem}
\begin{proof}
The lattice $\Lambda_0^*(\xx)$ is the kernel of the homomorphism
\[
 \Z^{n+1}\longrightarrow\bigoplus_k\Z/|L_k(\xx)|\Z,
 \qquad \yy\longmapsto(L_k(\yy))_k.
\]
Thus it has finite index dividing $\prod_k|L_k(\xx)|$, and it contains
$\xx$. Since $\xx$ is primitive, we apply Smith normal form in
$\Z^{n+1}/\Z\xx$ just as in the proof of Theorem~\ref{thm:jets} to get
the displayed basis and invariant factors $d_k$ for $r=0$. Every prime
dividing some $d_k$ divides $B$, so the condition $d_k\mid B^r b_k$ on
the coefficient $b_k$ of $\zz_k$ is equivalent to $T_r(d_k)\mid b_k$.
This proves the simultaneous description for all $r$. At each prime
$p$, the integers $\ord_p d_k$ are nondecreasing, so the rearrangement
inequality in the proof of Theorem~\ref{thm:jets} shows that every
determinant has valuation at least $\sum_k(\ord_p d_k-k)^+$, and the
diagonal choice $\yy_j=T_j(d_j)\zz_j$ attains all these bounds
simultaneously.

For the final assertion, observe that at most $n$ indices satisfy
$m_{k,p}>c_p$. Otherwise, selecting $n+1$ such forms with index set $I$
and using the adjugate identity
$\det(A_I)\xx=\operatorname{adj}(A_I)A_I\xx$, we would see that every
coordinate of the left-hand side is divisible by $p^{c_p+1}$,
contradicting primitivity of $\xx$ and $\ord_p\det(A_I)\le c_p$. We
choose a set $I$ of $n+1$ forms containing all indices with
$m_{k,p}>c_p$. Factoring $p^{(m_{k,p}-n)^+}$ from each selected column
gives
\[
 \ord_pD\ge\sum_{k\in I}(m_{k,p}-n)^+-\ord_p\det A_I.
\]
Since the $q-n$ unselected forms satisfy $m_{k,p}\le c_p$, this proves
\eqref{eq:bad-prime-bound}. Because only finitely many $c_p$ are
nonzero, summing over all primes gives the bound for $D$. Applying this
bound to the minimizing successive-row construction and noting that
$\Lambda_j^*\subseteq\Lambda_n^*$ for $j\le n$, we obtain the bound for
$J^*$.
\end{proof}

Hence the same $n$ integral rows can satisfy all $q+1$ families of
divisibility conditions simultaneously over $\Q$, without passing to an
extension field. Note that exact equality for each prescribed valuation
is not needed; truncation uses only the lower bounds. At a bad prime,
the Smith exponents need not match the positive multiplicities of the
form values, so one cannot use the good-prime index formula there.

For primitive integral coefficient rows, we set
\[
 N_{\infty,n}([\xx],L_k)=\sum_p\min\{m_{k,p},n\}\log p.
\]
Applying Theorem~\ref{thm:determinant} with $S=\{\infty\}$, we see from
the exact identity for $\log M_n^*$ that every independent completion
with $\yy_j\in\Lambda_j^*(\xx)$ satisfies
\begin{equation}\label{eq:all-prime-remainder}
 (q-n)h([\xx])\le\sum_kN_{\infty,n}([\xx],L_k)
       +\sum_{j=1}^n\logplus F_\infty(\xx,\yy_j)
       -\log\frac{|D|}{M_n^*(\xx)}+O(1).
\end{equation}
Here $|D|\ge J^*(\xx)$, and the negative correction is bounded above by
$C_L$. In this formulation, all finite-prime conditions are encoded in
the lattices, leaving only archimedean sizes to estimate.

\subsection{Exact orders and a fixed determinant}

While the lower bounds above suffice for truncation, we can also
achieve exact order reduction on the original prime support at the cost
of a bounded additional determinant factor. One must distinguish this
from forbidding new prime factors altogether.

We first record the elementary-matrix proof of finite-place strong
approximation for $\operatorname{SL}_n$ in the form needed below.
\begin{lemma}\label{lem:fixed-det-approx}
Let $K$ be a number field, $T$ a finite set of finite primes, and
$0\ne\delta\in\OO_{K,T}$. For each $\mathfrak p\in T$, let
$A_{\mathfrak p}\in\operatorname{Mat}_n(K_{\mathfrak p})$ have
determinant $\delta$. There is a matrix
$A\in\operatorname{Mat}_n(\OO_{K,T})$ of determinant $\delta$
arbitrarily close to all $A_{\mathfrak p}$ simultaneously.
No archimedean bound is asserted.
\end{lemma}
\begin{proof}
For $n=1$, we simply take $A=(\delta)$. For $n\ge2$, we put
$B=\operatorname{diag}(\delta,1,\ldots,1)$, so that
$A_{\mathfrak p}B^{-1}\in\operatorname{SL}_n(K_{\mathfrak p})$. Note
that $\OO_{K,T}$ is dense in $\prod_{\mathfrak p\in T}K_{\mathfrak p}$:
for sufficiently large $m$, the finitely many targets lie in the
completions of the fractional ideal
$\mathfrak a=\prod_{\mathfrak p\in T}\mathfrak p^{-m}$, and we apply
the Chinese remainder theorem to $\mathfrak a$ modulo high powers of
the primes in $T$ (elements of $\mathfrak a$ are integral outside $T$).

Over a field, Gaussian elimination writes every matrix of determinant
$1$ as a product of elementary matrices. We express each
$A_{\mathfrak p}B^{-1}$ in this way, inserting identity matrices at the
other places for each factor. Approximating the resulting finite tuples
of off-diagonal entries by elements of $\OO_{K,T}$ and multiplying, we
obtain $G\in\operatorname{SL}_n(\OO_{K,T})$ arbitrarily close to every
$A_{\mathfrak p}B^{-1}$. Setting $A=GB$ finishes the proof.
\end{proof}

We now return to the rational notation of Theorem~\ref{thm:all-prime},
assuming the integral forms are in general position, with good primes
as fixed at the start of Section~\ref{sec:truncation}.
\begin{theorem}\label{thm:exact-support}
Require $\yy_j\in\Lambda_j^*(\xx)$, $1\le j\le n$, and in addition
\begin{equation}\label{eq:exact-support}
 \ord_p L_k(\yy_j)=(m_{k,p}-j)^+
 \quad\text{whenever $p$ is good and $m_{k,p}>0$}.
\end{equation}
The least nonzero absolute determinant of such a completion is
$2^cJ^*(\xx)$ for an integer $0\le c\le n-1$.
If $2$ is bad or no $L_k(\xx)$ is even, then $c=0$.
Otherwise $c\le s_2-1$, where $s_2=\#\{k:m_{k,2}>0\}$.
The uniform factor $2^{n-1}$ is optimal.
These simultaneous exact orders and linear independence are
unconditional; no small-height estimate is asserted.
\end{theorem}
\begin{proof}
We choose a unimodular complement to $\Z\xx$ in $\Z^{n+1}$, oriented so
that its basis together with $\xx$ has determinant $1$. At any good
prime $p$, the forms with $m_{k,p}>0$ annihilate $\xx$ modulo $p$ and
are linearly independent modulo $p$; hence their restrictions to the
complement are independent and extend to local coordinates. Moreover,
since $(m_{k,p}-j)^+<m_{k,p}$, adding a $\Z_p$-multiple of $\xx$
changes neither exactness nor the lower bound in row $j$.

Write the positive multiplicities, padded with zeros, as
$a_1\le\cdots\le a_n$, and put $b_{jk}=(a_k-j)^+$ and
$e_p=\ord_p J^*(\xx)$. In these local coordinates, the row entries take
the form $p^{b_{jk}}u_{jk}$, where exactness requires $u_{jk}$ to be a
unit whenever $a_k>0$, while the free columns carry no unit condition.
Up to a unit from the coordinate change, the normalized determinant is
\[
 P(U)=p^{-e_p}\det(p^{b_{jk}}u_{jk}).
\]
By the local minimum calculation in Theorem~\ref{thm:jets}, $P$ has
integer coefficients with at least one coefficient equal to $\pm1$, and
it has degree at most $1$ in each variable and total degree $n$.

When $p$ is odd, a nonzero polynomial of degree at most $1$ in each
variable cannot vanish identically on a product of sets each containing
at least two field elements (as follows by induction on the variables).
Applying this fact modulo $p$ with $\mathbb F_p^\times$ in the
constrained columns and $\mathbb F_p$ in the free columns, we see that
exactness is compatible with the minimum valuation $e_p$.

When $p=2$, let $s$ be the number of positive $a_k$. If $s=0$, the full
Boolean grid already gives a unit value. If $s>0$, we substitute
$u_{jk}=1+2z_{jk}$ in the constrained columns and $u_{jk}=z_{jk}$ in
the free columns. We pick a permutation attaining the minimum exponent,
omit one of its entries in a constrained column, and take finite
differences between $z=0$ and $z=1$ in the remaining $n-1$ entries of
this permutation. No other determinant monomial contains all $n-1$ of
these entries, since they determine the entire permutation. Among the
$n-1$ selected variables, exactly $s-1$ lie in constrained columns, so
the finite differences contribute $2^{s-1}$ while the free variables
contribute $1$. The resulting difference is $\pm2^{s-1}u$, where the
omitted constrained entry $u$ is odd. Since this difference is an
integer linear combination of admissible Boolean-grid values, at least
one admissible value is not divisible by $2^s$. Let $c$ be the least
extra valuation of an exact-order local matrix; then
$0\le c\le s-1\le n-1$. At bad primes no exactness is imposed, so we
pick a minimizer for the lower bounds, and in particular $c=0$ if $2$
is bad. For $n=1$, the argument simply states that the sole constrained
quotient coordinate is a unit after removing its prescribed power, so
$c=0$ (no nontrivial $\operatorname{SL}_1$ approximation is used).

Let $T$ be a finite set containing all primes dividing some $L_k(\xx)$,
and set $\delta=2^cJ^*(\xx)$. At every $p\in T$, the local matrices
constructed above have determinant of valuation $\ord_p\delta$; by
multiplying the first row by a $p$-adic unit, we make the determinant
equal to $\delta$ without affecting any condition. We then apply
Lemma~\ref{lem:fixed-det-approx}. Because integrality, lower bounds,
and the finitely many exact orders are open conditions at the places in
$T$, and outside $T$ the resulting quotient rows are integral and
unrestricted, lifting them to the fixed complement gives integral
auxiliary rows of determinant $\delta$. Conversely, every admissible
determinant is divisible by $J^*$ and carries the extra factor $2^c$ by
the definition of $c$. This proves the global minimum (including when
$T$ is empty).

To show optimality of $2^{n-1}$, take $m\ge n$, the coordinate forms
together with their sum, and $\xx=(1,2^m,\ldots,2^m)$. At $p=2$ there
are $n$ positive multiplicities, all equal to $m$. Factoring $2^{m-j}$
from quotient row $j$, exactness leaves an $n\times n$ matrix of odd
integers. Subtracting the first row from the remaining $n-1$ rows shows
that its determinant is divisible by $2^{n-1}$. This bound is attained
by the odd matrix whose first row is all ones and whose row $j\ge2$ is
all ones except for a $3$ in column $j$. Thus $c=n-1$ locally, and the
global construction attains the same factor.
\end{proof}

Notice that the shifts in Lemma~\ref{lem:avoid} preserve
\eqref{eq:exact-support} because the added terms have strictly higher
order. Hence avoiding finitely many linear subspaces not containing
$\xx$ costs only the stated constant in $E_S$ and leaves this minimum
determinant unchanged. Including the kernels of the $L_k$ ensures that
every auxiliary form value is nonzero, while new prime factors of those
values are permitted.

\begin{remark}\label{rem:exact-gap}
The extra factor can already appear for $n=2$. Take
$X_0,X_1,X_2,X_0+X_1+X_2$ and $\xx=(1,8,8)$. All maximal minors are
units, the form values are $1,8,8,17$, and $J^*=2^{(3-1)+(3-2)}=8$.
For a row $(a,b,d)$, its quotient coordinates are $(b-8a,d-8a)$.
Exactness at $2$ forces the first quotient row to be $4(u_1,v_1)$ and
the second to be $2(u_2,v_2)$ with all four $u_k,v_k$ odd. Hence
\[
 D=8(u_1v_2-v_1u_2)\quad\text{is divisible by }16.
\]
The rows $(1,12,12)$ and $(1,10,14)$ attain $D=16$; their sums are both
$25$, which are units at the other relevant prime $17$. Every required
exact order holds, so $c=1$. This represents a bounded determinant cost
rather than a failure of the construction.
\end{remark}

\begin{remark}\label{rem:all-form-exact}
Demanding exactness at forms with original order zero is a different
problem. For the same four forms, take $\xx=(1,1,8)$. At $p=2$ their
orders are $(0,0,3,1)$, so exact row-one orders at \emph{all} four
forms would have to be $(0,0,2,0)$; however, the sum of two odd
integers and an integer divisible by $4$ is even, a contradiction. In
general, on the local lower-bound lattice $\Lambda$, we put
$e_k=(m_{k,p}-j)^+$ and define
$\ell_k(\bar\yy)=p^{-e_k}L_k(\yy)\bmod p$ on $\Lambda/p\Lambda$.
Exactness at all forms is equivalent to nonemptiness of the complement
of $\bigcup_k\ker\ell_k$, which is a finite-field subspace-covering
question \cite{Khare} rather than a condition needed for truncation.

Similarly, one cannot independently prescribe generators of all reduced
ideals. For $X,Y,X+Y$ and $\xx=(1,16)$, exact reduction at \emph{every}
prime would require absolute form values $1,8,1$, which cannot satisfy
the sum relation for any choice of signs. By contrast, the vector
$(1,8)$ satisfies the original-support requirements at $2$ and $17$,
while its sum $9$ introduces a new prime factor. All linear relations
among the forms must be respected.
\end{remark}

\subsection{Determinant ideals over number fields}

Over a number field, the natural object is an ideal, which need not be
principal. We use the classical Steinitz theorem: any finitely
generated torsion-free module of rank $n$ over a Dedekind domain $R$ is
isomorphic to $R^{n-1}\oplus I$, where the ideal class of $I$ is its
determinant class; see \cite[Theorem~3.31]{Milne}.

\begin{proposition}\label{prop:det-ideal-image}
Let $R=\OO_K$, and let $\Gamma_1,\ldots,\Gamma_n\subset R^n$
be full-rank submodules. In the completed local modules
$\Gamma_{j,\mathfrak p}=\Gamma_j\otimes_R\OO_{K_{\mathfrak p}}$,
let $e_{\mathfrak p}$ be the least valuation of a nonzero determinant
with row $j$ in $\Gamma_{j,\mathfrak p}$.
Put $\mathfrak J=\prod_{\mathfrak p}\mathfrak p^{e_{\mathfrak p}}$.
Then the set of determinant values, not merely its generated ideal, is
\[
 \{\det(\yy_1,\ldots,\yy_n):\yy_j\in\Gamma_j\}=\mathfrak J.
\]
For an ideal class $C$, define
$\mu_K(C)=\min\{\mathrm N\mathfrak a:
\mathfrak a\text{ is an integral ideal in }C\}$.
The least nonzero absolute field norm of a determinant is
\begin{equation}\label{eq:ideal-class-cost}
 \mathrm N\mathfrak J\,\mu_K([\mathfrak J]^{-1}).
\end{equation}
The second factor is bounded by a constant depending only on $K$.
\end{proposition}
\begin{proof}
Since the submodules have finite index in $R^n$, the local minima exist
and vanish at all but finitely many primes, and clearly every
determinant belongs to $\mathfrak J$. Given $0\ne\delta\in\mathfrak J$,
we choose a finite set $T$ containing all primes supporting the module
quotients and $(\delta)$. At each $\mathfrak p\in T$, we multiply the
first row of a local minimizing matrix by $\delta$ divided by its
determinant; since this scalar is locally integral, the new matrix
still has admissible rows and determinant $\delta$. Applying
Lemma~\ref{lem:fixed-det-approx}, we approximate these local matrices
while keeping the determinant fixed at $\delta$. Because the local
module conditions are open and the rows are integral and unrestricted
outside $T$, membership in every completed local module implies global
membership in $\Gamma_j$. This proves the image identity (the value $0$
being automatic).

For any $0\ne\delta\in\mathfrak J$, the ideal
$\mathfrak a=(\delta)\mathfrak J^{-1}$ is integral, lies in the class
$[\mathfrak J]^{-1}$, and satisfies
$|N_{K/\Q}\delta|=\mathrm N\mathfrak J\,\mathrm N\mathfrak a$.
Conversely, every integral ideal $\mathfrak a$ in $[\mathfrak J]^{-1}$
gives a principal ideal $\mathfrak J\mathfrak a=(\delta)\subseteq\mathfrak J$.
Taking minima yields \eqref{eq:ideal-class-cost}, and the final
statement follows from the finiteness of the ideal class group.
\end{proof}

To apply this proposition, let $\xx\in\OO_K^{n+1}$ be \emph{unimodular},
meaning that its coordinates generate $\OO_K$, and assume
$L_k(\xx)\ne0$ (we make this hypothesis explicit because an arbitrary
projective point need not admit such coordinates over $\OO_K$). Take
integral forms in general position, omit the primes dividing their
maximal coefficient minors, and define $\Lambda_r(\xx)$ by the
good-prime inequalities in \eqref{eq:lattice}, with
$m_{k,\mathfrak p}=\ord_{\mathfrak p}L_k(\xx)$. Then the quotient
$\OO_K^{n+1}/\OO_K\xx$ is projective with trivial determinant class,
and hence free by Steinitz's theorem. We apply
Proposition~\ref{prop:det-ideal-image} to the images of
$\Lambda_j(\xx)$ in this quotient. By the local diagonal calculation
and rearrangement argument in Theorem~\ref{thm:jets}, we get
\[
 \mathfrak J(\xx)=\prod_{\mathfrak p\ \mathrm{good}}
 \mathfrak p^{\sum_{k=1}^{s_{\mathfrak p}}
 (\alpha_{\mathfrak p,k}-(n-s_{\mathfrak p}+k))^+},
 \qquad \alpha_{\mathfrak p,1}\le\cdots\le\alpha_{\mathfrak p,s_{\mathfrak p}},
\]
where $\alpha_{\mathfrak p,k}$ are the positive multiplicities and
$s_{\mathfrak p}\le n$. Under the common-row condition
$\yy_j\in\Lambda_r(\xx)$, the determinant ideal is instead
$\mathfrak M_r=\prod_{\mathfrak p\ \mathrm{good}}
\mathfrak p^{\sum_k(m_{k,\mathfrak p}-r)^+}$. Every element of the
relevant ideal is attained as a determinant, and a single determinant
generates the ideal if and only if the ideal is principal. In the
common-row case, such a completion is precisely an $\OO_K$-basis of
$\Lambda_r(\xx)$ containing $\xx$, since equality of its determinant
valuation with the local index makes it a local basis everywhere.

\begin{remark}\label{rem:nonprincipal-example}
Take $K=\Q(\sqrt{-5})$, $R=\Z[\sqrt{-5}]$,
$\mathfrak p=(2,1+\sqrt{-5})$, $\xx=(1,2)$, and $X_0,X_1,X_1-X_0$.
All maximal minors are units. Here $R/\mathfrak p\cong\mathbb F_2$ and
$\mathfrak p^2=(2)$: its generators $4,2+2\sqrt{-5},-4+2\sqrt{-5}$ are
all divisible by $2$, and their integer combinations include $2$. The
only positive form multiplicity is $\ord_{\mathfrak p}(2)=2$, so
$\Lambda_1=R\times\mathfrak p$ and $\mathfrak M_1=\mathfrak p$. The
determinants $v-2u$ range over $\mathfrak p$. Since $a^2+5b^2=2$ has no
integer solution, $\mathfrak p$ is nonprincipal; its norm is $2$,
whereas the least norm of a nonzero determinant is $4$ (attained by
$2$), because norm $1$ gives a unit outside $\mathfrak p$ and norms
$2,3$ are impossible by the same quadratic norm equation.
\end{remark}

We can remove the principality obstruction by passing to a fixed
extension. Let $H$ be the Hilbert class field of $K$. By the principal
ideal theorem, every ideal of $\OO_K$ becomes principal in $\OO_H$
(note that this does not mean $\OO_H$ has class number one; see
\cite[Theorem~2.3.1 and Remark~2.3.12]{Kedlaya}). Since $H/K$ is
unramified at all finite primes, extending these congruence modules
commutes with subtracting the fixed truncation level. Their determinant
ideals become the extended ideals $\mathfrak J\OO_H$ or
$\mathfrak M_r\OO_H$, which are now principal. Applying
Proposition~\ref{prop:det-ideal-image} over $H$ gives a determinant
generating $\mathfrak J\OO_H$, and in the common-row case an
$\OO_H$-basis containing $\xx$.

Notice that the unramified hypothesis is essential: at a prime of
ramification index $e$, extending an original condition gives exponent
$e(m-r)^+$, whereas redefining truncation after the extension gives
$(em-r)^+$, which already differ for $m=r=1$ and $e=2$. Moreover,
principalization provides no bound on the individual archimedean row
sizes. Both the determinant-image and approximation arguments above
follow from classical algebra; we do not assert a new general
approximation theorem.

\section{Simultaneous size and divisibility conditions}
\label{sec:quotient-minima}

The simultaneous construction in Section~\ref{sec:truncation} does not
estimate the sizes of the resulting rows. In this section, we give an
elementary criterion that measures precisely this additional
requirement. Throughout this section, we work over $\Q$ with
$S=\{\infty\}$. Let the rational forms span $(\Q^{n+1})^*$, and let
$\xx\in\Z^{n+1}$ be primitive with every $L_k(\xx)\ne0$. On $\R^{n+1}$,
we put
\[
 F_\xx(\yy)=\max_k\left|\frac{L_k(\yy)}{L_k(\xx)}\right|,
 \qquad \pi:\R^{n+1}\longrightarrow V_\xx=\R^{n+1}/\R\xx.
\]
The quotient norm is
$\overline F_\xx(\pi\yy)=\inf_{t\in\R}F_\xx(\yy+t\xx)$. Writing
$r_k=L_k(\yy)/L_k(\xx)$, we obtain the explicit formulas
\begin{equation}\label{eq:quotient-norm}
 \overline F_\xx(\pi\yy)=\frac{\max_k r_k-\min_k r_k}{2},
 \qquad
 F_\xx(\yy+t\xx)=\overline F_\xx(\pi\yy)+|t-t_\yy|,
\end{equation}
where $t_\yy=-(\max_k r_k+\min_k r_k)/2$. Indeed, all normalized forms
take the value $1$ on $\xx$, so the extreme ratios determine
$\max_k|r_k+t|$. Moreover, the quotient norm vanishes only on the zero
class, since equal ratios imply $\yy\in\R\xx$ by the spanning
hypothesis.

Let $\Gamma_1\subseteq\cdots\subseteq\Gamma_n$ be full-rank sublattices
of $\Z^{n+1}$ containing $\xx$. Their projections
$\overline\Gamma_j=\pi\Gamma_j$ are lattices in $V_\xx$: extending
$\xx$ to an integral basis identifies $\pi\Z^{n+1}$ with $\Z^n$. We
define the ordinary successive minima by
\[
 \lambda_k(\overline\Gamma_j)=\min\left\{t>0:
 \dim_\R\Span\{\zz\in\overline\Gamma_j:
                         \overline F_\xx(\zz)\le t\}\ge k\right\}.
\]
Put $\mu_j=\lambda_j(\overline\Gamma_j)$ and
$\mu=\max_{1\le j\le n}\mu_j$. Notice that both the lattice and the
index of its minimum vary with $j$ in this definition.

\begin{theorem}\label{thm:quotient-minima}
Let $A$ be the least possible value of
$\max_jF_\xx(\yy_j)$ over $\yy_j\in\Gamma_j$ for which
$\xx,\yy_1,\ldots,\yy_n$ are independent. Then
\begin{equation}\label{eq:quotient-minima}
 \mu\le A\le\mu+\tfrac12.
\end{equation}
If $\mathcal Z$ is a union of $s$ proper rational linear subspaces
and $\xx\notin\mathcal Z$, the minimum $A_{\mathcal Z}$ obtained
by additionally requiring every $\yy_j\notin\mathcal Z$ satisfies
\[
 \mu\le A_{\mathcal Z}\le\mu+\frac{s+1}{2}.
\]
Both minima are attained.
More precisely, the rows can be chosen simultaneously with
\[
 F_\xx(\yy_j)\le\mu_j+\tfrac12\quad(1\le j\le n),
\]
or with $\mu_j+(s+1)/2$ under the avoidance condition.
\end{theorem}
\begin{proof}
For any admissible tuple with maximum norm $T$, the first $j$ projected
rows lie in $\overline\Gamma_j$ by nesting, are linearly independent,
and have quotient norms at most $T$. Hence $\mu_j\le T$ for every $j$,
which proves both lower bounds.

Conversely, for each $j$, the vectors of $\overline\Gamma_j$ of
quotient norm at most $\mu_j$ span a space of dimension at least $j$
(the minima are attained because quotient norm balls are compact and
these lattices are discrete). We choose one such vector $\zz_j$ outside
the span of the previously chosen $j-1$ vectors, and lift it to
$\uu_j\in\Gamma_j$. Let $b_j$ be an integer nearest to $t_{\uu_j}$, so
that $|b_j-t_{\uu_j}|\le1/2$. Since $\xx\in\Gamma_j$, the vector
$\yy_j=\uu_j+b_j\xx$ remains in $\Gamma_j$, and
\eqref{eq:quotient-norm} gives $F_\xx(\yy_j)\le\mu_j+1/2$. Its
quotient class is unchanged, so the resulting completion is linearly
independent.

Under the avoidance condition, we choose $s+1$ consecutive integers in
$[t_{\uu_j}-(s+1)/2,t_{\uu_j}+(s+1)/2]$. Each component of $\mathcal Z$
contains at most one vector of the form $\uu_j+b\xx$, since two such
vectors would force $\xx\in\mathcal Z$. Therefore, at least one choice
avoids $\mathcal Z$, and its norm is at most $\mu_j+(s+1)/2$. Finally,
these constructions give finite upper bounds, and only finitely many
lattice vectors lie in the corresponding $F_\xx$ balls; hence both
infima are attained as minima.
\end{proof}

We apply Theorem~\ref{thm:quotient-minima} to
$\Gamma_j=\Lambda_j^*(\xx)$. Since these lattices are nested and
contain $\xx$, the theorem applies directly to the successive
divisibility conditions. For general-position primitive integral forms,
\eqref{eq:all-prime-remainder} then gives the unconditional estimate
\begin{equation}\label{eq:minima-truncation}
 (q-n)h([\xx])\le\sum_kN_{\infty,n}([\xx],L_k)
       -\log\frac{J^*(\xx)}{M_n^*(\xx)}
       +\sum_{j=1}^n\logplus(\mu_j+\tfrac12)+O(1).
\end{equation}
Under the avoidance condition, we replace $1/2$ by $(s+1)/2$. Note that
no finite-place contribution to $E_S$ has been discarded: here
$S=\{\infty\}$, and all divisibilities are encoded in the integral
lattices.

It follows that on any prescribed family of inputs outside a fixed
$\mathcal Z$, the existence, for every $\eta>0$, of simultaneous
divisible independent rows with
$\max_jF_\xx(\yy_j)\ll_\eta H([\xx])^\eta$ is equivalent to
$\mu(\xx)\ll_\eta H([\xx])^\eta$. Theorem~\ref{thm:aux} deals with
unconstrained integral rows and does not yield this bound for the
congruence lattices. The criterion above uses only ordinary quotient
norms and successive minima, and does not by itself estimate those
minima as $\xx$ varies.

For a single common lattice $\Gamma$ containing $\xx$, write
$E_{\min}(\Gamma;\xx)$ for the least value of
$\sum_{j=1}^n\log^+ F_\xx(\yy_j)$ among rows in $\Gamma$ independent
modulo $\R\xx$, and set $\lambda_j=\lambda_j(\pi\Gamma)$. Then
\begin{equation*}
 \sum_j\log^+\lambda_j
 \ \le\ E_{\min}(\Gamma;\xx)
 \ \le\ \sum_j\log^+(\lambda_j+\tfrac12)
 \ \le\ \sum_j\log^+\lambda_j+n\log(3/2).
\end{equation*}
Indeed, if we sort the row norms in any admissible tuple, the first $j$
classes are independent, so the $j$-th norm is at least $\lambda_j$.
The simultaneous lifts from Theorem~\ref{thm:quotient-minima} give the
upper bound, and the minimum is attained because bounded positive-log
cost bounds each norm and leaves only finitely many integral rows. This
bounds the error $E_S$ itself at $S=\{\infty\}$; in
Section~\ref{sec:optimization}, we study the error after subtracting
the available determinant correction.

For a common lattice, we can also keep the determinant minimal. The
next result is Mahler's classical basis estimate applied in the
quotient (see \cite[\S2, equation (2.5)]{FH22}); we include the
elementary proof for completeness.
\begin{proposition}\label{prop:small-basis}
Let $\Gamma\subseteq\Z^{n+1}$ have full rank and contain the
primitive vector $\xx$. Put $m=[\Z^{n+1}:\Gamma]$ and let
$\lambda_1\le\cdots\le\lambda_n$ be the successive minima of
$\pi\Gamma$ for $\overline F_\xx$. There is a basis
$(\xx,\yy_1,\ldots,\yy_n)$ of $\Gamma$ such that
\[
 |\det(\xx,\yy_1,\ldots,\yy_n)|=m,\qquad
 F_\xx(\yy_k)\le\max\{1,k/2\}\lambda_k+\tfrac12.
\]
If $\xx$ lies outside a union of $s$ proper rational linear
subspaces, the rows can avoid that union with $1/2$ replaced
by $(s+1)/2$, while still forming a basis of $\Gamma$.
\end{proposition}
\begin{proof}
Write $L=\pi\Gamma$, and choose independent vectors $\mathbf a_k\in L$
with $\overline F_\xx(\mathbf a_k)=\lambda_k$. Put
\[
 V_k=\Span_\R(\mathbf a_1,\ldots,\mathbf a_k),\qquad
 L_k=L\cap V_k,\qquad L_0=0.
\]
Since $L_k/L_{k-1}$ is free of rank one, the class of $\mathbf a_k$ is
$d_k$ times a generator for some positive integer $d_k$. If $d_k=1$, we
take $\mathbf b_k=\mathbf a_k$. Otherwise, we lift a generator to
$\mathbf b_k\in L_k$ and write
\[
 \mathbf b_k=d_k^{-1}\mathbf a_k+
                         \sum_{j<k}t_j\mathbf a_j.
\]
Subtracting integer multiples of the $\mathbf a_j$, we may assume
$|t_j|\le1/2$ without changing the generating class. Then
\[
 \overline F_\xx(\mathbf b_k)
 \le d_k^{-1}\lambda_k+\tfrac12\sum_{j<k}\lambda_j
 \le\tfrac {k}{2}\lambda_k\qquad(d_k\ge2).
\]
By induction, $\mathbf b_1,\ldots,\mathbf b_k$ form a basis of $L_k$.
We lift the resulting basis of $L$ to $\Gamma$ and round along $\Z\xx$
as in Theorem~\ref{thm:quotient-minima}. Since
$\Gamma\cap\R\xx=\Z\xx$, these lifts together with $\xx$ form a basis
of $\Gamma$, and both rounding and the bounded integer shifts used for
avoidance preserve the basis property.
\end{proof}
In particular, Proposition~\ref{prop:small-basis} applies to
$\Gamma=\Lambda_n^*(\xx)$. It expresses size control in terms of the
actual successive minima, rather than estimating those minima as $\xx$
varies.

\section{The remaining size estimate in dimension one}
\label{sec:abc}

Take positive coprime integers $a,b,c$ with $a+b=c$, and write
\[
 R=\rad(abc),\qquad
 A=\frac a{\rad(a)},\quad B=\frac b{\rad(b)},\quad
 C=\frac c{\rad(c)},\qquad M=ABC=\frac{abc}{R}.
\]
Here $\rad(t)$ is the product of the distinct primes dividing $t$, with
$\rad(1)=1$. Since $a,b,c$ are pairwise coprime, so are $A,B,C$. We set
\[
 \xx=(a,c),\qquad L_0=X_0,\quad L_1=X_1,\quad L_2=X_1-X_0.
\]
With $S=\{\infty\}$, the lattice $\Lambda_1(\xx)$ and norm on $\R^2$ are
\begin{align*}
 \Lambda&=\{(u,v)\in\Z^2:A\mid u,\ C\mid v,\ B\mid(v-u)\},\\
 F(u,v)&=\max\left\{\frac{|u|}{a},\frac{|v|}{c},
                                      \frac{|v-u|}{b}\right\}.
\end{align*}
We define
\[
 \mu(a,b,c)=\min\{F(u,v):(u,v)\in\Lambda,\ av-cu\ne0\}.
\]
As we show below, this set is nonempty, and the minimum is attained
because $F$ is a norm and $\Lambda$ is discrete.

\begin{theorem}\label{thm:mu}
For every such triple,
\begin{equation}\label{eq:mu}
 \frac{c}{2R}\le\mu(a,b,c)\le\frac12+\frac{c}{2R}.
\end{equation}
Consequently the following two uniform assertions are equivalent:
\begin{enumerate}
\item For every $\eta>0$, there is $C_\eta$ such that
      $\mu(a,b,c)\le C_\eta c^\eta$ for all these triples.
\item For every $\delta>0$, there is $\widetilde C_\delta$ such that
      $c\le \widetilde C_\delta\rad(abc)^{1+\delta}$ for all these triples.
\end{enumerate}
The second assertion is the usual positive-integer $abc$ inequality.
\end{theorem}
\begin{proof}
We first note that
\begin{equation}\label{eq:detcongruence}
 (u,v)\in\Lambda\quad\Longleftrightarrow\quad M\mid av-cu.
\end{equation}
The forward implication follows by reducing modulo $A$, $C$, and $B$
(using $c\equiv a\pmod B$). Conversely, if $M\mid av-cu$, then
reduction modulo $A$ gives $A\mid u$ since $\gcd(c,A)=1$, reduction
modulo $C$ gives $C\mid v$, and reduction modulo $B$ gives $B\mid(v-u)$
since $\gcd(a,B)=1$; pairwise coprimality of $A,B,C$ then gives
\eqref{eq:detcongruence}.

For any vector independent of $\xx$, write $D=av-cu=mM$ with
$m\in\Z\setminus\{0\}$, and set
\[
 r_0=\frac ua,\qquad r_1=\frac vc,\qquad r_2=\frac{v-u}{b}.
\]
By direct subtraction, we have
\[
 r_1-r_0=\frac{mb}{R},\qquad
 r_2-r_0=\frac{mc}{R},\qquad
 r_2-r_1=\frac{ma}{R}.
\]
Thus $r_1$ lies between $r_0$ and $r_2$, and their total spread is
$|m|c/R$. Hence $F(u,v)=\max_k|r_k|\ge|m|c/(2R)\ge c/(2R)$.

Since $\gcd(a,c)=1$, B\'ezout's identity gives integers $u,v$ with
$av-cu=M$, so $(u,v)\in\Lambda$ by \eqref{eq:detcongruence}. Replacing
$(u,v)$ by $(u,v)+s(a,c)$ ($s\in\Z$) preserves the determinant and adds
$s$ to all three ratios. Choosing $s$ so that the midpoint of the two
extreme ratios lies within $1/2$ of $0$, we obtain a vector of norm at
most $1/2+c/(2R)$ because their spread is $c/R$. This proves
\eqref{eq:mu}.

Suppose now that (1) holds. For $0<\eta<1$, the lower bound in
\eqref{eq:mu} gives
\[
 c^{1-\eta}\le2C_\eta R.
\]
Setting $\eta=\delta/(1+\delta)$ proves (2). Conversely, given
$0<\eta<1$, we apply (2) with $\delta=\eta/(1-\eta)$ to get
$c/R\le \widetilde C_\delta^{1/(1+\delta)}c^\eta$, and the upper bound in
\eqref{eq:mu} yields (1). Exponents $\eta\ge1$ follow immediately from
any smaller positive exponent.
\end{proof}

We can also interpret this estimate via
Theorem~\ref{thm:quotient-minima}. For $D=av-cu$, the three ratios in
$F$ have spread $|D|/(ab)$, so their quotient norm is $|D|/(2ab)$. By
\eqref{eq:detcongruence}, the nonzero determinant values on $\Lambda$
are precisely $M\Z\setminus\{0\}$. Therefore, the first quotient
minimum is $M/(2ab)=c/(2R)$, and rounding a lift produces the exact
additive term $1/2$ in \eqref{eq:mu}.

For these forms and $S=\{\infty\}$, the truncated counting sum is
exactly $\log R$, we have $h([a:c])=\log c+O(1)$, and
$E_S(\xx;\yy)=\logplus F(\yy)$. Thus the uniform small-remainder
condition in Proposition~\ref{prop:truncate} is precisely the estimate
isolated in Theorem~\ref{thm:mu}. A finite exceptional union in $\PP^1$
excludes only finitely many primitive positive triples, which can be
absorbed into the constants and do not remove this size obstruction.

\begin{remark}[Comparison with arithmetic derivatives]
In Pasten's notation \cite{Pasten}, we have
$d^\psi t=\sum_{p\mid t}(t\ord_p(t)/p)\psi(\xi_p)$ for $t>0$. Set
$g(1)=0$ and $g(t)=\gcd_{p\mid t}(t\ord_p(t)/p)$ for $t>1$. The
derivative-value pairs subject to $d^\psi a+d^\psi b=d^\psi c$ form
the lattice
\[
 \Gamma_{\rm der}=\{(u,v)\in\Z^2:
         g(a)\mid u,\ g(c)\mid v,\ g(b)\mid(v-u)\},
\]
where $0\mid z$ means $z=0$. Indeed, the prime supports of $a,b,c$ are
disjoint, and B\'ezout's identity gives each of the three value groups
independently. Since $t/\rad(t)\mid g(t)$, we have
$\Gamma_{\rm der}\subseteq\Lambda$, and this inclusion can be strict.
For the example $(a,b,c)=(1,80,81)$ in \cite[Example~5.3]{LM26}, we
have $(g(a),g(b),g(c))=(0,16,108)$, so
$\Gamma_{\rm der}=\{(0,432s):s\in\Z\}$, whereas the determinant values
on $\Lambda$ are $216\Z$. Laniewski and M\"uller
\cite[Lemma~4.1]{LM26} determine the determinant image on
$\Gamma_{\rm der}$ in general, and their prime-coordinate norm
$\|\psi\|$ differs from the normalized value norm $F$. Hence our
congruence construction is a relaxation of arithmetic derivatives, and
its size criterion does not construct small arithmetic derivatives.
\end{remark}

Including the full negative correction leads to a different
optimization problem, which we can solve exactly for each triple.
\begin{proposition}\label{prop:net-remainder}
For the lattice and norm above,
\begin{equation}\label{eq:net-remainder}
 \min_{\substack{\yy\in\Lambda\\D=av-cu\ne0}}
 \left(\logplus F(\yy)-\log\frac{|D|}{M}\right)
       =\log\frac{c}{2R}.
\end{equation}
The minimum is attained at $\yy=M(-a,b-a)$.
\end{proposition}
\begin{proof}
Write $D=mM$. From the proof of Theorem~\ref{thm:mu}, we have
$F(\yy)\ge|m|c/(2R)$, so $\logplus F(\yy)-\log|m|\ge\log(c/(2R))$. For
$\yy=M(-a,b-a)$, we have $D=2abM$, whence $\yy\in\Lambda$ by
\eqref{eq:detcongruence}. Its three ratios are $-M$, $M(b-a)/c$, and
$M$. Since $|b-a|<c$ and $M\ge1$, we get $F(\yy)=M$ and
\[
 \logplus F(\yy)-\log\frac{|D|}{M}
   =\log M-\log(2ab)=\log\frac{c}{2R}.
\]
\end{proof}
Here $R_S(D)=\log|D|$ and $M_1=M$, so the minimized quantity is
precisely the remainder in \eqref{eq:full-truncated-remainder}. It may
be negative, and bounding it is weaker than bounding $E_S$ alone for
the same vector (the minimizer above can have large $F=M$). Even so, by
the same exponent change as in Theorem~\ref{thm:mu}, a uniform upper
bound $\varepsilon\log c+O_\varepsilon(1)$ on these minima for every
$\varepsilon>0$ is equivalent to the $abc$ conjecture. Thus we have
accounted for the full negative term explicitly, and the pointwise
construction does not yield that uniform bound.

\begin{proposition}
\label{prop:extension}
Let $E/\Q$ have degree $e$, and let $u,v\in\OO_E$ satisfy
$u\in A\OO_E$, $v\in C\OO_E$, $v-u\in B\OO_E$, and
$av-cu\ne0$. For each of the $e$ embeddings
$\tau:E\hookrightarrow\C$ put
\[
 F_\tau=\max\left\{\frac{|\tau u|}{a},\frac{|\tau v|}{c},
                                    \frac{|\tau(v-u)|}{b}\right\}.
\]
Then $\bigl(\prod_\tau F_\tau\bigr)^{1/e}\ge c/(2R)$.
\end{proposition}
\begin{proof}
Since the ideals $A\OO_E,B\OO_E,C\OO_E$ are pairwise coprime, we have
$D=av-cu\in M\OO_E$, so its nonzero norm has absolute value at least
$M^e$. On the other hand, writing $D=a(v-u)-bu$ gives
$|\tau D|\le2abF_\tau$ for every embedding $\tau$. Multiplying over
all $\tau$ and using $M/(2ab)=c/(2R)$, we get the stated bound.
\end{proof}
Note that Proposition~\ref{prop:extension} applies under the stated
integral divisibility conditions and makes no claim about arbitrary
denominators. It shows that passing to a field extension while keeping
these conditions does not remove the normalized archimedean size
obstruction. While our determinant constructions and subspace avoidance
are unconditional, Theorem~\ref{thm:mu} and
Proposition~\ref{prop:net-remainder} identify the uniform size bound
and the bound after the full negative correction, neither of which
follows from those constructions.

\subsection{The minimum positive-part error on a split line}
For the positive triple above, we also have a finite formula for the
uncorrected minimum. Pick a row of determinant $M$ in the sign
convention of \eqref{eq:detcongruence}. Let $\theta$ be the midpoint of
its extreme ratios, $W=c/R$, and $\|t\|_{\Z}=\min_{s\in\Z}|t-s|$. Then
\begin{equation}\label{eq:rounded-min}
 \mu(a,b,c)=\min_{1\le m\le\lfloor1+1/W\rfloor}
          \bigl(mW/2+\|m\theta\|_{\Z}\bigr).
\end{equation}
Indeed, negation preserves the norm, and because $(a,c)$ is primitive,
every row of determinant $mM$ is $m$ times the chosen row plus an
integral multiple of $(a,c)$. For $m>0$, its ratios have spread $mW$
and midpoint $m\theta$ up to an integer shift, so centering gives the
displayed value. Since $m=1$ gives at most $(W+1)/2$, any $m>1+1/W$ is
excluded. In particular, $m=1$ attains the minimum when $W\ge1$, while
for $W\le1$ the centered determinant-$M$ row already has zero positive
error.

Now fix a number field $K$, a finite set $S\supset S_\infty$, and
distinct elements $a_1,\ldots,a_q\in\mathcal O=\OO_{K,S}$ with $q\ge2$.
Consider the forms $L_\infty(X,Y)=Y$ and $L_k(X,Y)=X-a_kY$. Let
$\xx=(A,B)\in\mathcal O^2$ satisfy $B\prod_k(A-a_kB)\ne0$, put
$x=A/B$, and write $\mathfrak c=(A,B)$ for its content ideal in
$\mathcal O$. At each $\mathfrak p\notin S$, we set
\[
 e_\alpha=\ord_{\mathfrak p} L_\alpha(\xx)-\ord_{\mathfrak p}\mathfrak c,
 \qquad d_\alpha=(e_\alpha-1)^+,\qquad
 \ell_{\mathfrak p}=\log N\mathfrak p/[K:\Q],
\]
where $\alpha$ ranges over $\infty,1,\ldots,q$ and the dependence on
$\mathfrak p$ is suppressed. For these primitive forms, the level-one
counting sum is
\[
 R_1=\sum_{\mathfrak p\notin S,\alpha}\min(e_\alpha,1)\ell_{\mathfrak p}.
\]
We call $\yy=(U,V)\in\mathfrak c\oplus\mathfrak c$ a
\emph{truncating row} if
$\ord_{\mathfrak p}L_\alpha(\yy)\ge \ord_{\mathfrak p}\mathfrak c+d_\alpha$
for all $\alpha$ and all $\mathfrak p\notin S$ (with
$\ord_{\mathfrak p}(0)=+\infty$). These are the level-one congruences
in local primitive coordinates, and both these conditions and the
ratios defining $E_S$ are invariant under simultaneous rescaling of the
two rows.

\begin{theorem}\label{thm:split-line-error}
Let $\Delta=(q-1)h([\xx])-R_1$. The minimum of $E_S$ in \eqref{eq:E}
over independent truncating rows equals $\Delta^++O(1)$. One
independent truncating row $\yy$ satisfies
\[
 \logplus F_v(\xx,\yy)=\Delta^+/\#S+O(1)\qquad(v\in S).
\]
It can also be chosen to satisfy the stronger determinant conditions
\[
 \ord_{\mathfrak p}(BU-AV)\ge
 2\ord_{\mathfrak p}\mathfrak c+\sum_\alpha d_\alpha
 \qquad(\mathfrak p\notin S).
\]
The constants depend only on $K,S$ and the targets, uniformly in
$[\xx]$ and the choice of integral representative.
\end{theorem}
\begin{proof}
\emph{Determinant image.}
At each $\mathfrak p\notin S$, we divide both rows by a local generator
of $\mathfrak c$, and perform the following local calculation in these
divided coordinates, where the input is primitive and the auxiliary
coordinates are integral. If $e_k>0$, then $B$ is a local unit and
\[
 B(U-a_kV)=(BU-AV)+(A-a_kB)V.
\]
Since the second term has order at least $e_k$, the congruence at $a_k$
is equivalent to $\ord_{\mathfrak p}(BU-AV)\ge d_k$. If $e_\infty>0$,
then $A$ is a unit and the identity $AV=BU-(BU-AV)$ gives the same
equivalence for $d_\infty$. When $e_\alpha=0$, the congruence holds
automatically. Restoring the content, we see that the determinant
$BU-AV$ must lie in
\begin{equation}\label{eq:split-line-det-ideal}
 \mathfrak c^2\prod_{\mathfrak p\notin S}
                  \mathfrak p^{\max_\alpha d_\alpha}.
\end{equation}
Conversely, every element of this ideal is attained as a determinant:
it lies in $\mathfrak c^2=B\mathfrak c+A\mathfrak c$, and any solution
$(U,V)\in\mathfrak c\oplus\mathfrak c$ of $BU-AV$ equal to that element
satisfies all congruences by the same local equivalences.

\medskip\noindent
\emph{Product formula and local comparison.}
Put $D_{\mathfrak p}=\sum_\alpha d_\alpha$,
$N=\sum_{\mathfrak p\notin S}e_\infty\ell_{\mathfrak p}$, and
$A_0=\sum_{\mathfrak p\notin S}D_{\mathfrak p}\ell_{\mathfrak p}-2N$.
Let $P(X)=\prod_k(X-a_k)$ and
$\lambda_v=\log\max_k|1/(x-a_k)|_v$. The degree-$(q-1)$ homogenizations
of $P(X)/(X-a_k)$ have no common projective zero, because at $a_k$ the
$k$th cofactor is nonzero and at $\infty$ all have leading coefficient
$1$. Dividing the maximum of their absolute values by the $(q-1)$st
power of the coordinate maximum norm yields a positive continuous
function on the compact local projective line; its logarithm is
therefore bounded, giving
\[
 \lambda_v=(q-1)\logplus |x|_v-\log|P(x)|_v+O_v(1).
\]
Outside $S$, the valuation of $P(x)$ is $\sum_k e_k-qe_\infty$ (with
$k$ ranging over finite targets), so the product formula gives
$A_0-\sum_{v\in S}\log|P(x)|_v=(q-1)N-R_1$. We also have
$h([\xx])=N+\sum_{v\in S}\logplus |x|_v+O(1)$ (this is exact for
maximum norms, and the Euclidean archimedean normalization of
Section~\ref{sec:notation} changes it by at most $\frac12\log2$).
Hence
\begin{equation}\label{eq:split-line-sum}
 A_0+\sum_{v\in S}\lambda_v=\Delta+O(1).
\end{equation}

\medskip\noindent
\emph{Construction of one row.}
Set $\mathfrak J=\prod_{\mathfrak p\notin S}
\mathfrak p^{D_{\mathfrak p}-2e_\infty}$ in $\mathcal O$, and pick an
integral ideal $\mathfrak b$ in its inverse class from a fixed finite
table. For a generator $s_0$ of $\mathfrak J\mathfrak b$, the product
formula gives $\sum_{v\in S}\log|s_0|_v=A_0+\delta$, where
$\delta=\sum_{\mathfrak p\notin S}\ord_{\mathfrak p}(\mathfrak b)\ell_{\mathfrak p}$
is nonnegative and bounded by the maximum over the fixed table. Because
the logarithmic $S$-unit lattice has a fixed covering radius in the
hyperplane of sum zero, we can multiply $s_0$ by an $S$-unit to obtain
an element $s$ such that
\begin{equation}\label{eq:split-line-unit}
 \log|s|_v+\lambda_v=\Delta/\#S+O(1)\qquad(v\in S).
\end{equation}
Indeed, the shift from $(\log|s_0|_v+\lambda_v)_{v\in S}$ to its
constant mean vector has sum zero, and by \eqref{eq:split-line-sum}
that mean differs from $\Delta/\#S$ by a bounded amount; moreover,
multiplying by an $S$-unit leaves all exponents outside $S$ unchanged.

Since $\ord_{\mathfrak p}B=\ord_{\mathfrak p}\mathfrak c+e_\infty$, we
have $\ord_{\mathfrak p}(B^2s)\ge2\ord_{\mathfrak p}\mathfrak c+D_{\mathfrak p}$
for every $\mathfrak p\notin S$. By \eqref{eq:split-line-det-ideal}, we
can pick a lift $(U_0,V_0)\in\mathfrak c\oplus\mathfrak c$ with
$BU_0-AV_0=B^2s$. For every finite target,
\begin{equation}\label{eq:split-line-ratio}
 \frac{U_0-a_k V_0}{A-a_k B}-\frac{V_0}{B}=\frac{s}{x-a_k}.
\end{equation}
We claim that there exists $t\in\mathcal O$ such that $|V_0/B+t|_v$ is
bounded simultaneously on $S$, with a bound depending only on $K$ and
$S$. To see this, at the finite places in $S$ we choose a single
element of $K$, integral outside $S$, having the required residues
modulo the local integer rings: by the Chinese remainder theorem for
fractional ideals of $\OO_K$, the residue classes with denominators
bounded by $\mathfrak p^{n_{\mathfrak p}}$ are the components of
$\bigl(\prod_{\mathfrak p\in S,\ {\rm finite}}\mathfrak p^{-n_{\mathfrak p}}\bigr)/\OO_K$,
which yields a simultaneous choice for the residues of $-V_0/B$ even as
the denominators vary. We then add an element of $\OO_K$ to move the
remaining archimedean coordinates into a fixed fundamental
parallelepiped of the Minkowski lattice $\OO_K$, without changing the
finite residues.

Set $\yy=(U_0,V_0)+t(A,B)$. Then the determinant is still $B^2s\ne0$,
and the row still truncates by \eqref{eq:split-line-det-ideal}. By the
bound on $|V_0/B+t|_v$ and \eqref{eq:split-line-ratio}, the extreme
ratio size is at most a fixed multiple of
$\max(1,\max_k |s/(x-a_k)|_v)$. Conversely, $F_v$ bounds all ratio
differences up to a local triangle constant. Combining these two
inequalities with \eqref{eq:split-line-unit} gives the stated
place-by-place estimate for $\yy$.

\medskip\noindent
\emph{Lower bound.} For any independent truncating row, set
$s=(BU-AV)/B^2$. The loss from replacing $D_{\mathfrak p}$ by
$\max_\alpha d_\alpha$ has bounded weighted sum over all
$\mathfrak p\notin S$. Indeed,
\[
 D_{\mathfrak p}-\max_\alpha d_\alpha
 \le \sum_{k<j}\ord_{\mathfrak p}(a_k-a_j).
\]
To verify this, note that a pole cannot share the prime with a finite
target, while if two finite targets have positive orders, then the
normalized $B$ is a unit and subtraction gives
$\min(e_k,e_j)\le\ord_{\mathfrak p}(a_k-a_j)$; picking a maximal
$d_\alpha$ then bounds each remaining positive $d_k$ by one of these
pairwise terms. The right-hand side has a finite weighted sum depending
only on the targets, so \eqref{eq:split-line-det-ideal} and the product
formula give $\sum_{v\in S}\log|s|_v\ge A_0-O(1)$. Applying the
triangle bound for the ratio differences together with
\eqref{eq:split-line-sum}, we obtain $E_S\ge\Delta-O(1)$. Since also
$E_S\ge0$, we get the required lower bound. Finally, for fixed $\xx$,
bounding $E_S$ bounds all local ratios over $S$, and the two forms $Y$
and $X-a_1Y$ then force $U,V$ into a compact subset of
$\prod_{v\in S}K_v^2$. Because $\mathcal O$ embeds discretely in
$\prod_{v\in S}K_v$ (every nonzero $z\in\mathcal O$ satisfies
$\prod_{v\in S}|z|_v\ge1$ by the product formula), only finitely many
rows lie in any fixed sublevel set. Hence the nonempty set constructed
above has a minimum.
\end{proof}

\subsection{Polynomial additivity for arithmetic derivatives}
Pasten credits Pheidas with the idea of imposing further additivity
conditions \cite[\S1.2]{Pasten}. We consider two types of such
conditions. Let $(\psi_p)_p$ be integer weights of
finite support, and define
\[
 d_\psi(0)=0,\qquad
 d_\psi(t)=t\sum_{p\mid t}\frac{\ord_p(t)}p\psi_p
 \quad(t\in\Z\setminus\{0\}),
\]
where $\ord_p(t)=\ord_p(|t|)$. These values are integers and satisfy
the product rule $d_\psi(uv)=u d_\psi(v)+v d_\psi(u)$ (including for
zero or negative arguments). We write $d=d_\psi$ for short. In general
$d$ is not additive, and this notion is distinct from Buium's
$p$-derivation; see \cite[\S1.6]{Pasten}.

For a polynomial $P=\sum_{k,j}c_{kj}X^kY^j\in\Z[X,Y]$ in its collected
monomial expansion, we put
\[
 (dP)(X,Y)=\sum_{k,j}d(c_{kj})X^kY^j,\qquad
 \mathcal A_\psi(P;a,c)=d(P(a,c))-
                         \sum_{k,j}d(c_{kj}a^kc^j).
\]
Thus $\mathcal A_\psi(P;a,c)=0$ is the prescribed additivity condition.
Applying the product rule to each monomial gives
\begin{equation}\label{eq:termwise-derivative}
 \sum_{k,j}d(c_{kj}a^kc^j)
   =(dP)(a,c)+P_X(a,c)d(a)+P_Y(a,c)d(c).
\end{equation}
If $P$ is homogeneous of degree $L$ and $W=a d(c)-c d(a)$, then Euler's
identity rewrites the right-hand side as
$(dP)(a,c)+(L/a)P(a,c)d(a)+(W/a)P_Y(a,c)$, without using any additivity
of $d$.

\begin{proposition}\label{prop:redundant-additivity}
Let $a,b,c>0$ with $a+b=c$, and put
$T=d(a)+d(b)-d(c)$. For integers $r,s\ge0$ and $t\ge1$, set
$P=X^rY^s(Y-X)^t$. Then
\begin{equation}\label{eq:redundant-additivity}
 \mathcal A_\psi(P;a,c)
     =t a^r c^s b^{t-1}T-(dP)(a,c).
\end{equation}
In particular, if $\ell\ge1$ is an integer, $P_\ell=X^\ell Y^\ell(Y-X)^\ell$, and
$\psi_p=0$ for every prime $p\le\ell$, then
\[
 \mathcal A_\psi(P_\ell;a,c)=\ell a^\ell c^\ell b^{\ell-1}T.
\]
Any finite collection of these conditions, with the corresponding
coefficient weights zero, adds no equation to $T=0$.
\end{proposition}
\begin{proof}
Put $u=d(a)$, $v=d(c)$, and $w=d(b)$. Differentiating the evaluated
product $a^rc^sb^t$ by the product rule gives
\[
 r a^{r-1}c^sb^t u+s a^rc^{s-1}b^t v
                          +t a^rc^sb^{t-1}w,
\]
where the first or second term is omitted if its prefactor is zero. On
the other hand, $P_X(a,c)u+P_Y(a,c)v$ has the same first two terms and
last term $t a^rc^sb^{t-1}(v-u)$. Subtracting
\eqref{eq:termwise-derivative} yields \eqref{eq:redundant-additivity}.
For $P_\ell$, the nonzero coefficients are signed binomial coefficients
$\binom\ell j$, whose prime factors are at most $\ell$, so their
arithmetic derivatives vanish under the stated cutoff. Since the
multiplier of $T$ is nonzero, the last assertion follows.
\end{proof}

\begin{theorem}\label{thm:power-sum-annihilation}
Let $a,b,c>0$, $a+b=c$, and $\gcd(a,b)=1$. Suppose the weights
$\psi_p$ are supported on the primes dividing $abc$, with
$\psi_2=0$. Let $m,n$ be distinct positive integers. If
\[
 d(a^m+c^m)=d(a^m)+d(c^m),\qquad
 d(a^n+c^n)=d(a^n)+d(c^n),
\]
then $d(a)=d(c)=0$. If also $d(a)+d(b)=d(c)$, then
$d(b)=0$ and $W=0$. The assumption $\psi_2=0$ is unnecessary
when $b$ is odd.
\end{theorem}
\begin{proof}
The integers $a,b,c$ are pairwise coprime. For every $j\ge1$, we have
\[
 \gcd(a^j+c^j,ac)=1,\qquad
 \gcd(a^j+c^j,b)=\gcd(2a^j,b)=\gcd(2,b).
\]
Hence every prime contributing to $d(a^j+c^j)$ has zero weight, so
$d(a^j+c^j)=0$. Writing $u=d(a)$ and $v=d(c)$, we see from the
hypotheses that $m a^{m-1}u+m c^{m-1}v=0$ and
$n a^{n-1}u+n c^{n-1}v=0$. For $m<n$, the determinant of this system is
\[
 mn a^{m-1}c^{m-1}(c^{n-m}-a^{n-m})\ne0,
\]
because $0<a<c$. Therefore $u=v=0$, and the remaining assertions follow
immediately.
\end{proof}
When $m=2$ and $n=3$, dividing the two equations by $2$ and $3$ gives
the matrix with rows $(a,c)$ and $(a^2,c^2)$, whose determinant is
$ac(c-a)=abc$. Note that the conclusion applies to the three derivative
values; the weight vector itself need not vanish.

These results do not exclude all additional polynomial conditions. For
$(a,b,c)=(2,3,5)$ with weights $(\psi_2,\psi_3,\psi_5)=(-5,7,2)$ and
all other weights zero, compatibility holds and
$d(2^2+5^2)=d(29)=0=d(4)+d(25)$, while $W=29$. More generally, fix a
finite set of primes and let $B$ be the rational matrix of all
prescribed homogeneous equations in the weights (including any
cutoffs). If $w$ is the row representing $W$, then an integer solution
with $W\ne0$ exists if and only if
\[
 \rank\begin{pmatrix}B\\w\end{pmatrix}=\rank B+1.
\]
Indeed, the annihilator of $\ker_\Q B$ is the row space of $B$, and we
clear denominators of a rational solution when the ranks differ. This
provides a qualitative nonvanishing criterion rather than a small-norm
bound.

\section{Exact determinant optimization in higher dimension}
\label{sec:optimization}

In this section, we work over $\Q$ with $S=\{\infty\}$, and we put $N=n+1$.
Initially, the rational forms need only span $(\Q^N)^*$.
For $\xx\in\Q^N$ with $L_k(\xx)\ne0$ for all $k$, we define
\[
 F_{\xx}(\yy)=\max_k\frac{|L_k(\yy)|}{|L_k(\xx)|},\qquad
 \mathcal B_{\xx}=\{\yy\in\R^N:F_{\xx}(\yy)\le1\},
\]
\[
 \Delta_{\xx}=\max_{\mathbf v_1,\ldots,\mathbf v_n\in \mathcal B_{\xx}}
                    |\det(\xx,\mathbf v_1,\ldots,\mathbf v_n)|.
\]
Here $F_{\xx}$ is a norm, $F_{\xx}(\xx)=1$, and $\mathcal B_{\xx}$ is a
compact full-dimensional rational polytope. In particular,
$\Delta_{\xx}>0$.

\begin{theorem}\label{thm:polytope-min}
Let $\Gamma_j\subset\Z^N$ be arbitrary full-rank sublattices,
$1\le j\le n$, and let $M>0$. Then
\begin{equation}\label{eq:polytope-min}
 \min_{\substack{\yy_j\in\Gamma_j\ (1\le j\le n)\\
                 D=\det(\xx,\yy_1,\ldots,\yy_n)\ne0}}
 \left(\sum_{j=1}^n\logplus F_{\xx}(\yy_j)
                      -\log\frac{|D|}{M}\right)
             =\log\frac{M}{\Delta_{\xx}}.
\end{equation}
The minimum is attained, and both the maximum determinant and a minimizing
tuple can be found by a finite algorithm using rational arithmetic.
\end{theorem}
\begin{proof}
For any admissible tuple, we set $t_j=\max\{1,F_{\xx}(\yy_j)\}$.
Then $\yy_j/t_j\in \mathcal B_{\xx}$, so
$|D|\le\Delta_{\xx}\prod_jt_j$, which gives the lower bound.

A maximizing tuple in $\mathcal B_{\xx}^n$ can be chosen at vertices.
Indeed, with the other arguments fixed, the absolute determinant
at a convex combination does not exceed its largest value at a
vertex, so replacing each argument in turn preserves maximality.
All vertices of a rational polytope are rational and satisfy
$F_{\xx}=1$. For a maximizing tuple $(\mathbf v_j)$, we choose
positive integers $r_j$ clearing the coordinates of $\mathbf v_j$
in a lattice basis of $\Gamma_j$. Then
$\yy_j=r_j\mathbf v_j\in\Gamma_j$ and
\[
 F_{\xx}(\yy_j)=r_j,\qquad
 |D|=\Delta_{\xx}\prod_jr_j.
\]
These equalities give the claimed minimum. To compute it, we enumerate
the independent sets of $N$ bounding hyperplanes
$L_k(\mathbf v)=\pm|L_k(\xx)|$, solve their rational systems,
and keep those solutions that satisfy all the defining inequalities.
In this way we list all vertices; enumerating their $n$-tuples and clearing
denominators then gives the stated algorithm.
\end{proof}
We do not assert any bound on the size of the minimizing vectors.
In particular, both the common lattices $\Lambda_n(\xx)$ and
the separate row lattices $\Lambda_j(\xx)$ yield the same minimum
in \eqref{eq:polytope-min} for a fixed $M$, because the increase in the
positive error under row scaling is cancelled exactly by the
increase in the full negative determinant term.

The minimum above remains the infimum under algebraic avoidance
conditions on the whole tuple. To see this, we use only the elementary
nonvanishing of a polynomial on an integer grid, as in
\cite[Lemma~4.1]{Fuk10}; attainment is no longer automatic.
\begin{corollary}\label{cor:avoid-infimum}
Under the hypotheses of Theorem~\ref{thm:polytope-min}, let
$P$ be a nonzero real polynomial on $(\R^N)^n$. Then
\[
 \inf_{\substack{\yy_j\in\Gamma_j\ (1\le j\le n)\\
                  D\ne0,\ P(\yy_1,\ldots,\yy_n)\ne0}}
 \left(\sum_{j=1}^n\logplus F_\xx(\yy_j)
                   -\log\frac{|D|}{M}\right)
       =\log\frac{M}{\Delta_\xx}.
\]
Thus we may avoid any proper algebraic subset of the auxiliary
tuple space. In particular, each row may avoid a prescribed finite
union of proper linear subspaces, whether or not that union contains
$\xx$.
\end{corollary}
\begin{proof}
By Theorem~\ref{thm:polytope-min}, we have the lower bound and a minimizing tuple
$\vv_j\in\Gamma_j$ with $F_\xx(\vv_j)\ge1$ and
$|D_0|=\Delta_\xx\prod_j F_\xx(\vv_j)$.
There exists a tuple $\mathbf w=(\mathbf w_1,\ldots,\mathbf w_n)
\in\prod_j\Gamma_j$ with $P(\mathbf w)\ne0$.
Indeed, an invertible linear change of variables identifies this
product lattice with $\Z^{nN}$, and a nonzero polynomial cannot vanish
on that grid, by induction on the number of variables.
We set $\yy_j(t)=t\vv_j+\mathbf w_j$ for positive integers $t$.
Then the polynomial $P(t\vv_1+\mathbf w_1,\ldots,t\vv_n+\mathbf w_n)$
is nonzero at $t=0$, so it has only finitely many roots.
Moreover,
\[
 D(t)=t^nD_0+O(t^{n-1}),\qquad
 \left|\frac{F_\xx(\yy_j(t))}{t}-F_\xx(\vv_j)\right|
       \le\frac{F_\xx(\mathbf w_j)}{t}.
\]
Hence all sufficiently large integers $t$ give admissible tuples,
and their objectives converge to
$\sum_j\log F_\xx(\vv_j)-\log(|D_0|/M)=\log(M/\Delta_\xx)$.
For a proper algebraic subset, we choose a nonzero polynomial vanishing
on it. Row-wise avoidance of finitely many subspaces follows by
taking a product of nonzero linear forms vanishing on those
subspaces, with one factor in each relevant row variable.
\end{proof}

To see that the infimum need not be attained, we take $n=1$, $\xx=(1,1)$,
$\Gamma_1=\Z^2$, and the forms $X_0,X_1,X_0+X_1$.
Then $F_\xx(u,v)=\max(|u|,|v|)$ and $\Delta_\xx=2$.
Let $\mathcal Z=\ker(X_0+X_1)$, which does not contain $\xx$.
For nonzero integral $(u,v)$, equality in
$|v-u|\le2\max(|u|,|v|)$ holds precisely when $v=-u$,
so every unrestricted minimizer lies in $\mathcal Z$.
Nevertheless, $(u,v)=(t,1-t)$ avoids $\mathcal Z$ and has objective
$\log(Mt/(2t-1))$, which tends to $\log(M/2)$.
Note that this is a pointwise assertion; the approximating rows can grow
arbitrarily large.

\begin{corollary}\label{cor:exact-orders-infimum}
In the rational setting of Theorem~\ref{thm:polytope-min}, fix
an integer $Q\ge1$ and integral vectors $\mathbf a_1,\ldots,\mathbf a_n$.
Restrict each auxiliary row to $\mathbf a_j+Q\Z^N$. Then
\[
 \inf_{\substack{\yy_j\in\mathbf a_j+Q\Z^N\\D\ne0}}
 \left(\sum_{j=1}^n\logplus F_\xx(\yy_j)
                 -\log\frac{|D|}{M}\right)
 =\log\frac{M}{\Delta_\xx}.
\]
In particular, the same infimum holds under all-prime lower bounds
and the exact original-support conditions of
Theorem~\ref{thm:exact-support}.
\end{corollary}
\begin{proof}
The determinant bound giving the lower bound holds for every tuple.
By Theorem~\ref{thm:polytope-min} with $\Gamma_j=\Z^N$, we choose an integral minimizing tuple $\vv_j$ with $F_\xx(\vv_j)\ge1$.
The rows $\yy_j(t)=Qt\vv_j+\mathbf a_j$ lie in the prescribed
congruence classes. As the positive integer $t$ tends to infinity, their determinant
divided by $(Qt)^n$ tends to $\det(\xx,\vv_1,\ldots,\vv_n)\ne0$,
and $F_\xx(\yy_j(t))/(Qt)$ tends to $F_\xx(\vv_j)$.
Thus their objectives tend to the asserted infimum.
For the final assertion, we choose one tuple from
Theorem~\ref{thm:exact-support}. Since only finitely many primes impose a nontrivial condition, its finite-place conditions persist
on a product of sufficiently small integral congruence classes.
\end{proof}

Hence even exact local order reduction does not by itself improve the optimized
full remainder. This infimum allows arbitrarily large
auxiliary rows and does not assert attainment within the chosen
congruence classes; it is also distinct from minimizing $|D|$ alone.

\begin{proposition}\label{prop:Delta-comparison}
Assume the forms are in general position, and let $I$ index the
$N$ smallest values $|L_k(\xx)|$. Uniformly in $\xx$, we have
\begin{equation}\label{eq:Delta-comparison}
 \log\Delta_{\xx}=\sum_{k\in I}\log|L_k(\xx)|+O(1).
\end{equation}
\end{proposition}
\begin{proof}
Let $A_I$ be the coefficient matrix of the selected forms and put
$B_I=\operatorname{diag}(L_k(\xx)^{-1})A_I$. Then
$B_I\xx=\mathbf1=(1,\ldots,1)$ and
\[
 |\det B_I|=\frac{|\det A_I|}{\prod_{k\in I}|L_k(\xx)|}.
\]
We write each form as $L_{\ell}=\sum_{k\in I}c_{\ell,I,k}L_k$, and choose
$\kappa\ge1$ larger than all the finitely many sums
$\sum_k|c_{\ell,I,k}|$. From the ordering of the values, we obtain
\[
 \kappa^{-1}[-1,1]^N\subset B_I\mathcal B_{\xx}\subset[-1,1]^N.
\]
Indeed, for the first inclusion, the selected constraints are immediate,
and each unselected value at a point in the smaller box is at most
$\max_{k\in I}|L_k(\xx)|\le|L_{\ell}(\xx)|$.
On the full cube, Hadamard's inequality bounds the determinant
with first row $\mathbf1$ by $N^{N/2}$, while the choices
$\mathbf1-2\mathbf e_j$, $1\le j\le n$, give absolute determinant
$2^n$. Scaling these $n$ rows by $\kappa^{-1}$, we get
\[
 \frac{2^n}{\kappa^n}\frac{\prod_{k\in I}|L_k(\xx)|}{|\det A_I|}
 \le\Delta_{\xx}\le
 N^{N/2}\frac{\prod_{k\in I}|L_k(\xx)|}{|\det A_I|}.
\]
Since there are only finitely many choices for $I$, this proves the proposition.
\end{proof}

Still assuming general position, we take primitive integral coefficient
rows and a primitive integral vector $\xx$. Recall the all-prime quantities
from Theorem~\ref{thm:all-prime}:
\[
 N_{\infty,n}([\xx],L_k)=\sum_p\min\{\ord_pL_k(\xx),n\}\log p,
 \qquad
 M_n^*(\xx)=\prod_p p^{\sum_k\max\{\ord_pL_k(\xx)-n,0\}}.
\]
These definitions do not assert an index formula at bad primes;
their exact identity is
$\log M_n^*=\sum_k\log|L_k(\xx)|-\sum_kN_{\infty,n}$.
For every unselected form in Proposition~\ref{prop:Delta-comparison},
its value is bounded above and below by fixed positive multiples of
$\norm{\xx}_\infty$, as we see from the inverse selected coefficient matrix for the
lower bound and the coefficient norm for the upper bound. Hence
\begin{equation}\label{eq:optimized-truncated-gap}
 \log\frac{M_n^*(\xx)}{\Delta_{\xx}}
    =(q-n)h([\xx])-\sum_kN_{\infty,n}([\xx],L_k)+O(1).
\end{equation}
Thus a uniform bound of the form $\varepsilon h+O_\varepsilon(1)$ for the
minimum in \eqref{eq:polytope-min}, with $M=M_n^*$, is equivalent
to the corresponding truncated inequality, with the same allowed
exceptional union. This holds for any prescribed full-rank
row lattices, including those defined by all-prime congruences,
though the exact optimization itself does not prove the uniform bound.

We can also compare this with the \emph{product} of the quotient
successive minima. This follows directly from Minkowski's
second theorem in the form
$\operatorname{vol}(B)\prod_k\lambda_k(B,L)\le2^n\det L$
for an origin-symmetric convex body $B$ and a full-rank lattice $L$;
see \cite[Chapter~VIII]{Cassels}.
For every integer $r\ge0$, we use the all-prime level-$r$ count
$N_{\infty,r}([\xx],L_k)=\sum_p\min(m_{k,p},r)\log p$ and the
factor $M_r^*(\xx)=\prod_p p^{\sum_k(m_{k,p}-r)^+}$.
\begin{proposition}\label{prop:product-minima}
Let $\xx\in\Z^{n+1}$ be primitive and let
$\Gamma\subseteq\Z^{n+1}$ be a full-rank lattice containing $\xx$.
Put $m=[\Z^{n+1}:\Gamma]$ and let $\lambda_1,\ldots,\lambda_n$
be the successive minima of $\pi\Gamma$ for $\overline F_\xx$.
Then
\begin{equation}\label{eq:product-minima}
 \frac{m}{\Delta_\xx}\le\prod_{k=1}^n\lambda_k
                     \le\frac{n!m}{\Delta_\xx}.
\end{equation}
For the general-position integral forms above and
$\Gamma=\Lambda_r^*(\xx)$ for any integer $r\ge0$, we have
\begin{equation}\label{eq:product-truncated}
 -C'_L\le\sum_{k=1}^n\log\lambda_k
          -\log\frac{M_r^*(\xx)}{\Delta_\xx}\le\log(n!).
\end{equation}
Here $C'_L=(q-n+1)\sum_p c_p\log p$, with $c_p$ as in
Theorem~\ref{thm:all-prime}; this constant is independent of $r$.
Consequently, the uniform level-$r$ truncated inequality is
equivalent to
$\prod_k\lambda_k(\xx)\ll_\varepsilon H([\xx])^\varepsilon$
for every $\varepsilon>0$, with the same permitted exceptional union.
\end{proposition}
\begin{proof}
We extend $\xx$ to a unimodular integral basis and use the remaining
basis vectors as coordinates on $V_\xx$. In these coordinates,
$\pi\Z^{n+1}=\Z^n$, the quotient lattice $L=\pi\Gamma$ has
covolume $m$, and determinants in the quotient agree in absolute
value with $\det(\xx,\yy_1,\ldots,\yy_n)$.
The quotient unit ball is $B=\pi \mathcal B_\xx$.
Choose independent vectors $\mathbf a_k\in L$ realizing the successive
minima. Their determinant is a nonzero integer multiple of $m$,
while its absolute value is at most
$\Delta_\xx\prod_k\lambda_k$. This gives the lower bound.

Next, choose $\mathbf b_k\in B$ whose determinant has absolute value
$\Delta_\xx$. The convex hull of $\pm\mathbf b_1,\ldots,
\pm\mathbf b_n$ lies in $B$ and has volume
$2^n\Delta_\xx/n!$. By Minkowski's second theorem, we obtain
\[
 \prod_k\lambda_k\le\frac{2^nm}{\operatorname{vol}(B)}
                         \le\frac{n!m}{\Delta_\xx}.
\]

For the specified congruence lattice, we set
$a_k=\prod_p p^{(m_{k,p}-r)^+}$. Then $\Gamma$ is the kernel of the map
$\Z^{n+1}\to\bigoplus_k\Z/a_k\Z$ given by the forms,
so $m$ divides $\prod_k a_k=M_r^*$. A basis of $\Gamma$
starting with $\xx$ has determinant of absolute value $m$;
by the column-factorization proof of Theorem~\ref{thm:all-prime}
with $r$ in place of $n$, we have
\[
 \ord_p m\ge\sum_k(m_{k,p}-r)^+
                   -c_p-(q-n)(c_p-r)^+
             \ge\sum_k(m_{k,p}-r)^+-(q-n+1)c_p.
\]
Hence $m\ge e^{-C'_L}M_r^*$.
Combining these bounds with \eqref{eq:product-minima} yields
\eqref{eq:product-truncated}. The final assertion follows by substituting the counting identity
\eqref{eq:all-level-gap} below.
\end{proof}
Notice that the logarithms in \eqref{eq:product-truncated} are ordinary
logarithms rather than $\logplus$, so small minima can compensate for
large ones. Thus this criterion is distinct from a bound on the largest
minimum and concerns the full determinant correction.

From the counting identity and the proof of
\eqref{eq:optimized-truncated-gap}, we obtain, for every $r\ge0$,
\begin{equation}\label{eq:all-level-gap}
 \log\frac{M_r^*(\xx)}{\Delta_\xx}
  =(q-n)h([\xx])-\sum_kN_{\infty,r}([\xx],L_k)+O_L(1),
\end{equation}
where the error is independent of $\xx$ and $r$.
These identities do not put the different levels on the same
footing with respect to the permitted exceptional set.

\begin{theorem}\label{thm:sharp-linear-truncation}
Fix $n\ge2$ and $1\le r<n$. There exist $n+2$ integral linear
forms in general position for which, whenever $0<\varepsilon<1-r/n$,
no finite union $Z$ of proper rational linear subspaces can make
\begin{equation}\label{eq:lower-level-failure}
 h([\xx])\le\sum_{k=0}^{n+1}N_{\infty,r}([\xx],L_k)
                      +\varepsilon h([\xx])+O(1)
\end{equation}
hold at all primitive integer points outside $Z$ on which the
forms are nonzero.
\end{theorem}
\begin{proof}
We take $L_j=X_j$ for $0\le j\le n$ and
$L_{n+1}=X_0+\cdots+X_n$. Every maximal coefficient minor is
$\pm1$. For $t=2^m$ with $m\ge1$, we set
\[
 \xx(t)=\left(\binom n0,\binom n1t,\ldots,\binom nn t^n\right).
\]
Since the first coordinate is $1$, the vector is primitive, and
all its form values are positive. Its height is
$n\log t+O_n(1)$. All prime divisors of its coordinates belong
to the fixed finite set of primes dividing
$2\prod_{j=0}^n\binom nj$, so the sum of their level-$r$ counts
is $O_{n,r}(1)$. The remaining form has value
$(1+t)^n$, and hence
\[
 N_{\infty,r}([\xx(t)],L_{n+1})
   =r\log\rad(1+t)\le r\log(1+t).
\]
Inequality \eqref{eq:lower-level-failure} would therefore imply
$(n-r-n\varepsilon)\log t\le O_{n,r,\varepsilon}(1)$,
which is impossible as $m\to\infty$.

Every proper rational linear subspace is contained in a hyperplane.
Restricting a nonzero linear form to this family gives a nonzero
polynomial $\sum_j\alpha_j\binom nj t^j$ of degree at most
$n$, which vanishes for only finitely many values of $t$.
Thus a finite union of proper linear subspaces removes only finitely
many members of the family. This completes the proof.
\end{proof}
This family lies on a rational normal curve, which a proper
algebraic exceptional set can contain. Hence the theorem
does not disprove a level-one conjecture with that broader
class of exceptional sets, nor does it prove the level-$n$
conjecture; rather, it gives an explicit lower-level obstruction.

\begin{corollary}\label{cor:conic-exact}
For $n=2$, the forms $X_0,X_1,X_2,X_0+X_1+X_2$, and
$\xx=(1,2t,t^2)$ with $t=2^m$, $m\ge1$, we have
\[
 \Delta_\xx=8t^3,\qquad
 M_1^*(\xx)=\frac{t^3(t+1)^2}{2\rad(t+1)}.
\]
For any prescribed full-rank integral row lattices, the minimum
of the full level-one remainder in Theorem~\ref{thm:polytope-min}
is therefore
\begin{equation}\label{eq:conic-remainder}
 \log\frac{(t+1)^2}{16\rad(t+1)}
       \ge\log(t+1)-\log16
       \ge\tfrac12h([\xx])-O(1).
\end{equation}
The same value is an infimum if an arbitrary proper algebraic
subset of auxiliary tuples is excluded.
\end{corollary}
\begin{proof}
All coordinates of $\xx$ are positive, so the last
form's constraint is implied by the three coordinate constraints,
and $\mathcal B_\xx=[-1,1]\times[-2t,2t]\times[-t^2,t^2]$.
After dividing the columns by $1,2t,t^2$, the first determinant
row is $(1,1,1)$. The maximum absolute determinant with the
other rows in $[-1,1]^3$ is $4$: maxima occur at sign vertices,
where the determinant is divisible by $4$ and has absolute
value at most $3^{3/2}<8$, and the rows $(1,1,-1),(1,-1,1)$ attain
$4$. Thus $\Delta_\xx=4(2t^3)$.
Since $t+1$ is odd, the products of form values and their
radicals are $2t^3(t+1)^2$ and
$4\rad(t+1)$, respectively, whose ratio is $M_1^*$.
We now apply Theorem~\ref{thm:polytope-min} and
Corollary~\ref{cor:avoid-infimum}, together with
$\rad(t+1)\le t+1$ and $h([\xx])=2\log t+O(1)$.
\end{proof}

\begin{proposition}\label{prop:plane-optimization}
For $\xx_T=(1,T,-T)$, $T\ge1$, and the four forms of
Theorem~\ref{thm:counterexample}, we have $\Delta_{\xx_T}=4T$.
If $T=2^m$ with $m\ge2$, then the least full truncated remainder is
$\log(T/64)$, even under the separate conditions
$\yy_1\in\Lambda_1(\xx_T)$, $\yy_2\in\Lambda_2(\xx_T)$.
For any fixed $0<\varepsilon<1$, any finite union of proper rational
subspaces outside which the level-two truncated inequality holds
must contain the plane $W=\{X_1+X_2=0\}$.
\end{proposition}
\begin{proof}
The map $\mathbf y\mapsto(y_0,y_0+y_1+y_2,y_1/T)$ sends
$\xx_T$ to $(1,1,1)$ and $\mathcal B_{\xx_T}$ into $[-1,1]^3$, and
its determinant has absolute value $1/T$. The maximum determinant
on this cube with first row $(1,1,1)$ is $4$: at sign vertices,
subtracting the first row shows that it is divisible by $4$, and it has
absolute value at most $3^{3/2}<8$. Thus $\Delta_{\xx_T}\le4T$.
On the other hand, the vectors
\[
 \mathbf v_1=(1,T-2,-T),\qquad \mathbf v_2=(1,-T,T)
\]
belong to $\mathcal B_{\xx_T}$ and give absolute determinant $4T$,
which proves equality.

There are no bad primes for these forms. For $T=2^m$ with $m\ge2$, we have
\[
 M_2(\xx_T)=T^2/16,\qquad
 \sum_kN_{\infty,2}([\xx_T],L_k)=4\log2.
\]
By Theorem~\ref{thm:polytope-min}, the minimum is $\log(T/64)$.
Explicitly, it is attained under the separate row conditions by
$\yy_1=(T/2)\mathbf v_1$ and $\yy_2=(T/4)\mathbf v_2$,
whose norms are $T/2,T/4$ and whose absolute determinant is $T^3/2$.

Since the counting sum is constant while the height tends
to infinity, the truncated inequality fails at all sufficiently large points of
this family. A proper subspace not containing $W$ meets $W$ in at
most a line, which contains at most one of these distinct projective
directions, so finitely many such subspaces cannot cover the tail.
Finally, any proper subspace of $\Q^3$ containing $W$ equals $W$.
\end{proof}
Here the optimization uses $S=\{\infty\}$, whereas the original
counterexample to Hypothesis 7.31 uses $S=\{\infty,2\}$.
This result explains a necessary exceptional plane and does not
contradict a truncated conjecture allowing such exceptions.

This optimization also has an analogue for several places. In that setting,
the appropriate domain consists of $S$-integer modules, and the minimum
must in general be replaced by an infimum. The proof below uses
weak approximation and does not estimate the heights of
the auxiliary vectors.

\begin{theorem}\label{thm:adelic-infimum}
Let $K$ be a number field, let $S$ be a finite set containing all its archimedean places,
and let $\xx\in\OO_{K,S}^{n+1}\setminus\{0\}$. Suppose the
$K$-linear forms $L_0,\ldots,L_q$ span the dual space and every
$L_k(\xx)\ne0$. For $v\in S$, put
\[
 \mathcal B_{\xx,v}=\{\zz\in K_v^{n+1}:F_v(\xx,\zz)\le1\},\qquad
 \Delta_{\xx,v}=\max_{\zz_1,\ldots,\zz_n\in \mathcal B_{\xx,v}}
           |\det(\xx,\zz_1,\ldots,\zz_n)|_v,
\]
where the absolute values and $F_v$ have the normalization of
Sections~\ref{sec:notation} and~\ref{sec:determinant}.
Let $\Gamma_1,\ldots,\Gamma_n$ be full-rank
$\OO_{K,S}$-submodules of $\OO_{K,S}^{n+1}$, which need not be
nested or contain $\xx$. Then for every real $M>0$,
\begin{equation}\label{eq:adelic-infimum}
 \inf_{\substack{\yy_j\in\Gamma_j\ (1\le j\le n)\\
                  D=\det(\xx,\yy_1,\ldots,\yy_n)\ne0}}
 \bigl(E_S(\xx;\yy_1,\ldots,\yy_n)-R_S(D)+\log M\bigr)
 =\log M-\sum_{v\in S}\log\Delta_{\xx,v}.
\end{equation}
\end{theorem}
\begin{proof}
Since the forms span the dual, each $\mathcal B_{\xx,v}$ is compact and has nonempty interior,
so the displayed maximum exists and is positive.
For a nonzero vector $\zz$, the value $F_v(\xx,\zz)$ is the
absolute value of one of the nonzero ratios
$L_k(\zz)/L_k(\xx)$, so multiplying by a local scalar
normalizes this value to $1$. Normalizing each row in this way, we get
\[
 |D|_v\le\Delta_{\xx,v}\prod_{j=1}^n F_v(\xx,\yy_j).
\]
By the product formula, $R_S(D)=\sum_{v\in S}\log|D|_v$.
Taking logarithms gives the lower bound in
\eqref{eq:adelic-infimum}.

For the reverse bound, we first establish a scalar approximation fact:
for any positive numbers $B_v$ ($v\in S$), there exists
$\alpha\in\OO_{K,S}$ such that $|\alpha|_v\ge B_v$ at every $v\in S$.
Let $S_f$ be the set of finite places in $S$, let $\mathfrak p_v$ be
their prime ideals in $\OO_K$, and put
$\mathfrak a=\prod_{v\in S_f}\mathfrak p_v^{-1}$.
By the Chinese remainder theorem for the invertible module
$\mathfrak a$, there is an element $\beta\in\mathfrak a$ whose
class in each $\mathfrak a/\mathfrak p_v\mathfrak a$ is nonzero.
Then $\ord_v\beta=-1$ for every $v\in S_f$, and
$\ord_w\beta\ge0$ at all finite places outside $S$.
A sufficiently large power $\beta^r$ meets the finite-place lower
bounds. We then multiply it by a sufficiently large positive rational
integer $t$ congruent to $1$ modulo the product of the rational
primes below $S_f$; this leaves those finite absolute
values unchanged and meets every archimedean lower bound. If $S_f$ is empty,
we take $\beta=1$ and any sufficiently large $t$. Note that this construction
does not require the prime ideals to be principal.

Now let $\uu_j\in K^{n+1}$ be nonzero. By full rank, we can
express $\uu_j$ in a $K$-basis contained in $\Gamma_j$, and
choose a positive rational integer $c_j$ clearing its coefficients into
$\OO_K$, so that $c_j\uu_j\in\Gamma_j$. Applying the scalar fact with
$B_v=F_v(\xx,c_j\uu_j)^{-1}$, we obtain $\alpha_j\in\OO_{K,S}$ such that
$\yy_j=\alpha_jc_j\uu_j\in\Gamma_j$ and
$F_v(\xx,\yy_j)\ge1$ at every place of $S$. If
$\det(\xx,\uu_1,\ldots,\uu_n)\ne0$, then homogeneity at each place gives
\begin{align*}
 E_S(\xx;\yy_1,\ldots,\yy_n)-R_S(D)
 =\sum_{v\in S}\left(\sum_{j=1}^n\log F_v(\xx,\uu_j)
       -\log|\det(\xx,\uu_1,\ldots,\uu_n)|_v\right).
\end{align*}
Here all scalar factors have canceled, and no upper bound on their heights
has been used.

Finally, we choose a maximizing local tuple at each $v\in S$. Its determinant
is nonzero, and every row has $F_v$-value $1$, since otherwise
normalizing that row would increase the determinant.
By weak approximation, $K$ is dense in
$\prod_{v\in S}K_v$ (see \cite[Theorem~7.20 and the following
paragraph]{Milne}), so we can find global tuples
$(\uu_1,\ldots,\uu_n)$ arbitrarily close to all these local
tuples simultaneously. Their determinants remain nonzero, and the
continuous homogeneous expression above tends to
$-\sum_{v\in S}\log\Delta_{\xx,v}$. Clearing and scaling the
rows as above gives the upper bound and hence the equality.
\end{proof}

\begin{remark}
The infimum need not be attained. Take $K=\Q$,
$S=\{\infty,2\}$, $\xx=(1,1)$, the forms $X_0,X_1$,
$\Gamma_1=\Z[1/2]^2$, and $M=1$. Then
$\Delta_{\xx,\infty}=2$, $\Delta_{\xx,2}=1$, and the infimum
is $-\log2$. Indeed, $\yy_m=(-m,m+1)$ has
$D=2m+1$, $F_\infty=m+1$, and $F_2=1$, which gives
$\log((m+1)/(2m+1))\to-\log2$.
However, equality in the archimedean determinant bound would require
$\yy=(-t,t)$ with $t\ne0$, and in that direction
$|D|_2/F_2=1/2<\Delta_{\xx,2}$, so equality at both places
is impossible.

The module hypothesis also matters. If instead we restrict the row
to the ordinary integer lattice $2\Z^2$, then $F_\infty\ge2$,
$F_2\le1/2$, $|D|_\infty\le2F_\infty$, and $|D|_2\le1/2$.
From these inequalities we have $E_S-R_S(D)\ge0$. Since the rows
$2(-m,m+1)$ approach $0$, the actual infimum is $0$.
This lattice is not a $\Z[1/2]$-module and therefore falls outside
Theorem~\ref{thm:adelic-infimum}.
\end{remark}

\begin{corollary}\label{cor:adelic-algebraic-avoidance}
In Theorem~\ref{thm:adelic-infimum}, excluding any proper
$K$-algebraic subset $Z$ of the affine space of auxiliary tuples
does not change the infimum.
\end{corollary}
\begin{proof}
Choose a nonzero polynomial $P$ over $K$ vanishing on $Z$.
The set where $P\ne0$ is dense in every nonempty local open
subset, because a nonzero polynomial over an infinite local field
cannot vanish on an open box, by induction on the number of
variables. We perturb the maximizing tuple at one place and then
use weak approximation, as in the proof of the theorem, to obtain global
tuples $\uu$ with $P(\uu)\ne0$, nonzero determinant, and
homogeneous objective arbitrarily close to the lower bound.

Next, choose $c_j\ne0$ with $c_j\uu_j\in\Gamma_j$. We reuse the
element $\beta\in\OO_{K,S}$ from the scalar construction in
that proof, and fix a power $\beta^l$ large enough at every
finite place of $S$ for all these rows. Put
$A=\prod_{p\text{ below }S_f}p$, with the empty product equal to $1$.
For integers $t_j\equiv1\pmod A$, we set
$\yy_j=c_j\beta^l t_j\uu_j$. Then these rows remain in $\Gamma_j$,
$F_v(\xx,\yy_j)\ge1$ at every finite $v\in S$, and sufficiently large positive $t_j$ give the same inequalities at all archimedean places. The polynomial
\[
 P(c_1\beta^l T_1\uu_1,\ldots,c_n\beta^l T_n\uu_n)
\]
is nonzero, since evaluating at $T_j=(c_j\beta^l)^{-1}$ yields
$P(\uu)\ne0$. A nonzero polynomial cannot vanish on a
Cartesian product of infinite arithmetic-progression tails,
again by induction on the number of variables. Thus we can
choose large $t_j$ with $P(\yy)\ne0$.
By homogeneity, all row scalars cancel just as in the theorem,
and the restricted tuples approach the same lower bound.
\end{proof}
This corollary imposes no upper bound on the heights of the
auxiliary rows; it concerns the specified objective and is
not an impossibility statement for other auxiliary constructions.

\section{Arithmetic applications}
\label{sec:applications}

The results quoted in this section are established theorems. We use
their applications to illustrate what the Subspace Theorem can control on a
fixed multiplicative group without a truncation hypothesis.

\begin{theorem}[Evertse--Schlickewei--Schmidt, \cite{ESS}, Theorem 1.1]
Let $K$ have characteristic zero, $t\ge2$, and let
$\Gamma\subset(K^*)^t$ be a subgroup of finite rank $r$.
For fixed nonzero $a_1,\ldots,a_t$, the equation
$a_1z_1+\cdots+a_tz_t=1$ has at most
\[
 \exp\bigl((6t)^{3t}(r+1)\bigr)
\]
solutions in $\Gamma$ for which no nonempty proper subsum vanishes.
\end{theorem}
Here rank means the dimension of $\Gamma\otimes_{\Z}\Q$.
In particular, if each variable ranges over one scalar group of
rank $s$, then the product group has rank $ts$, not $s$.
For the two-variable equation, we have the following sharper bound.
\begin{theorem}[Beukers--Schlickewei, \cite{BS}, Theorem 1.1]
If $\Gamma\subset(\C^*)^2$ has finite rank $r$, then the equation
$u+v=1$ has at most $2^{8r+8}$ solutions in $\Gamma$.
\end{theorem}
Their theorem is stated for the division closure of a finitely
generated group, and any finite-rank group embeds in such a closure.
Note that these are bounds for the number of solutions, not for their heights.

\begin{corollary}\label{cor:fixed-support}
Let $\mathcal P$ be a fixed set of $s$ rational primes. There are
at most $2^{16s+8}$ ordered primitive positive triples $a+b=c$
whose prime divisors all belong to $\mathcal P$.
\end{corollary}
\begin{proof}
The pair $(a/c,b/c)$ solves $u+v=1$ in
$(\Z[\mathcal P^{-1}]^*)^2$, which is a group of rank $2s$.
A primitive positive triple is uniquely recovered from this pair
by clearing denominators and dividing by the common gcd.
Applying the preceding theorem yields the bound.
\end{proof}
We do not claim that this bound is optimal. Finiteness itself follows
directly from Theorem~\ref{thm:classical-ST}: for $S$-units $u,v$
with $u+v=1$, we apply it to the three forms $X,Y,X+Y$ at $[u:v]$.
Their finite counting functions outside $S$ vanish, so the first
main identity gives $3h+O(1)$ for their total proximity,
whereas the Subspace Theorem gives $(2+\varepsilon)h+O(1)$ outside
finitely many lines. Choosing $\varepsilon<1$ and applying Northcott's theorem
gives finiteness, since each excluded line meets $u+v=1$ in at most one point.
Fixing the prime support is essential for this argument.

For the next application, we say that positive integers $u,v>1$ are
\textbf{multiplicatively independent} if $u^av^b=1$ for integers
$a,b$ implies $a=b=0$.
\begin{theorem}[Corvaja--Zannier, \cite{CZ}, Proposition 2, rational specialization]
\label{thm:CZ}
Fix a finite set of primes $\mathcal P$ and $\varepsilon>0$.
Apart from finitely many pairs, integers $u,v>1$ whose prime
divisors belong to $\mathcal P$ and which satisfy
\[
 \gcd(u-1,v-1)>\max(u,v)^\varepsilon
\]
obey $u^a=v^b$ for coprime positive integers $a,b$ with
$\max(a,b)\le\varepsilon^{-1}$.
\end{theorem}
To deduce this formulation from the cited theorem, note that its generalized
gcd sum at a finite prime $p$ is
$\min(\ord_p(u-1),\ord_p(v-1))\log p$, while the infinite term is zero.
Their sum is $\log\gcd(u-1,v-1)$, and the heights of $u,v$ are
$\log u,\log v$. Here the exceptional equations describe algebraic
subtori rather than linear subspaces, and the finite exceptional set must
also be kept.

\begin{corollary}\label{cor:powers-gcd}
For multiplicatively independent integers $A,B>1$ and every
$\varepsilon>0$, there is $C_{A,B,\varepsilon}>0$ such that
\begin{equation}\label{eq:powers-gcd}
 \gcd(A^m-1,B^l-1)\le
 C_{A,B,\varepsilon}\max(A^m,B^l)^\varepsilon
 \qquad(m,l\ge1).
\end{equation}
Moreover, for the usual rational logarithmic height $h_{\Q}$,
\[
 h_{\Q}\left(\frac{A^m-1}{B^l-1}\right)
   =\max(m\log A,l\log B)+o\bigl(\max(m\log A,l\log B)\bigr)
\]
as $\max(m,l)\to\infty$.
\end{corollary}
\begin{proof}
We apply Theorem~\ref{thm:CZ} with the set of primes dividing $AB$.
Since every pair $(A^m,B^l)$ is multiplicatively independent, only
finitely many exceptional pairs remain. Moreover, the map from $(m,l)$ to
the pair $(A^m,B^l)$ is injective, so increasing $C$ covers those pairs and proves
\eqref{eq:powers-gcd}. Finally, if $g=\gcd(A^m-1,B^l-1)$, then
\[
 h_{\Q}\left(\frac{A^m-1}{B^l-1}\right)
 =\log\max(A^m-1,B^l-1)-\log g.
\]
The first term is $\max(m\log A,l\log B)+O(1)$, and by the bound for every
$\varepsilon>0$, the second is $o(\max(m\log A,l\log B))$.
\end{proof}
The cited gcd theorem gives no effective bound here for the heights
of its finitely many isolated exceptions. It controls common prime
factors on a fixed multiplicative group, which is different from
controlling the excess multiplicities in arbitrary linear-form
values. Thus none of these applications supplies the unproved uniform
bound in \eqref{eq:optimized-truncated-gap}.

There are also unconditional bounds with varying prime support.
For the multiplicities relevant to truncation, Pasten's theorem
\cite[Theorem~2.5]{Pasten24} shows that for every $\varepsilon>0$,
there exists $C_\varepsilon\ge1$ such that every primitive positive
triple $a+b=c$ satisfies
\[
 \prod_{p\mid abc}\ord_p(abc)
       \le C_\varepsilon\rad(abc)^{8/3+\varepsilon}.
\]
This input comes from the modular approach rather than from
the auxiliary-vector construction. Writing $R=\rad(abc)$ and $T>1$,
we immediately obtain
\[
 \#\{p\mid abc:\ord_p(abc)\ge T\}
 \le\frac{(8/3+\varepsilon)\log R+\log C_\varepsilon}{\log T}.
\]
Indeed, if there are $r$ such primes, then the product of all positive
multiplicities is at least $T^r$, and taking logarithms gives the inequality.
This bounds the number of large multiplicities, but it does not bound their
weighted sum $\sum_p\ord_p(abc)\log p$ at the strength needed
for the truncated height inequality.

\subsection{Separation with prescribed divisors}
We now record an elementary observation making precise what
information is supplied by common coordinate divisors.
\begin{proposition}\label{prop:pairwise-separation}
For two distinct primitive positive triples $a_k+b_k=c_k$, put
\[
 G=\gcd(a_1,a_2)\gcd(b_1,b_2)\gcd(c_1,c_2),\qquad
 R_{12}=\frac{a_1b_1c_1}{G}.
\]
Then $G\mid a_1c_2-c_1a_2\ne0$ and
\begin{align*}
 \max\{a_2/a_1,b_2/b_1,c_2/c_1\}&>c_1/R_{12},\\
 c_2&>\min(a_1,b_1)c_1/R_{12}.
\end{align*}
If fixed pairwise coprime positive integers $A,B,C$ divide
$a,b,c$, respectively, and $a/c$ lies in an interval $I$ of
length $\ell$, then the number of such primitive positive
triples with $c\le H$ is at most
\begin{equation}\label{eq:interval-count}
 1+\left\lfloor\frac{\ell H^2}{ABC}\right\rfloor.
\end{equation}
\end{proposition}
\begin{proof}
Let $D=a_1c_2-c_1a_2=a_1b_2-b_1a_2$.
Then $D\ne0$, because equal ratios would force the two primitive
triples to coincide. The three gcd factors are pairwise coprime and each
divides $D$, where for the $b$-factor we use the second expression.
Hence $|D|\ge G$. Putting $u=a_2/a_1$ and $v=b_2/b_1$, we see from positivity
that $|D|=a_1b_1|v-u|<a_1b_1\max(u,v)$, which proves the first
bound. We also have
$-b_1c_2<D<a_1c_2$, so
$G\le|D|<\max(a_1,b_1)c_2$, proving the second.

For two triples with the fixed divisors, we have $ABC\mid D$, and hence
\[
 \left|\frac{a_1}{c_1}-\frac{a_2}{c_2}\right|
       =\frac{|D|}{c_1c_2}\ge\frac{ABC}{H^2}.
\]
We order the distinct ratios in $I$ and sum the consecutive gaps.
If there are $m$ such ratios, then $(m-1)ABC/H^2\le\ell$, which proves
\eqref{eq:interval-count}.
\end{proof}
Note that $R_{12}$ is an integer but need not be squarefree,
and it is not symmetric in the two triples; it is neither a radical
nor a distance. The coefficient $1$ in the first bound cannot
be increased uniformly: for $(1,m,m+1)$ and
$(1,m(m+2),(m+1)^2)$, we have $G=m(m+1)$, $R_{12}=1$,
and the maximum ratio is $m+2$.
Moreover, height growth of order $c_1^2/R_{12}$ requires an additional
lower bound on $\min(a_1,b_1)/c_1$.

The estimate \eqref{eq:interval-count} is a local elementary
specialization of classical lattice-point counting, not a new
global bound for the $abc$ exceptional set; compare the
geometry-of-numbers argument in \cite[\S4]{BBLT26}.
For $0<\lambda<1$, we define
\[
 N_\lambda(H)=\#\{(a,b,c)\in\Z_{>0}^3:a+b=c,\ \gcd(a,b)=1,
            \ c\le H,\ \rad(abc)<c^\lambda\}.
\]
Bernert--Browning--Lichtman--Ter\"av\"ainen
\cite[Theorem~1.3]{BBLT26} prove the stronger global bound
$N_\lambda(H)\ll_{\lambda,\varepsilon}H^{3/5+\varepsilon}$,
and we do not claim any improvement of that theorem here.

\subsection{Fixed support after extraction of powers}
For a positive integer $a$ and $n\ge2$, the canonical
decomposition $a=A u^n$ has $0\le\ord_p A<n$ and
$\ord_p u=\lfloor\ord_p a/n\rfloor$. Here the factors $A,u$
need not be coprime: for example, $a=p^{n+1}$ gives $A=u=p$.
In particular, writing $N_n(a)=\sum_p\min(\ord_p a,n)\log p$,
we have the exact counting identity
\[
 N_n(a)=\log A+n\log\rad(u)
                    -\sum_{p\mid u}\ord_p A\log p,
\]
which follows by checking each prime separately.

\begin{corollary}[Standard consequence of Faltings' theorem]
\label{cor:fixed-power-support}
Fix $n\ge4$ and a finite set of primes $\mathcal P$.
There are only finitely many primitive positive triples
$a+b=c$ for which all three valuations are divisible by $n$
at every prime outside $\mathcal P$.
\end{corollary}
\begin{proof}
We write $a=A u^n,b=B v^n,c=C w^n$ as above. There are only
finitely many possibilities for $A,B,C$, since their prime factors
belong to $\mathcal P$ and their exponents are less than $n$.
For each choice, the projective curve
$A U^n+B V^n=C W^n$ is smooth because its partial derivatives
have no simultaneous projective zero in characteristic zero.
It is geometrically integral and has genus
$(n-1)(n-2)/2>1$. By Faltings' theorem, a smooth
projective geometrically integral curve of genus greater
than one over a number field has only finitely many rational
points. Since each such point yields at most one primitive positive
triple, the claim follows.
\end{proof}
This is the equal-exponent consequence noted by
Darmon--Granville \cite[p.~513]{DG95}; their Theorem~2 treats
the more general exponents $e_1,e_2,e_3$ with
$1/e_1+1/e_2+1/e_3<1$. Neither this argument nor its quoted
input gives a uniform height bound as the prime set varies,
and a small bound on $\rad(ABC)$ relative to $c$ is not the
same hypothesis as a fixed prime set.

\appendix
\section{Simultaneous selection and an explicit four-form family}
\label{sec:simultaneous-selection}

The exceptional union in Theorem~\ref{thm:aux} concerns the input
\(\xx\). For Proposition~\ref{prop:truncate}, the compatibility question is
whether we can choose a single
frame satisfying both the size bounds and the truncation
congruences. In this appendix, we give a sufficient condition on the prime-power
tails and a degree bound for descending compatible frames.

\subsection{A fixed set of primes carrying the excess orders}

Let \(L_0,\ldots,L_q\) be integral forms as in
Section~\ref{sec:truncation}, and let \(T\) be a fixed finite set of
primes containing \(S_0\). For \(1\le j\le n\), we put
\[
 B_{T,j}(\xx)
   =\prod_{p\notin T}p^{\max_{0\le k\le q}(m_{k,p}-j)^+}.
\]

\begin{theorem}\label{thm:fixed-prime-tail}
Let \(Z\) be the exceptional union of Theorem~\ref{thm:aux} over \(\Q\).
For every \(\eta>0\) and every primitive
\(\xx\in\Z^{n+1}\setminus Z\), there exist integral vectors
\(\yy_1,\ldots,\yy_n\) independent with \(\xx\) such that
\(\ord_p L_k(\yy_j)\ge m_{k,p}\) for \(p\in T\) and
\[
 \begin{split}
 \yy_j\in\Lambda_j(\xx),\qquad
 F_\infty(\xx,\yy_j)&\ll_{\eta,L,T} H([\xx])^\eta B_{T,j}(\xx).
 \end{split}
\]
We can instead choose all the rows in \(\Lambda_n(\xx)\) with
\(B_{T,n}(\xx)\) in each size bound. For this common truncation
condition, the resulting estimate is
\begin{equation}\label{eq:fixed-prime-tail-error}
 E_S(\xx;\yy_1,\ldots,\yy_n)
 \le n\eta h([\xx])+n\log B_{T,n}(\xx)+O_{\eta,L,T}(1),
 \qquad S=S_0\cup\{\infty\}.
\end{equation}
\end{theorem}

\begin{proof}
Write \(H=H([\xx])\) and apply Theorem~\ref{thm:aux} with
\(T\cup\{\infty\}\) and exponent \(\delta=\eta/(1+\#T)\).
We obtain independent rows \(\mathbf w_j\) that are integral away from \(T\)
and satisfy \(F_v(\xx,\mathbf w_j)\le C H^\delta\) at these selected
places, with a uniform constant \(C\ge1\). Fix a nonzero maximal coefficient
minor \(\Delta\) and put \(D_T=\prod_{p\in T}p^{\ord_p(\Delta)}\).
For each row, we set
\[
 b_{p,j}=\min_k\ord_p\bigl(L_k(\mathbf w_j)/L_k(\xx)\bigr),\qquad
 A_j=D_T\prod_{p\in T}p^{-b_{p,j}} .
\]
These minima are finite because the forms span the dual space and
\(\mathbf w_j\ne0\). At \(p\in T\), every form value on
\(A_j\mathbf w_j\) has order at least \(m_{k,p}+\ord_p(\Delta)\).
Applying the adjugate of the chosen coefficient minor shows that
\(A_j\mathbf w_j\in\Z_p^{n+1}\). At \(p\notin T\), the multiplier
is a unit and the row was already integral. We also have
\[
 |A_j|_\infty=D_T\prod_{p\in T}F_p(\xx,\mathbf w_j).
\]
For the graded condition, we take
\(\yy_j=B_{T,j}(\xx)A_j\mathbf w_j\). At each \(p\notin T\),
the order of \(B_{T,j}\) dominates every required order for that
row, while at \(p\in T\) the additional multiplier is a unit.
For the common condition, we use \(B_{T,n}\) on each row.
Since all row multipliers are nonzero, independence is preserved.
For example, in the graded case the archimedean norm is
\[
 F_\infty(\xx,\yy_j)
   =D_T B_{T,j}(\xx)
     \prod_{v\in T\cup\{\infty\}}F_v(\xx,\mathbf w_j).
\]
Since \((1+\#T)\delta=\eta\) and \(F_p(\xx,\yy_j)\le1\) for
\(p\in S_0\), both asserted bounds follow.
\end{proof}

\Needspace{6\baselineskip}
\begin{corollary}\label{cor:fixed-prime-tail}
Suppose a family of primitive inputs satisfies
\(\log B_{T,n}(\xx)\le \xi h([\xx])+O_\xi(1)\)
for every \(\xi>0\) with the same fixed \(T\). Then for each
\(\varepsilon>0\), there is a constant \(C_\varepsilon\), uniform
in the inputs of this family, such that for every \(\xx\) outside
\(Z\), we can choose one independent frame in \(\Lambda_n(\xx)\)
satisfying both Proposition~\ref{prop:truncate} and
\(E_S\le\varepsilon h([\xx])+C_\varepsilon\). The frame may depend
on \((\xx,\varepsilon)\), and \(C_\varepsilon\) may depend on
\(L,T\), and the family's tail bounds. The counting set in the
conclusion is the original \(S=S_0\cup\{\infty\}\); \(T\) is
used only to construct the frame. In particular, this applies if all good primes carrying
orders above \(n\) lie in \(T\).
\end{corollary}

\begin{proof}
We take \(\eta=\xi=\varepsilon/(2n)\) in
\eqref{eq:fixed-prime-tail-error}. In the fixed-support case,
\(B_{T,n}(\xx)=1\).
\end{proof}

\subsection{Descent of a frame with prescribed congruences}

\begin{theorem}\label{thm:weighted-trace}
Let \(S=S_0\cup\{\infty\}\) be as in Section~\ref{sec:truncation}.
Write \(S_K\) for the places of a number field \(K\) over \(S\)
and set \(d=[K:\Q]\). Let \(\xx\) be a primitive integral
input with all \(L_k(\xx)\ne0\). For each \(j\), choose
\(\Gamma_j=\Lambda_j(\xx)\) or \(\Gamma_j=\Lambda_n(\xx)\).
Suppose that
\(\zz_j\in\Gamma_j\otimes_\Z\OO_{K,S_K}\) and that
\(\xx,\zz_1,\ldots,\zz_n\) are independent over \(K\).
Put \(G_j=\prod_{w\in S_K}F_w(\xx,\zz_j)\), using the
normalized absolute values of Section~\ref{sec:notation}. Fix a
nonzero maximal coefficient minor \(\Delta\) and put
\(D_0=\prod_{p\in S_0}p^{\ord_p(\Delta)}\).
Then there exist \(\yy_j\in\Gamma_j\) independent with \(\xx\) such that
\[
 F_p(\xx,\yy_j)\le1\quad(p\in S_0),\qquad
 F_\infty(\xx,\yy_j)\le D_0dG_j.
\]
In particular,
\(E_S(\xx;\yy_1,\ldots,\yy_n)
 \le E_{S_K}(\xx;\zz_1,\ldots,\zz_n)+n\log(D_0d)\).
\end{theorem}

\begin{proof}
For \(\zz=\zz_j\) and each embedding
\(\sigma:K\hookrightarrow\C\), put
\(B_\sigma=\max_k|\sigma(L_k(\zz))/L_k(\xx)|>0\)
with the usual complex absolute value. For a finite place \(w\in S_K\),
let \(\mathfrak p_w\) be its prime ideal and
\(b_w=\min_k\ord_w(L_k(\zz)/L_k(\xx))\), where
\(\ord_w\) is the integer-valued order. We define the fractional ideal
\(\mathfrak a=\prod_{w\in S_K,\ w\text{ finite}}\mathfrak p_w^{-b_w}\).
By our normalization,
\[
 G_j^d=N(\mathfrak a)\prod_\sigma B_\sigma.
\]
We embed \(\mathfrak a^{-1}\) into the real Minkowski space, scaling
coordinate \(\sigma\) by \(B_\sigma^{-1}\), and equip this space with the
Euclidean norm squared \(\sum_\sigma|u_\sigma|^2\), counting both conjugate
embeddings. For \(a\in\mathfrak a^{-1}\setminus\{0\}\),
the norm of \((a)\) is at least \(N(\mathfrak a)^{-1}\). By the
arithmetic--geometric mean inequality, we have
\[
 \left(\sum_\sigma\frac{|\sigma(a)|^2}{B_\sigma^2}\right)^{1/2}
 \ge \frac{\sqrt d}{G_j}.
\]
The Euclidean dual lattice is the image of
\(\mathfrak a\mathfrak D_{K/\Q}^{-1}\) under
\(\gamma\mapsto(B_\sigma\overline{\sigma(\gamma)})_\sigma\),
where \(\mathfrak D_{K/\Q}\) is the different; this follows
from the trace pairing, since the two coordinate scalings cancel.
For a real Euclidean lattice \(L\) of rank \(d\), we have
\(\lambda_1(L)\lambda_d(L^\vee)\le d\)
by \cite[Theorem~2.1]{Banaszczyk}. Applying this to the scaled lattice
gives \(d\) independent dual vectors of length at most
\(\sqrt d\,G_j\). Their multipliers \(\gamma_1,\ldots,\gamma_d\)
form a \(\Q\)-basis of \(K\), and Cauchy--Schwarz yields
\[
 \sum_\sigma B_\sigma|\sigma(\gamma_\nu)|\le dG_j
 \qquad (1\le \nu\le d).
\]
For each such \(\gamma_\nu\), we form the row
\(\mathbf t_\nu=\operatorname{Tr}_{K/\Q}(\gamma_\nu\zz)\)
coordinatewise. At \(p\notin S_0\), the multiplier lies in
the local codifferent at every \(w\mid p\), and the coordinates of
\(\zz\) are integral there. For each modulus \(p^e\) required by
\(\Gamma_j\), the quotient \(L_k(\zz)/p^e\) is also integral at every \(w\mid p\).
Taking local traces and summing over \(w\mid p\), we get
\(\mathbf t_\nu\in\Z_p^{n+1}\) and \(L_k(\mathbf t_\nu)\in p^e\Z_p\). For \(p\in S_0\) and \(w\mid p\), the products
\(\gamma_\nu L_k(\zz)/L_k(\xx)\) belong to the local
codifferent by the definition of \(\mathfrak a\).
Summing the local traces gives
\(L_k(\mathbf t_\nu)/L_k(\xx)\in\Z_p\).
By Cramer's rule, \(D_0\mathbf t_\nu\) is integral at
\(p\in S_0\); this scalar is a unit at \(p\notin S_0\) and
preserves the congruences. The archimedean bound follows from the
triangle inequality applied to the trace sum.

For row \(j\), let \(\gamma_{j,\nu}^*\) be dual to its multipliers
\(\gamma_{j,\nu}\) under the trace pairing. Coordinatewise, we have
\[
 \zz_j=\sum_{\nu=1}^d\gamma_{j,\nu}^*\,
             \operatorname{Tr}_{K/\Q}(\gamma_{j,\nu}\zz_j).
\]
By multilinear expansion of the nonzero determinant
\(\det(\xx,\zz_1,\ldots,\zz_n)\), there is a
choice of one trace row for each \(j\) with nonzero determinant.
Scaling these rows by \(D_0\) gives the asserted frame. Finally,
\(\log^+G_j\le\sum_{w\in S_K}\log^+F_w(\xx,\zz_j)\),
which proves the error bound.
\end{proof}

In this descent, the modulus at a prime above \(p\) is the extension
of the rational modulus, so its order is multiplied by the
ramification index, while the size input is a product over all the
places in \(S_K\). For fixed degree, or for
\(\log d=o(h([\xx]))\), a small normalized error for compatible
rows upstairs gives a small error downstairs.

\subsection{The minimum error for four forms}

Let \(L_0,L_1,L_2\) be the coordinate forms and
\(L_3=L_0+L_1+L_2\). All maximal coefficient minors are
\(\pm1\), so we take \(S=\{\infty\}\). Let
\[
 \xx=(a,b,c)=(5,3^m,2^\ell-3^m-5),\qquad
 s=a+b+c=2^\ell\ge2(a+b),\qquad m,\ell\in\Z,\quad m\ge2.
\]
Since \(\gcd(5,3^m)=1\), the vector \(\xx\) is primitive. We write \(U_k=\prod_p p^{(m_{k,p}-2)^+}\) for the common
level-two modulus of the individual form \(L_k\). The full index
factor \(M_2(\xx)\) of \eqref{eq:Mr} is \(\prod_{k=0}^3 U_k\),
so \(U_0=1\), \(U_1=b/9\), and
\(U_3=s/4\). Let \(E_{\min}(\xx)\) be the minimum of
\(E_{\{\infty\}}\) over independent frames with both rows in
\(\Lambda_2(\xx)\). This minimum exists because, for fixed \(\xx\),
a bound on the error bounds each integral row.

\begin{proposition}\label{prop:four-form-minimum}
Uniformly in \(m,\ell\) in this family, we have
\[
 \log U_2-\log 720\le E_{\min}(\xx)
 \le\log^+(U_2/3)+2\log(3/2).
\]
\end{proposition}

\begin{proof}
The coordinate congruences give the lattice
\(\Z\oplus U_1\Z\oplus U_2\Z\), of index \(U_1U_2\) in \(\Z^3\).
On this lattice the coordinate sum modulo \(U_3\) is surjective,
since it takes \((1,0,0)\) to \(1\). Its kernel is
\(\Lambda_2(\xx)\), so
\[
 [\Z^3:\Lambda_2(\xx)]=U_1U_2U_3=M_2(\xx).
\]
Since \(a,b,c\) are positive, the fourth normalized form is a convex
combination of the first three. Dividing the columns by \(a,b,c\)
and the two auxiliary rows by their respective norms
\(F_j=F_\infty(\xx,\yy_j)\), we see that the absolute determinant is bounded
by \(4abcF_1F_2\). Indeed, the normalized determinant with
first row \((1,1,1)\) and the other entries in \([-1,1]\)
attains its maximum absolute value at sign vectors, where it
has absolute value at most \(4\). Since the index divides the
determinant, we get \(F_1F_2\ge U_2s/(720c)\ge U_2/720\).

For the upper bound, we use quotient coordinates
\(w_1=y_1/b-y_0/a,\ w_2=y_2/c-y_0/a\).
The fourth ratio lies between the smallest and largest coordinate
ratios, so by \eqref{eq:quotient-norm} the quotient unit ball is
\[
 |w_1|\le2,\qquad |w_2|\le2,\qquad |w_1-w_2|\le2 .
\]
Its area is \(16-2\cdot2=12\).
The change of coordinates from \((y_0,y_1,y_2)\) to
\((y_0/a,w_1,w_2)\) has determinant \(1/(abc)\), and the
kernel of the quotient projection in the transformed lattice is
generated by \((1,0,0)\) because \(\xx\) is primitive and belongs
to the lattice. Hence the quotient covolume is
\(U_2s/(180c)\).
If \(w_1\ne0\), then \(|w_1|\ge 1/45\), because the first two
ratios lie in \(\frac15\Z\) and \(\frac19\Z\). If \(w_1=0\),
then their common ratio is integral; subtracting this multiple of
\(\xx\) leaves a row \((0,0,V)\) with
\(\operatorname{lcm}(U_2,U_3)\mid V\), so a nonzero quotient
vector has \(|w_2|\ge U_3/c\ge1/4\).
Thus the first quotient minimum satisfies \(\lambda_1\ge1/90\).
By Minkowski's second theorem,
\[
 \lambda_1\lambda_2\le
 \frac{4}{12}\frac{U_2s}{180c}\le\frac{U_2}{270}.
\]
It follows that \(\log^+\lambda_1+\log^+\lambda_2
\le\log^+(U_2/3)\): we use the product when
\(\lambda_1\ge1\) and the lower bound for \(\lambda_1\)
when \(\lambda_1<1\). The common-lattice bound in
Section~\ref{sec:quotient-minima} adds at most \(2\log(3/2)\)
to this sum of positive logarithms.
\end{proof}

The height and all four counting functions provide an independent check
on the scale of this minimum. Since the quantity counted for an
integer form value \(u\) is \(\log |u|-\log U_k\), we obtain
\[
 \sum_{k=0}^3N_{\{\infty\},2}([\xx],L_k)=\log(180c/U_2),\qquad
 h([\xx])=\log c+\tfrac12\log\bigl(1+(25+b^2)/c^2\bigr).
\]
Thus the difference between the height and the truncated sum is
\(\log U_2-\log180+\tfrac12\log(1+(25+b^2)/c^2)\), whose last
term lies between \(0\) and \(\tfrac12\log2\) because \(c\ge5+b\).
Together with Proposition~\ref{prop:four-form-minimum}, this shows that
both the minimum of \(E_{\{\infty\}}\) and the counting deficit are
\(\log U_2+O(1)\) on the entire family. Hence a uniform
sublinear bound for \(E_{\min}\) along any unbounded-height subfamily is
equivalent there to \(\log U_2=o(h([\xx]))\).

For example, \(m=3,\ \ell=6\) gives \(\xx=(5,27,32)\) and
\((U_0,U_1,U_2,U_3)=(1,3,8,16)\). The index is \(384\) and the
truncated sum is \(\log720\). The positive rows \((2,6,8)\) and
\((2,6,24)\) lie in the common lattice, have norms \(2/5\)
and \(3/4\), and have determinant \(-384\) with \(\xx\).
Thus this single frame attains both \(E_{\min}(\xx)=0\) and the
minimum nonzero absolute determinant.

\begin{corollary}\label{cor:four-form-logarithmic-lower}
Outside any fixed finite union \(Z'\) of proper rational linear
subspaces, there are inputs in this family with unbounded height
and \(E_{\min}(\xx)\ge\log h([\xx])-O_{Z'}(1)\).
\end{corollary}

\begin{proof}
For \(e\ge3\), the powers of \(9\) generate the subgroup of
units congruent to \(1\) modulo \(8\) in
\((\Z/2^e\Z)^\times\), since
\(\ord_2(9^{2^u}-1)=3+u\). Thus the powers of \(3\)
also cover the units congruent to \(3\) modulo \(8\).
In particular, the congruence \(3^m\equiv-5\bmod 2^e\)
has solutions \(m\) in an arithmetic progression of period \(2^{e-2}\).
If there are \(t\) exceptional subspaces, we enlarge each to a
hyperplane and take \(t+1\) distinct such \(m\ge2\) with
\(m\ll_{Z'}2^e\). The planes spanned by \((5,3^m,0)\)
and \((0,0,1)\) are distinct, so for some \(m\) its plane is
not among the exceptional hyperplanes. Among the first
\(t+1\) exponents \(\ell\) with \(2^\ell\ge2(a+b)\), at most
\(t\) inputs then belong to their union. The chosen input
satisfies \(h([\xx])\ll_{Z'}2^e\), since \(\ell\ll_{Z'}m+1\).
Moreover, \(2^e\mid a+b\) and \(2^\ell\ge2(a+b)\) imply \(\ell\ge e+1\),
so \(2^e\mid c\) and \(2^{e-2}\mid U_2\).
Since \(a+b\) is a positive multiple of \(2^e\), the height tends to infinity as \(e\to\infty\). Applying
Proposition~\ref{prop:four-form-minimum} completes the proof.
\end{proof}

\subsection{A mean bound for the excess prime-power contribution}

Fix positive integers \(B,A\ge2\) with \(A\ne B^u\) for every
positive integer \(u\), and let \(s_*\ge1\) be an integer.
For \(Y\ge3\), \(j\ge1\), and \(M>s_*\) an integer or \(M=\infty\),
we define
\[
 W_{Y,M}(j)=\sum_{\substack{3\le p\le Y\\p\nmid AB}}
      \bigl(\min\{\ord_p(B^j-A),M\}-s_*\bigr)^+\log p.
\]
Here and below, a sum indexed by \(p\) runs only over primes.
We write \(\pi(Y)\) for the prime count,
\(\vartheta(Y)=\sum_{p\le Y}\log p\), and
\(U_J=\log(B^J+A)\).

\begin{theorem}\label{thm:moment-prime-tail}
For integers \(J\ge1\), the unbounded-depth contribution satisfies
\[
 \frac1J\sum_{j\le J} W_{Y,\infty}(j)
 \le \left(\log B+\frac{U_J}{J}\right)\pi(Y).
\]
For finite \(M\), put \(M'=M-s_*\). Then
\[
 \frac1J\sum_{j\le J} W_{Y,M}(j)
 \le 2\sqrt{M'\vartheta(Y)\log B}
     +\frac{M'\vartheta(Y)}{J}.
\]
\end{theorem}

\begin{proof}
For each odd prime \(p\nmid AB\), let \(t_{p,e}\) be the
multiplicative order of \(B\) modulo \(p^e\). A solution of
\(B^j\equiv A\bmod p^e\), if one exists, determines a single residue
class modulo \(t_{p,e}\), and hence at most \(J/t_{p,e}+1\) exponents.
We count one summand \(\log p\) at each depth \(e>s_*\) up to \(M\).
A hit requires \(e\log p\le U_J\), so after dividing by \(J\), the terms \(+1\)
contribute at most \(\pi(Y)U_J/J\); at finite depth,
they also contribute at most \(M'\vartheta(Y)/J\).

For unbounded depth, put \(t_p=t_{p,1}\) and
\(r_p=\ord_p(B^{t_p}-1)\). Since \(p\) is odd, we have
\(\ord_p(B^{t_p u}-1)=r_p+\ord_p(u)\), so
\(t_{p,e}=t_p p^{(e-r_p)^+}\). Because \(s_*\ge1\), the weighted
contribution of the \(1/t_{p,e}\) terms at \(p\) is at most
\[
 \frac{\log p}{t_p}\left(r_p-1+\frac{1}{p-1}\right)
 \le \frac{r_p\log p}{t_p}\le\log B .
\]
For finite depth, we split at a real parameter \(D>0\) according to the actual order
\(t=t_{p,e}\). For a fixed \(t\), each counted depth at \(p\)
satisfies \(p^e\mid B^t-1\), so the number of such depths at \(p\) is
at most \(\ord_p(B^t-1)\). Summing over primes, we see that the weight
is at most \(\log(B^t-1)\). Hence all orders \(t\le D\) together
contribute at most \(\sum_{t\le D}\log(B^t-1)/t\le D\log B\),
while those with \(t>D\) contribute at most \(M'\vartheta(Y)/D\).
Choosing \(D=\sqrt{M'\vartheta(Y)/\log B}\) yields the second estimate.
\end{proof}

\begin{corollary}\label{cor:moment-density}
For fixed \(B,A,s_*\) and \(j\ge3\), each of the following bounds holds
outside a set of \(O_{B,A,s_*}(X/(\log X)^{1/4})\) exponents
up to \(X\) (in the second bound the constant also depends on \(M\)):
\[
 W_{j\sqrt{\log j},\infty}(j)
     \le\frac{j}{(\log j)^{1/4}},\qquad
 W_{j^2/\log j,M}(j)
     \le\frac{j}{(\log j)^{1/4}}\quad(M\text{ fixed}).
\]
For fixed \(\beta\ge0\), the second bound also holds
with \(M_j=s_*+\lfloor(\log j)^\beta\rfloor\) and prime cutoff
\(j^2/(\log j)^{1+\beta}\), for all sufficiently large \(j\)
outside an exceptional set of the same order, with the implied constant
also depending on \(\beta\).
\end{corollary}

\begin{proof}
On a dyadic block \(J/2<j\le J\), we enlarge either prime cutoff
to its value at \(J\), noting that both cutoff functions are eventually
increasing. By Theorem~\ref{thm:moment-prime-tail}, together with
\(\pi(Y)\ll Y/\log Y\) and \(\vartheta(Y)\ll Y\), the sum
over the block is \(O(J^2/\sqrt{\log J})\).
For the varying cutoff, we also enlarge the depth to \(M_J\) and
use \((M_J-s_*)\vartheta(J^2/(\log J)^{1+\beta})
\ll J^2/\log J\).
Each exception contributes \(\gg J/(\log J)^{1/4}\).
Blocks above \(\sqrt X\) satisfy \(\log J\gg\log X\) and their
lengths sum to \(O(X)\), while the smaller exponents contribute at
most \(\sqrt X\). This gives the claimed exceptional count.
\end{proof}

For the four-form family, we fix \(m=11\). This slice lies on the plane
\(5X_1-3^{11}X_0=0\), and the density statement below counts exponents
on this slice. Put \(j=\ell-10\), so that
\(c=2^{10}(2^j-173)\) and \(j\ge9\).
Write \(v_p=\ord_p(2^j-173)\) and set
\(Y_1=j\sqrt{\log j}\), \(Y_2=j^2/\log j\).
Applying Proposition~\ref{prop:four-form-minimum} and
Corollary~\ref{cor:moment-density} with
\((B,A,s_*)=(2,173,2)\), we obtain, for each fixed \(M\ge3\),
\begin{equation}\label{eq:four-form-residual}
 E_{\min}(\xx)=
 \sum_{p>Y_2}(v_p-2)^+\log p+
 \sum_{Y_1<p\le Y_2}(v_p-M)^+\log p+
 O_M\left(\frac{j}{(\log j)^{1/4}}\right)
\end{equation}
outside \(O_M(X/(\log X)^{1/4})\) exponents up to \(X\).
Indeed, \(\log U_2=8\log 2+\sum_{p>2}(v_p-2)^+\log p\).
The primes \(p\le Y_1\) are controlled by the first bound of
Corollary~\ref{cor:moment-density}, while for \(Y_1<p\le Y_2\)
we split the contribution at depth \(M\) and use the second bound.

\begin{proposition}\label{prop:short-order-congruences}
If \(B,A\ge2\) are multiplicatively independent, then the part of the
unbounded-depth sum coming from odd prime powers \(p^e\mid B^j-A\)
with \(p\nmid AB\), \(e>s_*\), and \(t_{p,e}\le j\)
is \(o(j)\) on a set of exponents of natural density one,
where \(t_{p,e}\) is the multiplicative order defined above.
\end{proposition}

\begin{proof}
For \(1\le j\le J\), we enlarge the order cutoff to \(J\).
Fix \(t=t_{p,e}\le J\). A hit \(B^j\equiv A\bmod p^e\) implies
\(p^e\mid g_t=\gcd(B^t-1,A^t-1)\). For each fixed \(p\), the
number of depths with order \(t\) and a hit is at most
\(\ord_p(g_t)\), and each such depth contributes \(\log p\) and is hit
at most \(2J/t\) times. Hence the mean of the whole short-order sum is
bounded by
\[
 2\sum_{t\le J}\frac{\log g_t}{t}=o(J).
\]
Indeed, \(\log g_t/t\to0\) by Corollary~\ref{cor:powers-gcd}
with both exponents equal to \(t\) (which is also the diagonal gcd theorem
of Bugeaud, Corvaja, and Zannier \cite{BCZ03}), and taking Ces\`aro
means gives the display. Thus the contribution
on a dyadic block \(J/2<j\le J\) has sum \(o(J^2)\). More
explicitly, writing this sum divided by \(J^2\) as \(\varepsilon_J=o(1)\),
we mark the exponents where the contribution exceeds
\(J(\sqrt{\varepsilon_J}+J^{-1/2})\). There are \(o(J)\) marked exponents;
over dyadic blocks they form a density-zero set, and the claimed
\(o(j)\) bound holds on its complement.
\end{proof}

In particular, for each fixed \(M\ge3\), let \(\mathcal R_M(j)\)
be the sum of \(\log p\) over the powers \(p^e\mid 2^j-173\) with
\(t_{p,e}>j\) satisfying either \(p>Y_2,\ e>2\) or
\(Y_1<p\le Y_2,\ e>M\). Rewriting the two sums in
\eqref{eq:four-form-residual} as sums over individual depths
and applying Proposition~\ref{prop:short-order-congruences}, we get
\[
 E_{\min}(\xx)=\mathcal R_M(j)+o(j)
\]
on a set of exponents of natural density one. Passing to this last
set uses the qualitative gcd estimate. To obtain a sublinear bound for
\(E_{\min}\) on a density-one set in this slice, it remains to show that
\(\mathcal R_M(j)=o(j)\) there. A uniform statement on the full
four-form family would additionally need to cover the other values
of \(m\) and all allowed inputs outside its stated exceptions.

\section*{Acknowledgements}
Y. Luan is supported by the Shandong Provincial Natural Science Foundation (Grant No. ZR2025MS36).

\section*{Statements and Declarations}
\subsection*{Competing interests}
The authors declare no conflicts of interest.

\subsection*{Declaration of generative AI use}
During the preparation and revision of this work, the authors used ChatGPT 6.2 Astra and Gemini 4 Carbon to explore mathematical arguments, check proofs and references, support finite computations, and edit the presentation. The authors take full responsibility for the manuscript.

\end{document}